\documentclass[11pt,leqno]{article}

\usepackage{amsmath,amsthm,amssymb,fancyhdr,enumitem}
\usepackage{xcolor}
\usepackage{mathptmx,mathrsfs}
\usepackage[letterpaper,margin=1.25in]{geometry}
\usepackage[titles]{tocloft}
\usepackage[colorlinks=true,pagebackref=true]{hyperref}
\hypersetup{hidelinks}

\newtheorem{theorem}{Theorem}[subsection]
\newtheorem{lemma}[theorem]{Lemma}
\newtheorem{proposition}[theorem]{Proposition}
\newtheorem{corollary}[theorem]{Corollary}
\theoremstyle{definition}
\newtheorem{remark}[theorem]{Remark}
\newtheorem{defn}[theorem]{Definition}
\newtheorem{ex}[theorem]{Example}
\numberwithin{equation}{subsection}
\makeatletter\let\c@equation\c@theorem\makeatother

\DeclareMathOperator{\ML}{ML}
\DeclareMathOperator{\DK}{DK}
\DeclareMathOperator{\Spec}{Spec}
\DeclareMathOperator{\Sym}{Sym}
\DeclareMathOperator{\SAut}{SAut}
\newcommand{\ga}{{\mathbb G}_a}

\usepackage{booktabs}
\newtheorem{thmintro}{Theorem}
\newtheorem{questionintro}{Question}
\newtheorem{conjintro}{Conjecture}
\newtheorem{remintro}{Remark}

\newcommand{\OO}{\mathcal O}
\newcommand{\LND}{\operatorname{LND}}
\title{\vspace*{-2.6cm}{\bf On biregular cancellation: \\[-0.6ex] \Large{reconsidering the theorem economy}}}
\author{Aravind Asok\thanks{Asok was partially supported by the Defense Advanced Research Projects Agency (DARPA) under cooperative agreement HR0011262E030 (\emph{Field Testing AI on Open Math Problems}). The content of this paper does not necessarily reflect the position or the policy of the U.S. Government, and no official endorsement should be inferred. Approved for public release; distribution is unlimited.} \and Adrien Dubouloz \and Matthias Wendt \and Thor Wittich}
\date{\today\vspace*{-1.2em}}

\DeclareMathOperator{\Frac}{Frac}
\DeclareMathOperator{\Pic}{Pic}
\DeclareMathOperator{\ord}{ord}
\DeclareMathOperator{\wt}{wt}
\newcommand{\q}{{\mathfrak q}}
\DeclareUnicodeCharacter{03C1}{\ensuremath{\rho}}
\DeclareUnicodeCharacter{03BA}{\ensuremath{\kappa}}
\DeclareUnicodeCharacter{03C4}{\ensuremath{\tau}}
\DeclareUnicodeCharacter{0394}{\ensuremath{\Delta}}
\DeclareUnicodeCharacter{03BD}{\ensuremath{\nu}}
\DeclareUnicodeCharacter{03B4}{\ensuremath{\delta}}
\DeclareUnicodeCharacter{03B2}{\ensuremath{\beta}}
\DeclareUnicodeCharacter{03B1}{\ensuremath{\alpha}}
\DeclareUnicodeCharacter{03C0}{\ensuremath{\pi}}
\DeclareUnicodeCharacter{03BB}{\ensuremath{\lambda}}
\DeclareUnicodeCharacter{03B5}{\ensuremath{\varepsilon}}
\DeclareUnicodeCharacter{03C7}{\ensuremath{\chi}}
\DeclareUnicodeCharacter{03C6}{\ensuremath{\varphi}}
\DeclareUnicodeCharacter{03C8}{\ensuremath{\psi}}
\DeclareUnicodeCharacter{03A9}{\ensuremath{\Omega}}
\DeclareUnicodeCharacter{03B8}{\ensuremath{\theta}}
\DeclareUnicodeCharacter{03B3}{\ensuremath{\gamma}}
\DeclareUnicodeCharacter{039B}{\ensuremath{\Lambda}}
\DeclareUnicodeCharacter{03B7}{\ensuremath{\eta}}

\newcommand{\Addresses}{{%
  \par\bigskip
  \footnotesize
  \noindent A.~Asok, Department of Mathematics, University of Southern California,
  3620 S.~Vermont Ave., Los Angeles, CA 90089-2532, United States;
  \textit{E-mail address:} \url{asok@usc.edu}\par\medskip

  \noindent A.~Dubouloz, CNRS, Universit\'e de Poitiers, LMA, Poitiers, France;
  \textit{E-mail address:} \url{adrien.dubouloz@math.cnrs.fr}\par\medskip

  \noindent M.~Wendt, Fachgruppe Mathematik/Informatik,
  Bergische Universit\"at Wuppertal, Gau{\ss}stra{\ss}e 20,
  42119 Wuppertal, Germany;
  \textit{E-mail address:} \url{mwendt@uni-wuppertal.de}\par\medskip

  \noindent T.~Wittich, Department of Mathematics, Universit\"at Osnabr\"uck,
  Albrechtstrasse 28a, 49076 Osnabr\"uck, Germany;
  \textit{E-mail address:} \url{thor.wittich@uni-osnabrueck.de}\par
}}

\begin{document}
	\pagestyle{fancy}
	\renewcommand{\sectionmark}[1]{\markright{\thesection\ #1}}
	\fancyhead{}
	\fancyhead[L]{\bfseries\footnotesize\thepage}
	\fancyhead[R]{\bfseries\footnotesize\rightmark}
	\fancyfoot{}
	\setlength{\headheight}{1cm}
	\maketitle
	
	\begin{abstract}
		In characteristic zero, several families of smooth affine varieties have long been regarded as candidate counterexamples to cancellation.  We organize these candidates and ask what the classical invariants built from additive group actions, the Makar-Limanov and Derksen invariants, say about them.  For Asanuma varieties attached to closed embeddings of affine spaces of codimension at least two, including Shastri's knotted embeddings, and for cylinders over Koras--Russell threefolds, these invariants are blind: the varieties are flexible.  By contrast, we interpret, systematize and significantly generalize the counterexample to (biregular) cancellation proposed by OpenAI, which these invariants do detect: from a single example, we obtain counterexamples in every dimension at least four, in families with arbitrarily many parameters.  We analyze the links between these examples and related questions in the literature, including the Dolgachev--Weisfeiler and stable variable conjectures.  Alongside the results, we record the failed arguments, computations, and exchanges that changed what we were trying to prove, and we close with an account of how this work was produced, including its use of language models and its cost, broadly construed.
	\end{abstract}
	
	\vspace*{-1em}\tableofcontents
	
	\newpage
	\section{Introduction}
	What is the purpose of writing a mathematical paper?  Different answers to this question exist, but one answer is: to provide some kind of more permanent record of a mathematical act.  We phrase this purposefully vaguely because the simple statement hides an enormous complexity depending on how one interprets ``permanent record'' and ``mathematical act''.  Let us try to situate this paper in the context of answers to this question.
	
	Let us interpret ``mathematical act'' as many contemporary mathematicians might as ``proving a theorem''.  Even this interpretation is not as straightforward as one might initially imagine because a given theorem routinely has many putatively equivalent formulations.  At the very least, to even parse a theorem statement, one needs familiarity with a modicum of mathematical terminology, which implicitly raises the question: familiar to whom?  
	
	An ecumenically minded writer might answer this with ``to the greatest possible audience'' and thus argue that a theorem statement should embody the principle: use a bare minimum of terminology.  Again, the word ``minimum'' conceals judgment: by what measure is minimality conceived?  Perhaps one believes all mathematicians have (or should have) a certain basic knowledge;\footnote{In a famous MathSciNet review \cite{Faltings1988MR0899412}, Gerd Faltings writes: ``Everybody knows (or should know) what pure Tate motives are.''} alternatively phrased: there exists a {\em mathematical canon}, so a formulation should only appeal to {\em that} knowledge.  Bearing that in mind, let us begin this discussion with the following assertion.
	
	\begin{thmintro}[Theorem~\ref{mbc:moduli:theorem}]
		\label{thmintro:firstformulation}
		Suppose $k$ is a field of characteristic zero and $n\geq3$, $r\geq1$ and $a_1,\ldots,a_r\geq1$ are integers. For each $\mathbf c=(c_2,\ldots,c_{n-1})\in k^{n-2}$, put
		\[
		\alpha_{\mathbf c}(t)=\frac12\left(1-t+\sum_{j=2}^{n-1}c_jt^j\right).
		\]
		Define the $k$-algebra
		\[
		B_{\mathbf c,\rho}=
		\frac{k[s_1,\ldots,s_r,\sigma,u,F,J]}
		{\left\langle x^{2n}F-(1+2\sigma x^n\alpha_{\mathbf c}(x))J
			-\rho^2\alpha_{\mathbf c}(x)^2J^2-\rho u\right\rangle},
		\]
		where $\rho=s_1^{a_1}\cdots s_r^{a_r}$ and $x=\sigma^2+u^3+\rho^2F$ abbreviate polynomials, not additional coordinates.
		\begin{itemize}[noitemsep,topsep=1pt]
			\item Each algebra $B_{\mathbf c,\rho}$ is not isomorphic to a polynomial ring in $r+3$ variables; and
			\item the algebras $B_{\mathbf c,\rho}$, ${\mathbf c} \in k^{n-2}$, are pairwise non-isomorphic. 
		\end{itemize}
	\end{thmintro}
	
	We hope phrasing the statement this way lays bare the thinly veiled conceit.  A generously minded reader, for example one who prefers mystery, might view the seeming arbitrariness of the statement as a challenge or even a scavenger hunt of sorts: find something special about these rings, look for places in the mathematical literature where questions involving such objects appear.  A more practically minded reader, rushing to get on with the business of being a mathematician,\footnote{As Andr\'e Weil writes in the introduction to his {\em Foundations of algebraic geometry}~\cite{Weil1946Foundations}: ``At the same time, it should always be remembered that it is the duty, as it is the business, of the mathematician to prove theorems, and that this duty can never be disregarded for long without fatal effects.  The experience of many centuries has shown this to be a matter on which, whatever our tastes or tendencies, whether `creative' or `critical', we mathematicians dare not disagree.''} if they have not already stopped reading because they judge problems about rings as not worthy of their time, might dismissively respond: ``I'm busy, you have to tell me about why I care about these rings!''
	
	\subsection{A cultural context for biregular cancellation}\label{subsec:intro-cultural-context}
	Why might one consider rings as above?  How dare we engage in provocation by phrasing our results in this fashion?  Answering these questions sensitively requires knowing something about why the reader cares about rings in the first place!  Much mathematics is written with a presumed understanding of this or a similar question.  Said differently, papers are written almost self-referentially: we write for the community of mathematicians who find these results of interest.  Bearing that in mind, the introduction to a mathematical paper can be viewed as a signaling mechanism: to what community do we imagine our paper might appeal?  Once we've framed things in this way, a mathematical paper is an explicit attempt at communication, so let us spin one narrative into which the results below sit, in this case in dialog with a question we find tantalizing because we perceive its formulation as particularly simple.   
	
	\begin{questionintro}
		\label{questionintro:cancellation}
		Assume $k$ is a field, and $R$ is a finitely generated $k$-algebra of Krull dimension $d$.  If $R[x_1,\ldots,x_n] \cong k[y_1,\ldots,y_{d+n}]$, then is $R$ a polynomial algebra in $d$ variables?
	\end{questionintro}
	
	This question is now known as the (biregular) cancellation problem.  A general survey of some aspects of this problem up to about 1995 appears in a S\'eminaire Bourbaki talk of Kraft \cite[\S 5]{Kraft1996}.\footnote{Hanspeter Kraft's survey is mentioned mainly as a framing device; among the numerous other surveys/monographs that touch on such problems we mention \cite{Zaidenberg2000ExoticAffineSpaces}, \cite{Rus14}, \cite[\S 10.1]{Freudenburg}, \cite{Gupta2022ZariskiCancellation} and \cite{Gup15}, as well as the problem list of Freudenburg and Russell \cite{Fre05}.}  While the problem above is phrased in terms of commutative algebra, Kraft points out that the question has been intimately linked with algebraic geometry since it was formally stated in the early 1970s.  A curious terminological variation---it is routinely referred to now as the Zariski cancellation question---betrays an alternate genealogical thread, related to work of Zariski in the late 1940s.  Kraft states ``ZARISKI’s question was different'', making reference to a 1967 paper of Nagata and therefore seemingly drawing a distinction between Zariski's ``field theoretic'' or ``birational'' version of the problem and the ``biregular'' version of the problem---we have preserved this distinction in our title, but even in the early 1970s people referred to the question above as Zariski's problem.\footnote{Kraft makes reference to Masayoshi Nagata's {\em A theorem on valuation rings and its applications}~\cite{Nag67}, where the problem is explicitly described as: ``Let $K$ and $K'$ be finitely generated fields over a field $k$. Assume that simple transcendental extensions of $K$ and $K'$ are $k$-isomorphic to each other. Does it follow that $K$ and $K'$ are $k$-isomorphic to each other?''  Evidently this problem is broader than its various interpretations, and Nagata goes on to give a number of cases where the question can be answered affirmatively.  Building on these observations, in \cite{bctssd}, Nagata's synopsis of the Zariski problem is restricted to the case where $K$ is purely transcendental over $k$, and the Zariski problem is phrased as the question of whether ``stably pure'' extensions of $k$ are themselves pure.  The authors answer this question in the negative constructing examples of stably rational non-rational varieties of dimension $\geq 3$ over an algebraically closed field.  On the other hand, Miyanishi \cite{Miyanishi1973Polynomial} refers to the positive form of Question~\ref{questionintro:cancellation} asserting that $R$ is itself a polynomial ring as ``the Problem of Zariski'' and Eakin and Heinzer \cite[p. 66]{EakinHeinzer1973} explain that the biregular and birational versions are ``certainly related''.}
	
	In tracing the problem back to the early 1970s, Kraft mentions the work of C.P. Ramanujam \cite{Ramanujam1971}, who considers the question above in a more restricted sense; in the ring-theoretic formulation above he is only interested in the case $d = 2$ and $n=1$, in which case he attributes the question to M.P. Murthy along with the expectation that, under suitable hypotheses, the answer would be yes.  But, it is natural to read Ramanujam's paper in a broader context related to classification problems for algebraic surfaces, especially in light of Ramanujam's explicit reference to \cite{Sha66} for which he served as a scribe.  Indeed, Kraft identifies cancellation within a broader suite of problems, highlighting work by subsets of Abhyankar, Brewer, Coleman, Eakin, Enochs, Heinzer and Rutter from the early 1970s (see \cite{AbhyankarHeinzerEakin1972, BrewerRutter1972, ColemanEnochs1971, EakinHeinzer1973}) among others; see also \cite{EakinKubota1972, EakinSilver1972, Hamann1975, Asanuma1974Invariant, MiyanishiNakai1975, Asanuma1982}.  Hochster showed, using the tangent bundle of the real $2$-sphere, that coefficient rings need not be unique, already over $\mathbb R$ \cite{Hochster1972}.  Suffice it to say that historical work remains to be done about the genealogy of the above problem.  
	
	One basic subtlety in the problem, relevant to this note and also highlighted in Kraft's survey, is straightforward to explain.  While the $k$-automorphisms of ${\mathbb A}^1_k$ are easy to understand---they are affine linear, and the automorphism group is an extension of the additive group $\mathbb{G}_a$ by $\mathbb{G}_m$, in particular, finite-dimensional---the $k$-automorphisms of ${\mathbb A}^n_k$ are much more complicated for $n \geq 2$.  The automorphisms of the affine plane were investigated in the work of Jung and later van der Kulk \cite{Jung1942PlaneAutomorphisms,VanDerKulk1953PolynomialRings}.   Shafarevich seems to have initiated the study of automorphism groups of affine space as infinite-dimensional algebraic groups \cite{Sha66}, making contact with the then also very active theory of algebraic groups; we will return to this observation momentarily.  Nevertheless, for $n \geq 3$ it seems safe to say the resulting automorphism group is understood to be extremely complicated (cf. \cite[\S 2.3]{Nagata1972AutomorphismGroup}).  
	
	Like many problems, progress on cancellation questions was initially relatively fast, before entering a relative lull as known techniques reached their perceived limits.  Indeed, by the end of the 1970s or beginning of the 1980s, many low-dimensional cases had been resolved using techniques of open algebraic geometry; reviewing these results, one might argue that the distinction between the biregular cancellation problem and Zariski's problem is itself historically constructed.  To phrase it differently, there is a tight connection between the biregular and birational theory of algebraic curves.  Without going into details, affine space of dimension $\leq 2$ was seen to be cancellative, i.e., if $X$ is a (non-singular) affine variety of dimension $\leq 2$ such that $X \times {\mathbb A}^m \cong {\mathbb A}^{\dim X + m}$, then $X \cong {\mathbb A}^{\dim X}$; we mention the work of subsets of Fujita, Iitaka, Kambayashi, Miyanishi, Russell and Sugie \cite{Fujita1979,IitakaFujita1977,MiyanishiSugie1980Cylinderlike,Russell1981AffineRuled, Kambayashi1980}, among numerous others.  Crachiola and Makar-Limanov later gave an algebraic proof for the affine plane \cite{CrachiolaMakarLimanov2008AlgebraicProof}.
	
	What expectations existed for the biregular cancellation problem in higher dimensions: should affine space ${\mathbb A}^n$ be cancellative for $n \geq 3$?  Expectations were negotiated by links between the cancellation question and related questions in affine algebraic geometry, which were also studied around the same time; we highlight here several key directions. 
	
	\subsubsection*{Forms of affine space, related fibrations and residual coordinates}
	The framing above in terms of automorphism groups was not accidental: from the outset, questions about automorphism groups grew up alongside questions about the structure theory of algebraic groups, e.g., existence of forms over non-closed fields, as well as questions about classifications of algebraic varieties.  Stepping back in time from the above narrative slightly, note that around 1957, Maxwell Rosenlicht showed that there is only one form of the additive group $\mathbb{G}_a$ over a perfect field, and observed that non-trivial forms could appear over imperfect fields \cite{Ros57}.  Explicitly, he observes that if $F$ is a field having characteristic $p>2$, then the subgroup $G$ of the plane $\mathbb{G}_a \times \mathbb{G}_a$ over the field $k = F(t)$ given by the equation $y^p-y=tx^p$ is ``defined over $k$ and is biregularly isomorphic to $\mathbb{G}_a$ over the field $k(t^{\frac{1}{p}})$''.  
	
	A theoretical apparatus grew to envelop Rosenlicht's results: separable forms and Galois cohomology.  By 1970, Peter Russell made a much broader study of forms of $\mathbb{G}_a$ over an arbitrary field \cite{Russell1970FormsAffineLine}.  In 1972, without mentioning Russell's paper, Brynski writes: ``The problem of determining the forms of $k[X]$ is easy'' \cite{Brynski1972}; he then goes on to study separable forms of the affine line over Noetherian local rings.
	
	Forms of the affine plane were studied by Shafarevich in the 1960s; his work is summarized in \cite{Sha66}, which introduces a notion of ``infinite dimensionality'' for algebraic groups, roughly what we would now call ind-algebraic varieties.  Using this theory, Shafarevich states that there are no non-trivial separable forms of the affine plane.  Brynski builds on Shafarevich's results to claim that forms of the affine plane over discrete valuation rings with algebraically closed residue field are trivial, but Shafarevich's results proved controversial.\footnote{Tatsuji Kambayashi, in his review \cite{Kam79}, refers to Igor Shafarevich's {\em On some infinite-dimensional groups}~\cite{Sha66} as ``the great master's sole publication in English'' and describes it as ``the abstract of his talk at the International Symposium of Algebraic Geometry held in Rome in 1965. Apparently, however, he was prevented from attending the symposium, and his talk was cancelled. The abstract was published anyway, but has never since been followed up by another publication of the author.''  After explaining its five stated theorems in some detail he concludes that the results ``have been in the mathematical literature for a dozen years without any corroboration offered by anyone. At this point, questions about their validity would seem inevitable.''  In his follow-up \cite{Sha82}, which includes the seemingly unrepentant: ``I had hoped that hints contained in \cite{Sha66} would suffice for a skilled mathematician to develop the course of the argument''.  A more detailed recent treatment of the theory of infinite-dimensional algebraic groups can be found in \cite{FurterKraft2018}.}  Shafarevich's ideas were taken up by some of his students (see especially \cite[\S 4]{GD75}); Kambayashi wrote \cite{Kambayashi1975Forms} to clarify Shafarevich's results as well, but the latter makes no mention of the former.\footnote{The introduction to Kambayashi's {\em On the absence of nontrivial separable forms of the affine plane}~\cite{Kambayashi1975Forms} contains many comments on the state of the subject in 1975; in particular, he distances the results about forms of the affine plane from questions about infinite-dimensional groups, and rephrases the question of forms purely in terms of the Jung--van der Kulk presentation of the automorphism group of the plane.} 
	
	Several threads, not clearly related, appear in retrospect.  First, there were numerous questions about the structure of vector bundles over algebraic varieties, and one might ask after the relationship between affine space bundles and vector bundles, by comparison with corresponding questions in topology.  Exemplifying this thread, note that A. Iarrobino \cite{Iar73} constructed an example of a Zariski locally trivial affine space fibration with section over the projective line that fails to be a vector bundle.  Second, building on the analysis of algebraic groups, unipotent group schemes over more general bases were studied by two groups including Kambayashi, Miyanishi and Takeuchi \cite{KMT74} and Dolgachev and Weisfeiler \cite{VeisfeilerDolgachev1974Unipotent}.  The detailed study of the latter paper included a number of structural conjectures to which we will return later.  The question of forms of the affine line was taken up by other authors.  Kambayashi and Miyanishi classified forms of the affine line \cite{KambayashiMiyanishi1977Formsaffineline} and then extended their study to affine line fibrations over more general bases \cite{KambayashiMiyanishi1978FlatFibrations}.  
	
	The situation for higher dimensional affine space fibrations was rather different.    One guide here was provided by Serre's problem on projective modules, which was resolved affirmatively by Quillen and Suslin \cite{Quillen1976ProjectiveModules,Suslin1976ProjectiveModules}.  Subsequent to this work, Bass, Connell and Wright gave an axiomatization of Quillen's approach \cite{BassConnellWright1977LocallyPolynomial} and deduced that ``locally polynomial algebras are symmetric algebras''; Suslin simultaneously and independently established this result \cite{Suslin1977Locally}.  Concretely, over an affine base, phenomena like that appearing in Iarrobino's example cannot occur: Zariski locally trivial affine space fibrations over an affine base are automatically vector bundles.  Nevertheless, thinking in the context of forms, Dolgachev and Weisfeiler had earlier raised questions about the nature of the Zariski local triviality assumption. 
	
	\begin{conjintro}[{\cite[Conjecture 3.8.5]{VeisfeilerDolgachev1974Unipotent}}]\label{conjintro:DW}
		If $S$ is a normal, locally Noetherian, integral scheme and $X$ is an affine $S$-scheme such that $X_s \cong {\mathbb A}^n_s$ for all $s \in S$, then $X$ is a form of ${\mathbb A}^n_S$ in the Zariski topology.
	\end{conjintro}
	
	This conjecture was discussed in the case $n = 2$ by Kambayashi, who, using the Abhyankar--Moh embedding theorem, van der Kulk's description of the automorphism group of the affine plane, and N\'eron blowing-ups, argued in \cite{Kambayashi1979Family} that every flat family of affine planes parametrized by a smooth curve over an algebraically closed field of characteristic zero is a Zariski-locally trivial plane bundle; the heart of the argument is the corresponding statement over a discrete valuation ring with algebraically closed residue field \cite[Thm.~2.1 and Cor.~2.5]{Kambayashi1979Family}.  In a note added in proof, however, Kambayashi reported a flaw in a step of that argument.  A. Sathaye later proved Kambayashi's claim, and in fact removed the hypothesis that the residue field be algebraically closed: if $R$ is a discrete valuation ring of equicharacteristic $0$ and $A$ is a finitely generated $R$-algebra that is a domain and whose generic and closed fibers are polynomial rings in two variables, then $A$ is a polynomial ring in two variables over $R$ \cite[Thm.~1]{Sathaye1983PolynomialRingDVR}.  In other words, affine plane fibrations over equicharacteristic $0$ discrete valuation rings are necessarily trivial.  Following Sathaye's terminology, given a commutative ring $R$, a finitely generated flat $R$-algebra $A$ will be called an affine space fibration over $R$ if the fiber of $A$ over every prime ideal ${\mathfrak p} \subset R$ is a polynomial ring.  T. Asanuma \cite[Corollary 3.5]{Asanuma1987PolynomialFibreRings} provided an explicit link between affine space fibrations over regular rings and cancellation problems: an affine space fibration over a regular ring $R$ is stably isomorphic to the symmetric algebra of a projective $R$-module; we discuss this further in Section~\ref{subsec:affine-modifications} below (see Theorem~\ref{thm:asanuma-stable-polynomiality}).  In relation to the work of Kambayashi and Sathaye above, Asanuma constructs over a mixed characteristic discrete valuation ring $R$, an affine plane fibration that is stably polynomial but non-polynomial \cite[Theorem 5.1]{Asanuma1987PolynomialFibreRings}.\footnote{In {\em On one-parameter family of affine planes}, Kambayashi \cite[3.4]{Kambayashi1979Family} communicates an example due to Vladimir Danilov and Boris Weisfeiler of an affine space fibration, explicitly given as a hypersurface in a polynomial ring in $3$ variables over a mixed characteristic DVR that is not known to be polynomial; Asanuma's examples are also of this form.}
	
	\subsubsection*{Rectification questions}	
	The references in Sathaye and Kambayashi's works above also suggest a different link, made more explicit in the work of Asanuma, between {\em rectification} questions and cancellation problems.  To describe this link, first recall that an embedding ${\mathbb A}^d_k \to {\mathbb A}^n_k$ is {\em rectifiable} if it is conjugate under an automorphism of ${\mathbb A}^n_k$ to the inclusion of a coordinate subspace.  Frequently, rectification is described in purely algebraic terms: is a surjection $k[x_1,\ldots,x_n] \to k[y_1,\ldots,y_d]$ equivalent under a polynomial automorphism to the standard projection onto the first $d$-factors?  In this guise, it is sometimes called {\em the epimorphism problem}.  If $n \geq 2d+2$, then by analogy with the weak Whitney embedding theorem, the Jelonek--Kaliman--Nori--Srinivas embedding theorem \cite{Jelonek1987ExtensionEmbeddings,Kaliman1991ExtensionIsomorphisms,Srinivas1991EmbeddingDimension} shows that any embedding is rectifiable (in fact, any two embeddings are equivalent by so-called elementary automorphisms), though mentioning this here is admittedly ahistorical.  
	
	Rectification questions were studied alongside cancellation problems and affine space fibrations in the 1970s. Rectifiability exhibits sharply different behavior depending on the characteristic of $k$, even in simple cases. For example, if $k$ has characteristic $0$, then the Abhyankar--Moh--Suzuki theorem \cite{AbhyankarMoh1975,Suzuki1974} shows that any embedding of ${\mathbb A}^1_k$ in ${\mathbb A}^2_k$ is rectifiable.  On the other hand,  if $k$ has characteristic $p > 0$, then there are non-rectifiable Segre--Nagata embeddings $\iota\colon {\mathbb A}^1_k \to {\mathbb A}^2_k$ \cite{Segre1957Corrispondenze,Nagata1971}.\footnote{The Abhyankar--Moh theorem is considered retrospectively in Peter Russell and Avinash Sathaye's {\em Forty years of the epimorphism theorem}~\cite{RussellSathaye2013}; other references discussing the characteristic $p$ situation include Tzuong-Tsieng Moh's {\em On the classification problem of embedded lines in characteristic $p$}~\cite{Moh1988} and Sathaye's {\em On linear planes}~\cite{Sathaye1976LinearPlanes}.}  
	
	If $k = {\mathbb R}$, then a celebrated theorem of A. Shastri \cite{Shastri1992} shows that any open knot type can be represented by a closed embedding ${\mathbb A}^1_{{\mathbb R}} \to {\mathbb A}^3_{{\mathbb R}}$; embeddings representing nontrivial knot types are not rectifiable for topological reasons: any rectification would unknot the embedding.  In fact, the coordinate-ring map corresponding to Shastri's parametrization $\tau\mapsto(\tau^3-3\tau,\ \tau^4-4\tau^2,\ \tau^5-10\tau)$ is surjective; over the real numbers it describes the trefoil knot; we will call it Shastri's embedding of the trefoil knot.  From this example it is also easy to build higher-dimensional non-rectifiable embeddings: the product of Shastri's embedding with the identity of ${\mathbb A}^n_{{\mathbb R}}$ is a closed embedding ${\mathbb A}^{n+1}_{{\mathbb R}} \to {\mathbb A}^{n+3}_{{\mathbb R}}$, and the knotting persists.  Indeed, the complement of its real points is the product of the complement of the trefoil with ${\mathbb R}^n$, so its fundamental group is the (nonabelian) trefoil group, whereas the complement of a coordinate subspace of codimension two has fundamental group ${\mathbb Z}$; a rectification would be a homeomorphism of ${\mathbb R}^{n+3}$ carrying one complement to the other.
	
	Asanuma observed that non-rectifiable embeddings of affine spaces yield stably polynomial algebras by an explicit construction \cite{Asanuma1987PolynomialFibreRings,Asanuma1994Nonlinearizable, Asanuma1999Nonlinearizable}. More precisely, if $\iota\colon {\mathbb A}^1 \to {\mathbb A}^n$ is a non-rectifiable embedding, then Asanuma built a sequence of affine varieties $X_{\iota,d}$ of dimension $n+1$, depending on a positive integer parameter $d$.  In addition, he showed that $X_{\iota,d}$ was stably isomorphic to affine space; see \cite[Corollary~4.2]{Asanuma1999Nonlinearizable}. He explicitly posed the question (see \cite[Remark 7.8]{Asanuma1999Nonlinearizable}) of determining whether $X_{\iota,d}$ (for $\iota$ corresponding to the Shastri embedding of the trefoil knot) is itself isomorphic to affine space.  By construction, these varieties are affine-space fibrations.
	
	If $\iota$ is a Segre--Nagata embedding, then, by means of a beautiful calculation, Neena Gupta showed \cite{Gupta2014} that $X_{\iota,d}$, which is a $3$-dimensional affine variety, fails to be isomorphic to ${\mathbb A}^3$, thus resolving the cancellation problem in the negative over fields of positive characteristic.\footnote{Initially, her example was built only in dimension $3$, but later work \cite{Gup14b} modifies the construction to generate examples in arbitrary dimensions $\geq 3$; see \cite{Gupta2022ZariskiCancellation} for a recent survey; the characteristic distinction is important to the discussion below.}  Gupta's examples thus yield counterexamples to the Dolgachev--Weisfeiler conjecture for affine plane fibrations over positive characteristic fields as well.  Moreover, Gupta's results portend a clear shift in expectations: it seems quite reasonable, in light of her work, to expect that the cancellation question admits a negative answer over fields having characteristic $0$ in dimension $\geq 3$.
	
	\subsubsection*{Linearization questions}
	Another thread highlighted by Kraft is the linearization problem for group actions on affine space: if $G$ is a finite group acting on ${\mathbb A}^n$, is the action conjugate under the automorphism of ${\mathbb A}^n$ to a linear action?  A positive answer to this version of the linearization conjecture implies a positive answer to the cancellation conjecture.  In fact, one can consider the linearization problem for more general algebraic groups, e.g., the multiplicative group ${\mathbb G}_m$ or linearly reductive group schemes.  Kambayashi thus makes the following conjecture.
	
	\begin{conjintro}[{\cite[Conjecture 3.1]{Kam79b}}]
		Let $G$ be a linearly reductive algebraic group acting regularly on ${\mathbb A}^n$. Then, $G$ has a fixed point, say $P$, and the action of $G$ is linear with respect to a suitable coordinate system of ${\mathbb A}^n$ having $P$ as its origin. 
	\end{conjintro}
	
	Of course, it is easy to see that a positive resolution of the linearization conjecture for $\mathbb{G}_m$ implies a positive answer to the cancellation question (the fixed point locus of a linear $\mathbb{G}_m$-action being a coordinate subspace).  In small dimensions, the known structure of the automorphism group of the affine plane allows one to answer the linearization question affirmatively.  In the case of the multiplicative group actions on the plane, this conjecture was answered affirmatively in work of Gutwirth \cite{Gut62}, but Kambayashi treated the more general $n = 2$ case of his conjecture \cite[Theorem 4.3]{Kam79b}.  In the course of investigation of the $n = 3$ case of the above conjecture over $\mathbb{C}$, M. Koras and P. Russell were led to various constructions of threefolds that were ``nearly'' affine space and posed the problem of distinguishing these varieties from affine space.\footnote{See Shulim Kaliman's {\em Actions of $\mathbb{C}^{*}$ and $\mathbb{C}_{+}$ on affine algebraic varieties}~\cite{Kal09} for a general survey about related questions about actions, not focusing on the linearly reductive group case.  For further discussion of the linearization problem in dimension $3$, see \cite{KaR82, KR86,KR89,KorasRussell1997,KKMR97} and \cite[\S 4]{Kal09} for an overview.} 
	
	Perhaps the most famous example is the variety $x + x^2y + z^2 + t^3 = 0$, now routinely referred to as the Russell cubic.  To show that the broader family of Koras--Russell $3$-folds were not isomorphic to affine spaces required development of new techniques and, in particular, the construction of a new invariant that could distinguish a variety from affine space.  In this case, one such invariant was produced by L. Makar-Limanov \cite{MakarLimanov1996Russell}: given an affine $k$-variety $X$, we can consider the subring $\ML_k(X) \subset k[X]$ defined as the intersection of the kernels of all $k$-linear locally nilpotent derivations; of course this is best-behaved if $k$ has characteristic $0$.  When $k$ has characteristic $0$, locally nilpotent derivations can be exponentiated to $\mathbb{G}_a$-actions.  If we consider the subgroup $\SAut_k(X)$ generated by $\mathbb{G}_a$-actions, then $\ML_k(X)$ coincides with the invariant ring for $\SAut_k(X)$.  From this point of view Makar-Limanov showed that this invariant for the Russell cubic coincided with $k[x]$ (in the given coordinate presentation).  Unlike the situation for Asanuma varieties attached to embeddings, it is not known whether the Russell cubic is stably isomorphic to affine space, so the question of whether it is a counterexample to cancellation is still open.
	
	\subsubsection*{Invariants, examples and counterexamples}
	As suggested above, attempts to answer these questions and establish related structure theorems have led to the construction of a host of varieties that are ``nearly'' affine space.  Several techniques have been studied to systematically build such varieties, but the one most relevant for this paper is the notion of an affine modification.  This construction is mentioned incidentally in early work of Zariski \cite[Theorem 4 Case (b)]{Zar43}, but was studied systematically in later work \cite[p. 197]{Davis1967}; Kaliman and Zaidenberg discuss their use in constructing varieties that are ``nearly'' affine space in \cite{KalimanZaidenberg1999AffineModifications} and a recent survey of constructions can be found in \cite{DMS23}.  Given an affine $k$-variety $X$, an affine modification centered at a closed subvariety $Z$, and along a principal divisor $D$, is obtained by blowing-up $X$ along $Z$ and then removing the proper transform of $D$; if $Z$ corresponds to an ideal $I \subset k[X]$ and $D$ is defined by an element $f \in k[X]$, then the affine modification is the $k$-algebra $k[X][It]/(1-ft)$.
	
	The constructions of Asanuma and Russell described above, admit interpretations in these terms; we can describe the modification procedure in a way that makes the relationship with affine space fibrations rather explicit.  One begins with an affine space, viewed as fibered over an affine line by means of a coordinate projection.  One can then take a sub-variety embedded in the fiber over $0$, say, perform a modification along this subvariety along a suitable divisor.  For example, the Russell cubic is obtained from ${\mathbb A}^3$, with coordinates $x,z,t$ viewed as fibered over the $x$-line, centered at the subvariety defined by $I=(x^2,\ x+z^2+t^3)$, along the divisor $x^2=0$.  Here the fiber over $0$ is not an affine space, but the ``book surface'' obtained as the product of the affine line and the cuspidal cubic curve $z^2 = t^3$.  Asanuma's construction is similar except one begins with an affine line embedded in an affine space.  
	
	In both of these constructions, a single modification is performed on a trivial family of affine spaces, along a center lying in the fiber over $0$: an embedded line in Asanuma's case, and a cuspidal curve in Russell's.  A broader, and slightly more complicated, class of constructions is obtained by performing several modifications in succession.  One can then allow nontrivial topology to appear at an intermediate stage, in the hope that a later modification will remove it again, much as a handle may be attached only to be cancelled by a later one (we return to this analogy below).  To do this in a controlled fashion, one needs control over the loci along which the modifications are performed: the fiber produced by the first modification should be a variety whose geometry, automorphisms and line bundles are well understood, so that one can choose the second center inside it and analyze the effect of that choice.  This is where Danielewski varieties enter, and it is worth pausing on why they occupy a central place in what follows.  In an unpublished 1989 preprint, Danielewski showed that the surfaces $xy=z^2-1$ and $x^2y=z^2-1$ are not isomorphic, even though their cylinders are \cite{Danielewski1989} (see also \cite{Fieseler1994}); these were the first counterexamples to cancellation among smooth affine surfaces, and his fiber product construction has been reused many times since.  Over the following decades, the surfaces $x^ny=P(z)$ and their generalizations proved unusually tractable: their automorphism groups and locally nilpotent derivations can be computed \cite{MakarLimanov2001SurfaceAutomorphisms,MakarLimanov2003DanielewskiLND,Daigle2003DanielewskiLND,Gaifullin2021DanielewskiVarieties}, their isomorphism classes and embeddings have been classified in many cases \cite{Dubouloz2005,Dubouloz2006Embeddings,FreudenburgMoserJauslin2003Embeddings,Pol09,MoserJauslinPoloni2021}, and the class has been enlarged in several directions \cite{Wilkens1998Cancellation,Dubouloz2007DanielewskiVarieties,GuptaSen2019DoubleDanielewski,GhoshGupta2023Asanuma,SunZeng2023DoubleDanielewski,Evdokimova2026MultiDanielewski}.  For surfaces, the question of which $\mathbb A^1$-fibered surfaces are cancellative has been studied systematically by Bandman and Makar-Limanov, by Masuda and Miyanishi, and by Flenner, Kaliman and Zaidenberg \cite{BandmanMakarLimanov2005Nonstability,MasudaMiyanishi2005PseudoPlanes,FlennerKalimanZaidenberg2022Cancellation}.  In higher dimensions, noncancellation is known for contractible threefolds \cite{DuboulozMoserJauslinPoloni2011Noncancellation}, for factorial threefolds \cite{FinstonMaubach2008Factorial}, and for open subsets of affine space \cite{Jelonek2009Cancellation,Dubouloz2011AffineOpenSubsets}; positive results under non-uniruledness hypotheses go back to Dry{\l}o \cite{Drylo2007NonUniruledness}.  As a consequence, many people have studied them.  It is unclear whether there is a precise {\em mathematical} reason for their prominence; we do not know that they are more representative of the geography of affine varieties than other families.  The social reasons, by contrast, are plain: they supplied early systematic counterexamples to cancellation phenomena, a growing toolkit has made them computable, and a community has accumulated expertise in handling them.
	
	Theorem~\ref{thmintro:firstformulation} grows out of a counterexample to cancellation over $\mathbb C$ that appeared in a preprint released by OpenAI \cite{Ope26}, where it is given without a geometric interpretation.  In light of the preceding paragraph, it is perhaps not surprising that this example also passes through Danielewski surfaces.  We rework it in Section~\ref{mbc:section}, and from the point of view of affine modifications it can be described as follows.  Suppose we begin with ${\mathbb A}^4$ with coordinates $s,x,y,z$.  We can embed the famous Danielewski surface $D$ defined by $\Delta:=xy-z(1+z)=0$ in the hyperplane $s=0$ of ${\mathbb A}^4$.  We first consider the affine modification of ${\mathbb A}^4$ along the ideal $\langle s^3,\Delta\rangle$ relative to the divisor $s^3$.  This modification defines a family over ${\mathbb A}^1$ (the $s$-line) whose non-zero fibers are ${\mathbb A}^3$, but where the zero fiber is $D \times {\mathbb A}^1$.  This variety is not even {\em stably} isomorphic to ${\mathbb A}^4$; this Danielewski surface is isomorphic to $SL_2/\mathbb{G}_m$ (thus homotopy equivalent to ${\mathbb P}^1$), which has non-trivial Euler characteristic.  We would like to further modify this variety to make the fiber over $0$ again an affine space.  To this end, we again follow Asanuma's idea: even though we do not know whether embeddings of ${\mathbb A}^2$ in ${\mathbb A}^3$ are rectifiable, recent work of Blanc--van Santen \cite{BS19} shows that there are embeddings of ${\mathbb A}^2$ in $SL_2$ that can be non-rectifiable in a suitable sense; such embeddings can also be manufactured for Danielewski varieties, which are closely related to $SL_2$.  By choosing an ``interesting'' embedding ${\mathbb A}^2 \to D \times {\mathbb A}^1$, and then performing an affine modification, we can then make the resulting special fiber ${\mathbb A}^3$.  Theorem~\ref{thmintro:firstformulation} can be viewed as a variation on this construction: $\Delta$ can be replaced by more complicated Danielewski surfaces defined by equations of the form $x^ny = p(z,x)$ for suitable polynomials $p$, and the embedding of ${\mathbb A}^2$ in this variety can also be varied.  With this context at hand, we can then rephrase the non-polynomiality assertion in Theorem~\ref{thmintro:firstformulation} in the following way.
	
	\begin{thmintro}[Theorems~\ref{mbc:thm:main} and~\ref{mbc:moduli:theorem}]
		\label{thmintro:nontrivial-ML}
		With the notation of Theorem~\ref{thmintro:firstformulation}, the following statements hold for every $\mathbf c\in k^{n-2}$:
		\begin{enumerate}[noitemsep,topsep=1pt]
			\item The morphism $\Spec B_{\mathbf c,\rho}\to\Spec k[s_1,\ldots,s_r]$ is a smooth affine-space fibration of relative dimension three.
			\item There is a $k[s_1,\ldots,s_r]$-algebra isomorphism $B_{\mathbf c,\rho}[\lambda]\cong k[s_1,\ldots,s_r,t_1,\ldots,t_4]$.
			\item $\ML_k(B_{\mathbf c,\rho})=k[s_1,\ldots,s_r]$.
		\end{enumerate}
		Thus $B_{\mathbf c,\rho}$ is not a polynomial ring over $k$, although it becomes one after adjoining a single variable. These examples witness the failure of biregular cancellation, and the corresponding fibrations give counterexamples to the Dolgachev--Weisfeiler conjecture.
	\end{thmintro}
	
	The varieties in Theorem~\ref{thmintro:firstformulation} have dimension at least four.  Over fields of characteristic zero, the cancellation problem in dimension three remains open, and the methods of this paper cannot settle it; we collect this and other open questions in Section~\ref{subsec:open-questions}.
	
	\begin{remintro}
		There is another way to view this construction, which some might find helpful in organizing the examples: affine modifications behave like the handle attachments of differential topology, and in the limited setting we need, this can be made precise in motivic homotopy theory (see Section~\ref{subsec:affine-modifications}, especially Proposition~\ref{prop:modification-homotopy} and the table following it).  In the example above, the first modification replaces the fiber ${\mathbb A}^3$ over $s=0$ by the cylinder over the Danielewski surface $xy=z(z+1)$, and turns ${\mathbb A}^4$ into a variety with the motivic homotopy type of the motivic sphere $S^{4,2}$.  The second modification replaces that cylinder by an affine space, attached along a plane, and so cancels the sphere: the result is ${\mathbb A}^1$-contractible, as it must be, since its cylinder is an affine space.  The plane meets the divisor $\{x=z=0\}$ in the cusp $\sigma^2+u^3=0$ in plane coordinates $(\sigma,u)$, whose link at infinity is the trefoil knot.  The picture is close to Mazur's construction of contractible $4$-manifolds, in which a $2$-handle is attached so as to cancel a $1$-handle homotopically: the result is a ball when the attaching circle is unknotted, and a Mazur manifold $W$, with $W\not\cong B^4$ but $W\times[0,1]\cong B^5$, when it is knotted.\footnote{For handle decompositions and the cancellation of handles, see John Milnor, {\em Lectures on the h-cobordism theorem} \cite{Milnor1965hCobordism}, and, in dimension four, Robert Gompf and Andr\'as Stipsicz, {\em 4-manifolds and Kirby calculus} \cite{GompfStipsicz1999}.  Mazur's construction is in {\em A note on some contractible 4-manifolds} \cite{Mazur1961}; the name ``Mazur manifold'' goes back to Selman Akbulut and Robion Kirby, {\em Mazur manifolds} \cite{AkbulutKirby1979}.}  
		
		In our setting, the role of the knotting is played by the geometric rigidity of the plane: no nontrivial additive group action on the special fiber preserves it (Corollary~\ref{mbc:cor:plane-rigid} and Proposition~\ref{mbc:prop:SAut}).  The invariants built from additive group actions detect exactly this rigidity, and they disappear after one stabilization, just as knotted attaching circles become unknotted after taking the product with an interval.  Replacing the cusp by other curves, or the surfaces by higher-dimensional analogues, produces attaching loci whose links at infinity are other torus links or Brieskorn manifolds; we will return to these examples in future work.  None of our proofs depends on this point of view.  The analogy cuts in a familiar direction.  In geometric topology, handle decompositions guide the construction of contractible manifolds and give necessary conditions for contractibility, though they do not decide whether a contractible open manifold is homeomorphic to Euclidean space.  Likewise, the point of view helps to organize the existing examples and to produce new ones.
	\end{remintro}
	
	By the Asanuma algebra attached to a closed immersion $\iota\colon {\mathbb A}^m \to {\mathbb A}^n$ with associated ideal $I_{\iota}$, we will mean the algebra $A_{\iota,d}=k[x_1,\ldots,x_n][s,I_\iota/s^d]$; this is the subalgebra of $k[s,s^{-1},x_1,\ldots,x_n]$ generated by the polynomial ring and the elements $f/s^d$, $f\in I_\iota$.  Inspired by Gupta's work, it is natural to hope that Asanuma varieties might produce counterexamples to cancellation in characteristic $0$.  The following result concerns \emph{flexibility}.  Recall that $\SAut_k(X)$ is the group of automorphisms generated by additive group actions.  A smooth irreducible affine variety $X$ of dimension at least two is flexible precisely when $\SAut_k(X)$ acts infinitely transitively (``very transitively,'' in the terminology of Kaliman and Zaidenberg) on $X$: any finite tuple of distinct points can be carried to any other such tuple of the same length by an element of $\SAut_k(X)$.  Several equivalent formulations, in terms of tangent spaces and locally nilpotent derivations, are recalled in Section~\ref{subsec:flexibility}.  Flexibility is considerably stronger than triviality of the Makar-Limanov invariant.  Since $\ML_k(X)$ is the ring of $\SAut_k(X)$-invariant functions, a variety on which $\SAut_k(X)$ acts transitively certainly has $\ML_k(X)=k$; but there are varieties with trivial Makar-Limanov invariant on which $\SAut_k(X)$ has fixed points, and these are not flexible.
	
	\begin{thmintro}[Theorem~\ref{thm:general-embedding-flexible} and Theorem~\ref{thm:russell-cylinder-flexible}]
		\label{thmintro:trivial-ML}
		If $k$ is algebraically closed of characteristic zero, then the following hold.
		\begin{enumerate}[noitemsep,topsep=1pt]
			\item If $\iota\colon\mathbb A^m_k\hookrightarrow\mathbb A^n_k$ is a closed immersion with $m\geq1$ and $n-m\geq2$, then $\Spec A_{\iota,d}$ is flexible for every $d\geq1$.
			\item If $e\geq3$ is an odd integer, then the cylinder $\Spec k[x,y,z,t,w]/\langle x+x^2y+z^2+t^e\rangle$ over the corresponding Koras--Russell threefold of the first kind is flexible.
		\end{enumerate}
		In particular, all these varieties have trivial Makar--Limanov invariant.
	\end{thmintro}
	
	\begin{remintro}
		\label{remintro:trivial-ML}
		For the Asanuma algebras, the equality $\ML_k(A_{\iota,d})=k$ holds over every field of characteristic zero, without the algebraic-closure hypothesis (Theorem~\ref{thm:general-embedding-ML}); in particular, it holds for every closed immersion $\mathbb A^1_k\hookrightarrow\mathbb A^3_k$.  In some cases, much more is true.  Several of Shastri's embeddings, including those of the trefoil and the figure-eight knot, are rectifiable over $\mathbb C$, and an automorphism of the ambient space rectifying $\iota$ identifies the Asanuma algebra $A_{\iota,d}$ with that of a coordinate embedding, which is a polynomial ring.  For these embeddings, the complex Asanuma varieties are therefore affine spaces, a conclusion far stronger than flexibility or the triviality of the Makar-Limanov invariant.  The content of Theorem~\ref{thmintro:trivial-ML} for Asanuma varieties therefore lies with the embeddings that are not known to be rectifiable over $\mathbb C$.  Over $\mathbb R$, by contrast, Shastri's knotted embeddings cannot be rectified, and the question becomes whether the corresponding real Asanuma varieties are nontrivial forms of affine space; neither flexibility over $\mathbb C$ nor the Makar-Limanov invariant can detect this.  We will return to these rectifications in later work.
		
		Over $\mathbb C$, the second named author proved triviality of the Makar-Limanov invariant of the cylinder over the Russell cubic \cite[p.532, Theorem]{Dubouloz2009RussellCylinder}, and later showed more generally that the cylinders over all Koras--Russell threefolds of the first kind have trivial Makar-Limanov invariant \cite[Cor.~4]{Dubouloz2011AffineOpenSubsets}.  Poloni has since shown that the cylinder over the Russell cubic is in fact flexible \cite{Poloni2026RussellCylinder}; see also Theorem~\ref{thmintro:trivial-ML}.
	\end{remintro}
	
	\subsection{Process-orientation in mathematical practice}
	\label{subsec:process-orientation}
	In one respect, the exposition above already departs from what might be regarded as a ``standard'' {\em results}-focused account that opens most mathematical papers: we have spent considerable time on the context in which the results acquire their meaning.  The introduction is the one place in a mathematics paper where such a discussion is ordinarily permitted, though its length may leave some readers wondering why we have given so much space to context.  Yet even as we have tried to situate the results in their history, we have said little about how they were obtained, downplaying the importance of {\em processes} and leaving us open to criticism by those interested in mathematical practice.  The process behind this paper is not one process but several, and it is also a story about tools: about which techniques could be brought to bear on the problem, which of them failed, and what it meant when they did.
	
	Undoubtedly the cancellation problem is tantalizing because of the simplicity of its formulation.  Yet as the preceding discussion hopefully made clear, the problem would have remained an isolated curiosity without the broad interest of numerous groups---the cultural context---that served to make the problem itself meaningful.  While the fact that related problems have proven accessible serves as a beacon of hope that the available techniques could be pushed just a little further, this belief comes coupled with a certain reticence borne of the fear of embarking on a long calculation without some guarantee of payoff.  New tools perturb expectations and evidently force reevaluation of the aforementioned tradeoff; from that point of view Alpoge's tweet \cite{Alpoge2026JacobianTweet} presenting a claimed negative resolution of the Jacobian conjecture, explicitly identified as lying in the circle of problems described above by Kraft, provided the most recent stimulus for this pursuit.
	
	Perusing the vast (and growing) literature about cancellation problems leads to the conclusion that {\em the} cancellation question is but one concrete manifestation of a broader (and open-ended) exploration of the geography of non-singular affine algebraic varieties.  From this vantage point, a resolution of the cancellation problem should serve as a witness to the fact that either we have new tools available, or we have more effectively utilized older tools.  This paper attempts to record, as completely as we can, what the available tools say about the characteristic zero candidates for counterexamples that have accumulated in that literature.  The investigation leading to it was what we might describe as ``computationally motivated'': in a strong sense, it was made possible by a computational insight.  However, if presented in what has become the standard form of contemporary mathematical exposition, those insights would be rendered at best less visible and at worst invisible.  The subsequent discussion may be viewed as one response to a reading of Demazure's statement from his paper {\em R\'esultants, discriminants}:
	\begin{quote}
		A calculation is always more general than the theoretical framework within which it is confined at a given time.\footnote{He writes: ``Un calcul est toujours plus g\'en\'eral que le cadre th\'eorique dans lequel on l'enferme \`a une p\'eriode donn\'ee'' \cite[p. 336]{Demazure2012}.}
	\end{quote}
	We mention this because it represents what we think is a common experience in mathematics, but it bears repeating in the LLM era, especially to those not familiar with mathematical practice.
	
	\subsubsection*{Searching for an obstruction}
	All of us had been thinking about different aspects of cancellation for some time, some of us for almost twenty years.  Shastri's embeddings brought several of these interests together.  Matthias Wendt and Thor Wittich and, independently, Aravind Asok each set out to compute a pair of generators for the Shastri ideal, for different reasons: for Wendt and Wittich, explicit generators were needed for computations related to motivic Alexander polynomials (see \cite{WendtWittich2026AlgebraicKnots}), whereas Asok was the one who thought he could use them to prove that the Makar-Limanov invariant of the associated Asanuma variety is nontrivial.  Asok's attempt had two intended phases: a) get a good working description of the Asanuma variety associated with the Shastri ideal by understanding that ideal in sufficient detail, and b) find an invariant that could distinguish the resulting variety from affine space.  These two phases also carried quite different psychological weight: {\em a priori}, it seemed impossible to complete the second without satisfactorily completing the first.
	
	The Shastri ideal defines a codimension $2$ lci subscheme of ${\mathbb A}^3$; since this subscheme is isomorphic to the affine line, its normal bundle is trivial and can be extended to the ambient ${\mathbb A}^3$.  By the Hartshorne--Serre correspondence, such a subscheme gives rise to a rank $2$ vector bundle on ${\mathbb A}^3$ \cite{Serre1960ProjectiveModules, Arrondo2007HomemadeHartshorneSerre}; by the Quillen--Suslin theorem, that bundle is trivial, and the ideal is therefore $2$-generated.  Proving existence of a pair of generators is straightforward.  By contrast, finding a specified pair is nowhere near so straightforward as it might seem, and renders the word {\em explicit} in this search quite loaded.  Asok assumed, as one might, that finding an explicit pair would amount to appealing to a known algorithmic implementation of the Quillen--Suslin theorem, e.g., \cite{LogarSturmfels1992QuillenSuslin}.
	
	Asok used GPT-5.6 Sol with Codex to guide the search.  In practice, the model delegated the actual computational algebra to Macaulay2 and served to orchestrate the search, e.g., by managing memory.  It did not, however, steer itself: left to its own devices, the computation would usually end up cycling, and getting it back on track required repeated intervention.  The effort was intense, taking almost fifteen days.  It eventually succeeded, and the retained certificate is available on request, but the nature of the success deserves qualification: the output was a certified finite formula for a pair of generators, without writing down any sums of monomials, and initial attempts to ``flatten'' it into sums of monomials were unsuccessful.  The size of the output led to something of a crisis.  If the output was not human readable, what good was it?  One mathematical light illuminated the path: the Asanuma variety is defined in terms of the ideal, not a specific presentation of it, so a computation about that variety should in principle be derivable from any presentation.  A byproduct of the search was a collection of explicit identities, most easily expressed in terms of Dickson or Chebyshev polynomials (GPT made this observation ``on its own'', though there is literature describing the Shastri ideal in these terms), which give a three-generator ``graph'' presentation of the Shastri ideal, a presentation of its conormal bundle, and a hypersurface presentation of the Asanuma variety.  These identities do {\em not} depend on the explicit pair of generators.  Nevertheless, knowing that an explicit pair existed cleared an enormous psychological hurdle.
	
	The second phase was directed by a belief: that the Asanuma variety of the trefoil was a counterexample to cancellation, so that every locally nilpotent derivation should fix the modification parameter $s$.  The argument went through two versions.  The first adapted Gupta's strategy: it used two filtrations, and replaced her ``curve lemma'' by a surface version.  The second, more global but also more computational, culminated in an enumeration of possible highest-degree cancellations in an expanded hypersurface equation, the fourteen-case argument.  We explain below how each broke down, and Section~\ref{subsec:discarded-ML-history} records the distinction between what the programs checked and what the proposed reductions failed to establish.  A host of other invariants of the Asanuma varieties were computed along the way, including substantial calculations of Lie algebra cohomology; those calculations will appear separately.
	
	\subsubsection*{Tools that worked, and tools that did not}
	In retrospect, the most striking feature of this phase is what it says about tools.  Computing a Makar-Limanov invariant has long been regarded as an undertaking one does not begin lightly: the calculations were expected to take a long time, and their payoff was uncertain, so that people were almost afraid to try without a compelling reason to expect success.  The original approach of this project, attempting such a computation more or less directly on a variety whose very presentation had only just been made explicit, suggested that something in this calculus of cost and payoff had shifted.  What the calculations then revealed was equally striking.  The techniques that resolved the cancellation problem in positive characteristic---Makar-Limanov and Derksen invariants, computed through exponential maps and degree filtrations---are not useless in characteristic zero, but they are blind to the candidates we started with.  For the characteristic zero Asanuma varieties, the Makar-Limanov invariant is trivial for every embedding of codimension at least two (Theorem~\ref{thm:general-embedding-ML}), and they are even flexible (Theorem~\ref{thm:general-embedding-flexible}).  The same is true of the cylinders over Koras--Russell threefolds.  What distinguished Gupta's examples was, in part, an inseparability phenomenon with no characteristic zero analog.  On the other hand, the same invariants are exactly what is needed for a different family of candidates, obtained by modifying Danielewski cylinders, which we discuss below: our proof that these varieties are not affine spaces is a Makar-Limanov computation, whereas the argument given for the example of \cite{Ope26} rests on a computation of the Derksen invariant, so the two proofs differ already in the invariant they use, although our computation of the Makar-Limanov invariant itself passes through the Derksen invariant, via the kernel containment of Proposition~\ref{mbc:prop:invariants}.
	
	\subsubsection*{Joining forces}
	On August 22, 2026, Asok shared a very preliminary draft, built around the first version of this argument, with Wendt and Wittich and with Dubouloz.  Wendt and Wittich replied the same day, and their reply made the overlap plain.  They had been working on essentially the same questions, with similar techniques, and had also tried, without success, to use GPT to find generators.  What did work was to return to Boraty\'nski's work on complete intersections \cite{Boratynski1978SetTheoretic,Boratynski1980Murthy}.  Wendt and Wittich adapted several steps from those arguments for computation in Macaulay2, and with this approach they found a surprisingly small pair of generators for the trefoil ideal.
	
	Dubouloz replied on August 25, prompted in part by an exchange with Pierre-Marie Poloni the same day.  He pointed out the 2015 thesis of Julio C\'esar Urenda-Casta\~neda \cite{UrendaCastaneda2015Algorithmic}, which already gives a two-generator presentation of the Shastri ideal, explained that the hypersurface presentation of the Asanuma variety is an instance of an elementary classical construction going back to van den Essen, and observed that such hypersurfaces generally have trivial Makar-Limanov invariant.  In response, Asok acknowledged a gap in the crucial Makar-Limanov calculations: the surface version of Gupta's curve lemma reduced the problem not to a finite computation but to finitely many ``normal forms'', which he believed, but could not prove, could all be eliminated (see Section~\ref{subsec:two-filtration-estimates}).  After these exchanges, Asok, Dubouloz, Wendt and Wittich agreed to join forces, and settled into a pattern of meeting every couple of weeks to discuss how the situation had changed.
	
	On August 29, Asok circulated a new version that reinstated all the claims, with the more global and more computational fourteen-case argument.  In the same message, he invited Wendt and Wittich to join as coauthors, raised the same possibility with Dubouloz, and admitted that he was no longer sure what ``being first'' meant.  Dubouloz then set about triangulating the new argument, in the sense of Mahowald's advice recalled in Section~\ref{subsec:computational-verification}.  On September 5, he sent Asok a note summarizing what the classical literature on affine geometry already said about rectifiability of embeddings of ${\mathbb A}^1$ in ${\mathbb A}^3$, observing that the key ingredients of the strategy for the trefoil transfer to any closed immersion, and asking whether the switch to a balanced presentation of the hypersurface affected the feasibility of the calculations.  Asok reran the algorithm after that change of variables the same morning, and the old method collapsed.  A small localization and a further change of variables reduced the problem to a cylinder over a Danielewski variety, where clearing denominators produced an explicit derivation moving $s$.  Nothing about this was special to the trefoil, and by September 6 it had become an elementary argument that the Makar-Limanov invariant of the Asanuma algebra attached to any embedding of ${\mathbb A}^1$ in ${\mathbb A}^3$ is trivial.  In short order, it gave proofs that the Makar-Limanov invariant is trivial and that the variety is flexible for every Asanuma variety attached to an embedding of codimension at least two (Theorems~\ref{thm:general-embedding-ML} and~\ref{thm:general-embedding-flexible}).  By September 7, Asok had also adapted results of Dubouloz, Moser-Jauslin and Poloni \cite{DuboulozMoserJauslinPoloni2010} to prove that the cylinder over the Koras--Russell threefold is flexible, and had begun to describe the evolving draft as a ``cancellation diary''.  Poloni had in fact already proved that the cylinder over the Russell cubic is flexible: he described the result to Dubouloz on August 18 and sent him the derivations on August 24, and his preprint appeared on September 12 \cite{Poloni2026RussellCylinder}.  The earlier work was not wasted: the hypersurface identities, changes of coordinates and programs it had produced are what made the rerun possible.  Different subsets of the authors have been working together for a long time, and this paper is the result of the conversations that followed.
	
	\subsubsection*{An example from elsewhere}
	The public release of an OpenAI preprint on October 6, 2026, presenting an explicit counterexample to cancellation over $\mathbb C$ \cite{Ope26}, complicated matters in ways that were not purely mathematical.  On the one hand, it reinforced a belief we had come to share: that a tremendous reorganization of parts of affine algebraic geometry, whether or not one wants to call it progress, is now possible with computational assistance.  On the other hand, we were disappointed not to have been first, a disappointment we record because it sits uneasily with views we profess elsewhere in this paper.  That unease is itself instructive.  Being first is fine, but ``first'' means nothing without a community that cares enough to examine, validate and absorb a result.\footnote{``First'' has always been complicated in mathematics.  Priority as it was understood at the time differs from priority reconstructed in retrospect, and claims that so-and-so ``really'' came up with an idea are often of the second kind, which tends to reinforce teleological biases.  Who ``really'' came up with Galois theory: Lagrange, Ruffini, Abel, Galois, or those, from Jordan to Dedekind and Artin, who gave it the form in which it is now taught?  Historically, ``first'' is rarely the interesting question \cite{Asok2024ConstructingProjectiveModules}, but mathematicians often insist on it, especially if they believe that mathematics evolves logically.  None of this makes priority meaningless; it does mean that priority is assigned by a community, and that its meaning depends on that community.}  The example of \cite{Ope26} came from a different family than the varieties we had been studying, and in Section~\ref{mbc:section} we rework it: we give it the geometric interpretation sketched above, and place it among the other candidates by generalizing it in several directions.  We offer this not as a competing claim but as an instance of the validating and contextualizing work that, we argue in Section~\ref{sec:cohomology-computation-history}, deserves to be recognized as part of mathematical production.  Mathematics has a long tradition of commentary, running from Bh\=askara~I's seventh-century commentary on the mathematical chapter of \=Aryabha\d{t}a's \=Aryabha\d{t}\={\i}ya \cite{Keller2006} to the expository reports of the early S\'eminaire Bourbaki; reworkings of earlier results are one form it takes, and the present investigation can be viewed in that sense.
	
	The rectification questions had already taken a different turn. Over the course of several days in early September, Wendt and Wittich, working with GPT-6 Astra, discovered the triviality of various motivic invariants of knot complements, which indicated that some algebraic embeddings might be rectifiable over the complex numbers. In subsequent work, carried out in September and October using GPT-6 Astra and Claude Opus 5.5, they found several algebraic knot embeddings, including Shastri's trefoil and a figure-eight embedding, became rectifiable over $\mathbb C$ (see Remark~\ref{remintro:trivial-ML}).\footnote{A.~S.~Frolov and I.~S.~Dorofeev subsequently gave explicit polynomial rectifications of Shastri's trefoil and of a figure-eight knot, defined over $\mathbb Z[a]/(a^2-a+1)$ \cite{FrolovDorofeev2026Rectifiability}.}  These examples complicate the rectification questions themselves; we will discuss them, and how they came to light, elsewhere.  Over $\mathbb R$, however, the trefoil is knotted, and its embedding cannot be rectified.  Thus the Asanuma variety that started the whole investigation, as a hoped-for counterexample to cancellation, is a real variety that becomes affine space after complexification, i.e., a $\mathbb C/\mathbb R$-form of $\mathbb A^4$.  Whether it is a trivial form is a question we must still decide, bringing us back to questions about forms discussed above.  In yet another twist of the story, a variation of Asanuma's construction, combined with complex-rectifiable embeddings, can indeed produce examples of non-trivial real forms of affine 4-space; these too will be discussed elsewhere. 
	
	\subsubsection*{Several authors, several intentions}
	Each of the authors came to the cancellation problem for different reasons, and the paper is not what any of us set out to write; we record those reasons briefly here.
	
	Asok's and Wendt's interests stem not from any fondness for available techniques in commutative algebra or affine algebraic geometry, but from a hope that one could employ new homotopical techniques in algebraic geometry based on an analogy with the topology of open contractible manifolds.\footnote{See, e.g., \cite{AsokDoran2007, AsokOstvaer2021}; at least in Asok's estimation, this analogy has proven less useful for the cancellation problem than it was hoped.}  That hope led to the search for an obstruction described above.
	
	Wendt's interest was reignited when Wittich contacted him in 2021 to talk about his PhD thesis, whose goal was to compute operations on Milnor--Witt K-theory. Asok and Wendt have long known that these are relevant for rectification questions, and since then Wendt and Wittich have been thinking about various ideas surrounding rectification and cancellation. These have since 2023 grown into several active projects, the first of which has recently appeared \cite{WendtWittich2026AlgebraicKnots}.
	
	Dubouloz has been working on affine geometry problems, among which Cancellation Problem its variants and extensions in several contexts since his doctoral dissertation, initially using “traditional” methods that combined commutative algebra centered on the invariants of unipotent group actions with birational geometry techniques, before going on to explore the potential applications of motivic methods in this context. Observing and noting that it is essentially the rich and subtle arsenal of “classical” techniques developed and refined since the eighthies by the community of affine geometers that has enabled these spectacular recent advances constitutes a rather delightful return to the roots. 
	
	
	\subsubsection*{Re-orienting}
	The landscape of affine algebraic geometry has changed: plainly, the realm of possibilities and directions that one may now explore has expanded tremendously.  This paper is an attempt to re-orient ourselves within that landscape, using the new data.  Some long-standing candidates for counterexamples to cancellation turn out to be invisible to every classical invariant we know how to compute.  The variety attached to Shastri's trefoil, with which the whole investigation began, is not a counterexample to cancellation over $\mathbb C$ at all, but a real form of affine space whose triviality remains to be decided.  Meanwhile, counterexamples do exist in characteristic zero, in every dimension at least four and in families with arbitrarily many parameters, and the classical invariants, which are blind to the candidates we started with, are exactly what is needed to see them.  None of this was the destination any of us had in mind.
	
	The shift in the calculus of trying, described above, is part of this change.  What, then, does it mean to have a new technique?  One might argue that the calculations bear witness to the extent to which existing techniques can be pushed with computational assistance.  On the other hand, the history carries the suggestion that LLMs themselves constitute a new methodological apparatus.  How do we decide?  We do not try to decide here.  The final section asks a preliminary question: what information should a paper provide to help readers judge it, whether the question at hand is the novelty of its tools or something else entirely?
	
	\subsubsection*{Acknowledgments}
	Asok, going back to work with Brent Doran on ${\mathbb A}^1$-contractible varieties, has benefited from discussions with many people, including Fr\'ed\'eric D\'eglise, Jean Fasel, Neena Gupta, and Fabien Morel among others.  The approach taken here owes a lot to a conversation between Asok and Alexa McLain.  After he aired some initial frustrations and simultaneous optimism based on explorations with GPT-5.6 Sol, she suggested he try Codex in goal mode.  A much more detailed analysis of AI use appears in Section~\ref{subsec:costofcomputation}. Wittich thanks Jean Fasel, William Hornslien and Mikhail Zaidenberg for conversations about rectification in Grenoble. Wittich also thanks Paul Breiding, Holger Brenner, Joseph Cummings and Benjamin Hollering for their aid in the search for generators of the ideals of knotted embeddings. As indicated above, the ``generator search'' was a psychologically essential first---yet, in the end, largely irrelevant---step towards the construction described here.  
	
	The investigation itself rested on familiarity with a rather large literature on techniques of computing the Makar-Limanov invariant.  As the mathematical arguments changed, considerable work had to be done digesting and contextualizing them.  For comments on early versions of the concluding section, we thank Mike Hopkins, Shane Kelly and Akshay Venkatesh.  For numerous discussions around AI use in mathematics, we thank Michael Harris, Cary Malkiewich, Greta Panova, Kyler Siegel, Robin Sroka and Jesse Wolfson.  The subtitle was inspired by David Bessis, and we thank him for brief correspondence about the origin of the ``theorem economy'' framing.  We thank Pierre-Marie Poloni, who declined our invitation to join as a coauthor, for the comments described in Section~\ref{subsec:process-orientation} and for sharing his own account of the chronology.
	
	\subsubsection*{Notation/conventions}
	\begin{itemize}[noitemsep,topsep=1pt]
		\item If $R$ is a commutative ring, then $R^{[n]}$ denotes a polynomial ring in $n$ variables over $R$.  See the discussion of \hyperref[not:stable-polynomiality]{stable polynomiality}.
		\item If $A$ is a commutative $k$-algebra, then $\LND_k(A)$ denotes the set of locally nilpotent $k$-derivations of $A$. The Makar-Limanov invariant $\ML_k(A)$ is the intersection of their kernels; the Derksen invariant $\DK_k(A)$ is the subalgebra generated by the kernels of the nonzero ones. We omit $k$ when it is clear from context.  If $X = \Spec A$, then the group $\SAut_k(X)$ is generated by the additive group actions on $X$; see the \hyperref[not:lnd-invariants]{definitions in the preliminaries}.
		\item $A[I/h]$ is the subalgebra of $A[h^{-1}]$ generated over $A$ by $g/h$ for $g\in I$, where $I$ is an ideal of the domain $A$ and $h\ne0$. Its spectrum is the \hyperref[subsec:affine-modifications]{affine modification} of $\Spec A$ along $(h,I)$ relative to $h$.
		\item $A_{\iota,d}=R[s,I/s^d]$ is the Asanuma algebra of a closed embedding $\iota$ of affine spaces, where $I$ is its ideal in the ambient coordinate ring $R$. Here $s$ is the base coordinate and $X_{\iota,d}=\Spec A_{\iota,d}$; see Section~\ref{subsec:ML-vanishing}.
		\item $k[s_1,\ldots,s_r]$ is the base ring for the \hyperref[mbc:section]{two successive modifications}, and $\rho=s_1^{a_1}\cdots s_r^{a_r}$ defines the divisor on the base.
		\item $R$, $S_\rho$, $B_\rho$ denote, respectively, the coordinate rings of the cylinder over the Danielewski surface $\Delta=0$, the first modification, and the second modification. The first two rings are displayed in \eqref{mbc:eq:R}. The second center is the plane cut out by $f$ and $\eta$ from \eqref{mbc:eq:subalgebra}; adjoining $F=f/\rho^e$ and $J=\eta/\rho^e$ to $S_\rho$ gives $B_\rho$.
		\item $Y_{\mathbf c,\rho}=\Spec B_{\mathbf c,\rho}$ denotes the member of the family \eqref{mbc:moduli:equation} with coefficient vector $\mathbf c$. The $s_i$ are still the base coordinates of that member's fibration. These are the algebras of Theorem~\ref{thmintro:firstformulation}.
	\end{itemize}
	
	\section{Classical invariants}
	Our tools for distinguishing a variety from affine space are, in the end, all built out of actions of the additive group: the Makar-Limanov invariant and its close cousin, the Derksen invariant.  We begin by recalling the basic properties of locally nilpotent derivations that will be used repeatedly, together with some general sources of stable polynomiality.  We then treat the candidates these invariants cannot see (Sections~\ref{subsec:ML-vanishing} and~\ref{subsec:flexibility}), before turning to modifications of Danielewski cylinders, where they can.
	
	\subsection{Preliminaries}
	Throughout this section, $k$ is a field of characteristic $0$.  General facts about locally nilpotent derivations can be found in Freudenburg's book \cite{Freudenburg}; we recall here only what we need, and we include proofs when they are short or when we need a variant of a standard statement.
	
	\subsubsection*{Locally nilpotent derivations and the invariants they define}
	\label{not:lnd-invariants}
	A derivation $D$ of a $k$-algebra $A$ is \emph{locally nilpotent} if, for every $a\in A$, there is an integer $j\geq1$ such that $D^j(a)=0$; we abbreviate the phrase ``locally nilpotent derivation'' to LND.  Because $k$ has characteristic $0$, an LND $D$ determines a homomorphism
	\[
	\exp(tD)\colon A\longrightarrow A[t],\qquad a\longmapsto\sum_{j\geq0}\frac{t^j}{j!}D^j(a),
	\]
	which is the comorphism of an action of $\ga$ on $X=\Spec A$, and every $\ga$-action arises in this way.  To check that a derivation is locally nilpotent, it suffices to check that each of a set of algebra generators is killed by some power of $D$: the elements with this property form a subalgebra by the Leibniz rule.  If $\varphi$ is an automorphism of $A$, then $\varphi D\varphi^{-1}$ is again an LND, nonzero if $D$ is, with kernel $\varphi(\ker D)$.
	
	The \emph{Makar-Limanov invariant} $\ML_k(A)$ is the intersection of the kernels of all LNDs of $A$, while the \emph{Derksen invariant} $\DK_k(A)$ is the subalgebra generated by the kernels of all \emph{nonzero} LNDs; the latter goes back to Derksen's 1997 Basel thesis.  See \cite[Ch.~9]{Freudenburg} for both invariants.  If we write $\SAut_k(X)$ for the subgroup of the automorphism group of $X$ generated by images of $\ga$-actions, then $\ML_k(X)=\ML_k(A)$ is precisely the ring of $\SAut_k(X)$-invariant functions.  By the preceding paragraph, both invariants are carried to one another by isomorphisms; in particular, every automorphism of $A$ preserves the subalgebras $\ML_k(A)$ and $\DK_k(A)$.  Since the partial derivatives of a polynomial ring are LNDs, $\ML_k(k^{[n]})=k$; moreover, if $n\geq2$, the kernel of $\partial/\partial x_i$ is the polynomial ring in the other variables, so these kernels generate $k^{[n]}$ and $\DK_k(k^{[n]})=k^{[n]}$.  Thus a $k$-algebra whose Makar-Limanov invariant is larger than $k$, or, in dimension at least two, whose Derksen invariant is a proper subalgebra, is not a polynomial ring.  Although the definitions of the two invariants look dual, one an intersection of kernels and the other the algebra they generate, the two invariants record different information, and neither determines the other. Crachiola and Maubach exhibit rings whose Makar-Limanov invariant is trivial, i.e., equal to $k$, while the Derksen invariant is not, i.e., is a proper subalgebra, and rings for which the reverse holds \cite{CrachiolaMaubach2003DerksenVsML}.  
	
	The following facts are standard; see \cite{Freudenburg} for a systematic account.
	
	\begin{lemma}[The degree function of an LND]
		\label{mbc:lem:lnd}
		Suppose $D$ is an LND of a $k$-algebra $A$ that is a domain, and, for $0\neq h\in A$, put $\nu_D(h)=\max\{j:D^j(h)\neq0\}$.  If $h,h'\in A$ are nonzero, then
		\[
		\nu_D(hh')=\nu_D(h)+\nu_D(h'),\qquad\text{and}\qquad\nu_D(Dh)=\nu_D(h)-1\quad\text{if }Dh\neq0.
		\]
		Consequently, $\ker D$ is factorially closed, i.e., if a nonzero product $hh'$ lies in $\ker D$, then so do $h$ and $h'$; moreover, if $D(h)\in hA$, then $D(h)=0$.
	\end{lemma}
	
	\begin{proof}
		If $i=\nu_D(h)$ and $j=\nu_D(h')$, then the only possibly nonzero term in the Leibniz expansion of $D^{i+j}(hh')$ is $\binom{i+j}{i}D^i(h)D^j(h')$, which is nonzero because $A$ is a domain of characteristic $0$, and every term of $D^{i+j+1}(hh')$ vanishes.  This proves additivity; the second identity is immediate from the definition.  If $hh'$ is invariant, then the two nonnegative integers $\nu_D(h)$ and $\nu_D(h')$ sum to zero, so both vanish.  Finally, if $D(h)=hq\neq0$, then additivity gives $\nu_D(h)-1=\nu_D(h)+\nu_D(q)\geq\nu_D(h)$, which is absurd.
	\end{proof}
	
	\begin{lemma}[LNDs of a polynomial ring in one variable]
		\label{lem:one-variable-LND}
		If $K$ is a field of characteristic $0$ and $D$ is a $K$-linear LND of $K[b]$, then $D=c\,\partial/\partial b$ for some $c\in K$.
	\end{lemma}
	
	\begin{proof}
		Write $D(b)=P(b)$ and suppose $P$ is nonconstant, of degree $e\geq1$ with leading coefficient $p_e$.  Since $D(b^m)=mb^{m-1}P(b)$, induction shows that $D^j(b)$ has degree $1+j(e-1)$ and leading coefficient $p_e^j\prod_{i=1}^{j-1}(1+i(e-1))$, which is nonzero in characteristic $0$.  Thus no iterate of $D$ kills $b$, a contradiction.
	\end{proof}
	
	An element $s\in A$ with $D(s)=1$ is called a \emph{slice} of $D$, and an element $r$ with $D(r)\neq0$ and $D^2(r)=0$ a \emph{local slice}.  Slices split off a polynomial variable.
	
	\begin{lemma}[The slice theorem]
		\label{lem:slice-theorem}
		Suppose $D$ is an LND of a $k$-algebra $A$.  If $s\in A$ is a slice of $D$ and $\pi\colon A\to A$ is the composite of $\exp(tD)$ with the substitution $t\mapsto -s$, then $\pi$ is a ring homomorphism onto $\ker D$ with kernel $sA$, $s$ is transcendental over $\ker D$, and $A=(\ker D)[s]$; in particular, $\ker D\cong A/sA$.  If $r\in A$ is a local slice and $a=D(r)$, then $D$ extends to an LND of $A[a^{-1}]$ with kernel $(\ker D)[a^{-1}]$, and $A[a^{-1}]=(\ker D)[a^{-1}][r/a]$.
	\end{lemma}
	
	\begin{proof}
		As a composite of ring homomorphisms, $\pi$ is a ring homomorphism, and $\pi(a)=\sum_{j\geq0}(-s)^jD^j(a)/j!$.  Using $D(s)=1$, the terms of $D(\pi(a))$ cancel in pairs, so $\pi(A)\subset\ker D$; clearly $\pi$ is the identity on $\ker D$ and $\pi(s)=0$, so $\pi$ maps onto $\ker D$ and kills $sA$.  For $a\in A$, put $b=\sum_{j\geq0}\pi(D^j(a))s^j/j!$.  Then $D(b)$ is the same expression for $D(a)$, so induction on the least $j$ with $D^j(a)=0$ gives $D(a-b)=0$; since $\pi(b)=\pi(a)$, we get $a-b=\pi(a-b)=0$.  Thus $A=(\ker D)[s]$, and $\ker\pi\subset sA$ because $a-\pi(a)$ is a multiple of $s$.  If $\sum_{j\leq n}c_js^j=0$ with $c_j\in\ker D$, then applying $D^n$ gives $n!\,c_n=0$, so $s$ is transcendental over $\ker D$.  For the last assertion, $a$ lies in $\ker D$, so $D$ extends to $A[a^{-1}]$, where it remains locally nilpotent, has kernel $(\ker D)[a^{-1}]$, and admits the slice $r/a$.
	\end{proof}
	
	Many of the derivations we write down are most naturally defined only after inverting some function, and must then be brought back to the ring we actually care about.  The following elementary observation makes this precise.
	
	\begin{lemma}[Clearing invariant denominators]
		\label{lem:clearing-denominators}
		Suppose $A$ is a finitely generated $k$-algebra that is a domain, $S\subset A$ is a multiplicative subset not containing $0$, and $\delta$ is an LND of $S^{-1}A$ with $\delta(g)=0$ for every $g\in S$.  There is an element $g\in S$ such that, for every integer $N\geq1$, the derivation $g^N\delta$ preserves $A$ and restricts to an LND of $A$ whose kernel is $A\cap\ker\delta$.  In particular, if $\delta$ is nonzero on some element of $A$, so is the restriction.
	\end{lemma}
	
	\begin{proof}
		Choose finitely many generators $a_1,\ldots,a_q$ of $A$ and write $\delta(a_i)=b_i/g_i$ with $b_i\in A$ and $g_i\in S$; put $g=g_1\cdots g_q$.  The set of $a\in A$ with $g^N\delta(a)\in A$ is a subalgebra by the Leibniz rule, and it contains the generators, so it is all of $A$.  Since $\delta(g)=0$, we have $(g^N\delta)^j=g^{Nj}\delta^j$ for every $j\geq1$, which shows that $g^N\delta$ is locally nilpotent, and, because $A$ is a domain, that it has the same kernel on $A$ as $\delta$.
	\end{proof}
	
	\subsubsection*{Leading forms of derivations}
	A basic technique for computing Makar-Limanov invariants is degeneration: an LND of a filtered or graded algebra produces a homogeneous LND of the associated graded algebra, which is frequently much easier to analyze.  This is the method of Kaliman and Makar-Limanov \cite[Secs.3--5]{KalimanMakarLimanov2007AKInvariant}.  We record the precise form we need, because later we will have to keep track of several gradings simultaneously.
	
	Suppose $A$ is a $k$-algebra that is a domain.  A \emph{degree function} on $A$ is a map $\deg\colon A\setminus\{0\}\to\mathbb Z$ such that $\deg(ab)=\deg a+\deg b$ and $\deg(a+b)\leq\max(\deg a,\deg b)$ whenever the terms are nonzero.  Writing $A_{\leq n}$ for the subspace of elements of degree at most $n$ (together with $0$), we obtain an exhaustive increasing filtration, and its associated graded algebra $\mathrm{gr}A=\bigoplus_nA_{\leq n}/A_{<n}$; we write $\overline a$ for the initial form of a nonzero element $a$, i.e., its class in degree $\deg a$.  If $a_1,\ldots,a_q$ generate $A$, we will say that $A$ has \emph{exact representatives} with respect to these generators if every nonzero $a\in A$ can be written as a polynomial in the $a_i$ each of whose monomials $a^\beta=\prod_ia_i^{\beta_i}$ satisfies $\sum_i\beta_i\deg a_i\leq\deg a$.
	
	\begin{lemma}[Leading forms]
		\label{mbc:lem:leading}
		Suppose $A$ is a $k$-algebra that is a domain.
		\begin{enumerate}[noitemsep,topsep=1pt,label=(\roman*)]
			\item\label{item:leading-filtration} If $A$ has a degree function with exact representatives with respect to a finite set of generators, and $D$ is a nonzero LND of $A$, then there is an integer $\sigma$ such that $D(A_{\leq n})\subseteq A_{\leq n+\sigma}$ for every $n$, and the induced map $\mathrm{gr}D$ is a nonzero homogeneous LND of $\mathrm{gr}A$ of degree $\sigma$.  If $D(a)=0$, then $\mathrm{gr}D(\overline a)=0$.  If $A$ carries an additional grading for which every $A_{\leq n}$ is a graded subspace and $D$ is homogeneous of some degree $\varepsilon$, then $\mathrm{gr}D$ is homogeneous of degree $\varepsilon$ for the induced grading.
			\item\label{item:leading-multigrading} If $A=\bigoplus_{\mu\in\mathbb Z^r}A_\mu$ is graded and generated by finitely many homogeneous elements, then every derivation $D$ of $A$ is a finite sum $\sum_\mu D_\mu$ of derivations $D_\mu$ homogeneous of degree $\mu$, and each $D_\mu$ kills every homogeneous element killed by $D$.  If $\lambda\colon\mathbb Z^r\to\mathbb Z$ is a homomorphism that takes its maximum on $\{\mu:D_\mu\neq0\}$ at a single $\mu_0$, and $D$ is locally nilpotent, then so is $D_{\mu_0}$.  Such a $\lambda$ always exists, e.g., $\lambda(\mu)=\sum_iN^{i-1}\mu_i$ with $N$ sufficiently large.  If $A$ carries an additional grading compatible with the $\mathbb Z^r$-grading and $D$ is homogeneous for it, then so is each $D_\mu$.
		\end{enumerate}
	\end{lemma}
	
	\begin{proof}
		For \ref{item:leading-filtration}, let $\sigma$ be the maximum of $\deg D(a_i)-\deg a_i$ over the generators $a_i$ not killed by $D$; such generators exist because $D\neq0$.  By the Leibniz rule, $D(a^\beta)$ is a sum of terms of degree at most $\sum_i\beta_i\deg a_i+\sigma$ for every monomial $a^\beta$, and applying $D$ to an exact representative of $a$ shows that $\deg D(a)\leq\deg a+\sigma$.  Thus $D$ induces additive maps $A_{\leq n}/A_{<n}\to A_{\leq n+\sigma}/A_{<n+\sigma}$, and these form a derivation of $\mathrm{gr}A$ because $\deg$ is multiplicative.  A generator $a_i$ at which $\sigma$ is attained has $\mathrm{gr}D(\overline{a_i})\neq0$.  The iterate $(\mathrm{gr}D)^j(\overline a)$ is the class of $D^j(a)$ in degree $\deg a+j\sigma$, so $\mathrm{gr}D$ is locally nilpotent and kills the initial form of every invariant.  The assertion about an additional grading is clear, since all the constructions are compatible with it.
		
		For \ref{item:leading-multigrading}, for homogeneous $a$ of degree $\nu$ let $D_\mu(a)$ be the component of $D(a)$ of degree $\nu+\mu$, and extend additively; comparing components in the Leibniz rule shows that $D_\mu$ is a derivation.  Since the generators are homogeneous and $D$ of each has finitely many components, the Leibniz rule shows that only finitely many $D_\mu$ are nonzero.  If $D(a)=0$ for homogeneous $a$, then every component $D_\mu(a)$ vanishes.  Now suppose $D$ is locally nilpotent and $\lambda$ is as in the statement.  For homogeneous $a$ of degree $\nu$, the component of $D^j(a)$ of degree $\nu+j\mu_0$ is a sum of terms $D_{\mu_j}\cdots D_{\mu_1}(a)$ with $\sum_t\mu_t=j\mu_0$; since $\lambda(\mu_t)\leq\lambda(\mu_0)$ with equality only for $\mu_t=\mu_0$, the only such term is $D_{\mu_0}^j(a)$.  It follows that $D_{\mu_0}^j$ kills each homogeneous generator once $D^j$ does, so $D_{\mu_0}$ is locally nilpotent.  The displayed $\lambda$ is injective on the finite set of degrees $\mu$ with $D_\mu\neq0$ once $N$ exceeds twice the absolute value of every coordinate of these degrees.  The final assertion is again clear.
	\end{proof}
	
	\subsubsection*{Affine modifications as cell attachments}
	\label{subsec:affine-modifications}
	All the varieties in this paper are built by affine modification, and it will be useful to fix the language once and for all.  Suppose $A$ is a $k$-algebra that is a domain, $f\in A$ is nonzero, $m\geq1$ is an integer, and $I\subset A$ is an ideal containing $f^m$.  The {\em affine modification} of $X=\Spec A$ along the divisor $E=\{f=0\}$ with center $Z=V(I)$ is $X'=\Spec A'$, where $A'=A[I/f^m]$ is the subalgebra of $A[f^{-1}]$ generated over $A$ by the fractions $g/f^m$ with $g\in I$ \cite{KalimanZaidenberg1999AffineModifications}.  Geometrically, one blows up $X$ along the ideal $I$ and removes the proper transform of the divisor $f^m=0$.  We write $E'=\{f=0\}\subset X'$ for the {\em exceptional divisor}; since every $g\in I$ is the product of $f^m$ and an element of $A'$, the morphism $X'\to X$ maps $E'$ into $Z$.  Three examples recur below: the Asanuma algebras $R[s,I/s^d]$ of the introduction, which modify $\mathbb A^n\times\mathbb A^1_s$ along $s^d$ with center an embedded copy of affine space in the divisor $s=0$; the algebra $P[H/a]$ appearing in the one-variable stabilization criterion below; and the two successive modifications of Section~\ref{mbc:section}.
	
	\begin{lemma}[Elementary properties of affine modifications]
		\label{lem:modification-properties}
		Suppose $A'=A[I/f^m]$ is an affine modification as above.
		\begin{enumerate}[noitemsep,topsep=1pt,label=(\roman*)]
			\item\label{item:modification-generic} The inclusion $A\subset A'$ becomes an equality after inverting $f$; thus $X'\setminus E'\cong X\setminus E$.
			\item\label{item:modification-cylinder} If $w$ is an indeterminate and $W=f^mw$, then $A'[w]=A[W][\langle I,W\rangle/f^m]$ inside $A[f^{-1}][w]$; thus $X'\times\mathbb A^1$ is the affine modification of $X\times\mathbb A^1$ along $f^m$ with center $Z\times\{0\}$.
			\item\label{item:modification-lift} If $\delta$ is an LND of $A$ with $\delta(f)=0$, then $f^m\delta$ extends to an LND of $A'$, whose kernel is $A'\cap\ker\delta$; if moreover $\delta(I)\subset I$, then $\delta$ itself extends.
		\end{enumerate}
	\end{lemma}
	
	\begin{proof}
		Assertion \ref{item:modification-generic} holds because the generators $g/f^m$ of $A'$ lie in $A[f^{-1}]$.  For \ref{item:modification-cylinder}, both rings contain $A$, $w=W/f^m$ and the fractions $g/f^m$ with $g\in I$, and each is generated by these elements.  For \ref{item:modification-lift}, $\delta$ extends to an LND of $A[f^{-1}]$ killing $f$, and $f^m\delta(g/f^m)=\delta(g)$ lies in $A$, while $\delta(g/f^m)=\delta(g)/f^m$ lies in $I/f^m$ if $\delta(I)\subset I$.  Since $f$ lies in the kernel, $(f^m\delta)^j=f^{mj}\delta^j$, so $f^m\delta$ is locally nilpotent with the same kernel as $\delta$ on the domain $A[f^{-1}]$.
	\end{proof}
	
	Assertion \ref{item:modification-cylinder} is the reason affine modifications interact so well with cancellation: stabilizing does not change the divisor, but enlarges the center by one dimension, and an isomorphism of $X'\times\mathbb A^1$ with affine space may be constructed by moving the enlarged center.  We will see two instances of this below.
	
	The next few paragraphs, together with the description of homotopy types in Section~\ref{mbc:section} and a few scattered remarks, use the language of motivic homotopy theory.  They are additions: no proof of our main results depends on them, and a reader who prefers to may skip them, picking up the thread again at the definition of $\DK_f(A)$ below.  For these passages, we need only the following.  First, the unstable motivic homotopy category $\mathrm{H}(k)$ of Morel and Voevodsky \cite{MorelVoevodsky1999}, in which smooth $k$-schemes become spaces and the projections $Y\times\mathbb A^1\to Y$ become motivic equivalences, i.e., isomorphisms in $\mathrm{H}(k)$; in particular, a Zariski-locally trivial bundle whose fibers are affine spaces is a motivic equivalence.  Second, homotopy purity, recalled below.  Third, basic facts about homotopy colimits: cofiber sequences, smash products and wedges of pointed spaces, and the fact that a cover of a smooth scheme by two open subschemes yields a homotopy pushout square.  We write $S^{p,q}=S^{p-q}\wedge\mathbb G_m^{\wedge q}$ for the motivic spheres; thus $\mathbb P^1\simeq S^{2,1}$, $(\mathbb P^1)^{\wedge2}\simeq S^{4,2}$, and $\mathbb A^n\setminus\{0\}\simeq S^{2n-1,n}$.
	
	The motivic homotopy theory of a modification is governed by homotopy purity, which compares $X$ and $X'$ through the open subscheme they share.  If $X'$ is smooth and $E'$ is a smooth divisor whose normal bundle is trivial, for instance a reduced principal divisor $\{f=0\}$, write $U=X'\setminus E'$.  Morel and Voevodsky's homotopy purity theorem \cite[\S3, Thm.2.23]{MorelVoevodsky1999} identifies the homotopy cofiber of $U\to X'$ with the Thom space of the normal bundle, and a trivialization of the normal bundle identifies that Thom space with $\mathbb P^1\wedge E'_+$.  Thus there is a cofiber sequence of pointed spaces
	\begin{equation}\label{eq:purity-cofiber}
		U_+\longrightarrow X'_+\longrightarrow\mathbb P^1\wedge E'_+
	\end{equation}
	in $\mathrm{H}(k)$, natural for morphisms that pull back the divisor and its normal bundle isomorphically (see \cite[Thm.2.3.1]{AsokDuboulozOstvar2021Suspensions} for a discussion of naturality).  Suppose now that both $E\subset X$ and $E'\subset X'$ are smooth divisors with trivial normal bundles.  By Lemma~\ref{lem:modification-properties}\ref{item:modification-generic}, the two complements agree, $U\cong X\setminus E$, so applying \eqref{eq:purity-cofiber} to both pairs shows that the homotopy cofiber of $U\to X$ is $\mathbb P^1\wedge E_+$ and that of $U\to X'$ is $\mathbb P^1\wedge E'_+$.  In the language of handle attachments, the modification keeps $U$ and replaces the piece $\mathbb P^1\wedge E_+$ attached to it by $\mathbb P^1\wedge E'_+$; when $E'$ is $\mathbb A^1$-contractible, the new piece is a single copy of $\mathbb P^1$.
	
	This comparison does not by itself determine the homotopy type of $X'$: purity identifies the quotient $X'/U$ with a Thom space, but it supplies no map from the punctured normal bundle to $U$, and hence no gluing description.  What can be recovered under additional hypotheses is particularly useful here.  A smooth morphism to the parameter line, with a section and a punctured family equivalent to $\mathbb G_m$, identifies the pointed total space with the $\mathbb P^1$-suspension of its zero fiber \cite[Thm.3.2.1]{AsokDuboulozOstvar2021Suspensions}; see also the analysis of the stable motivic homotopy types of affine modifications by Dubouloz, Pauli and {\O}stv{\ae}r \cite{DuboulozPauliOstvaer2019}.  Applying this construction to compatible families also identifies the modification map.  We record this statement together with the several-parameter version.  Equivalences below are unstable motivic equivalences; products and smash products over $B$ are taken over $B$.
	
	\begin{proposition}[Homotopy types of the modifications]\label{prop:modification-homotopy}
		Suppose $B$ is a smooth separated $k$-scheme.
		\begin{enumerate}[noitemsep,topsep=1pt,label=(\roman*)]
			\item\label{item:homotopy-single} Suppose $\mu:X'\to X$ is a modification over $\mathbb A^1_{s,B}$, an isomorphism over $s\neq0$, and both structure morphisms are smooth and separated, have compatible sections, and their common restriction over $\mathbb G_{m,B}$ maps to $\mathbb G_{m,B}$ by an equivalence.  Put $E=X_0$, and suppose $X'_0\to E$ factors through a smooth closed $B$-subscheme $C\subset E$ as a Zariski locally trivial affine-space bundle $X'_0\to C$.  With base points supplied by the sections, the map $\mu$ identifies with
			\[
			\mathbb P^1_B\wedge_B C\longrightarrow\mathbb P^1_B\wedge_B E
			\]
			induced by $C\hookrightarrow E$.  Its homotopy cofiber is $\mathbb P^1_B\wedge_B(E/C)$.  In particular, if $C\to B$ is an equivalence, so is $X'\to B$.
			\item\label{item:homotopy-several} If $Z\to B\times\mathbb A^r$ is smooth and separated with a section, and its restrictions to $B\times\mathbb G_m^r$ and to each entire coordinate hyperplane $s_i=0$ are products with $\mathbb A^N$, then $Z\to B$ is an equivalence.
		\end{enumerate}
	\end{proposition}
	
	\begin{proof}
		For \ref{item:homotopy-single}, \cite[Thm.3.2.1]{AsokDuboulozOstvar2021Suspensions} identifies each pointed total space with $\mathbb P^1_B$ smashed with its pointed zero fiber.  These identifications are compatible with $\mu$: the common parameter $s$ identifies the normal lines, and the sections commute with $\mu$, so naturality of purity \cite[Thm.2.3.1]{AsokDuboulozOstvar2021Suspensions} identifies the map with the suspension of $X'_0\to E$.  The affine-space bundle $X'_0\to C$ is an equivalence.  Taking the homotopy cofiber gives the formula, since $C\hookrightarrow E$ is a monomorphism and smash products preserve homotopy cofibers.
		
		For \ref{item:homotopy-several}, induct on $r$.  When $r=1$, the same smooth-family theorem applies.  For $r>1$, project to $s_r$, taking a section by setting the other parameters equal to zero.  The zero fiber is $\mathbb A^{r-1+N}_B$.  Over $s_r\neq0$, induction over the smooth base $B\times\mathbb G_m$ identifies the punctured family with that base.  This remains an equivalence over $B$, since forgetting a smooth base change preserves Nisnevich descent and motivic equivalences.  The one-parameter theorem completes the induction.  No purity assertion for the possibly singular union of coordinate hyperplanes is required.
	\end{proof}
	
	\begin{remark}[The families covered by the criterion]\label{rem:modification-homotopy-families}
		For an Asanuma variety attached to $\iota\colon\mathbb A^m\hookrightarrow\mathbb A^N$, the morphism to the $s$-line is the base change $t=s^d$ of the smooth deformation space of $\iota$.  Its punctured restriction is a product, its special fiber is the normal bundle of $\iota$, and the constant point $\iota(0)$ gives a section.  Part~\ref{item:homotopy-single} therefore proves contractibility.
		
		For the two modifications of Section~\ref{mbc:section}, use the origin sections.  For $\rho=s_1^{a_1}$, the first special fiber is $D\times\mathbb A^1$, where $D=\{x^ny=z\varphi(x,z)\}$ is smooth by \eqref{mbc:eq:psi-condition}.  The second has coordinates $\sigma,u,M$: the determinant-one change \eqref{mbc:eq:LM} turns its equation into $L=0$ when $\ell>0$ and $L=u$ when $\ell=0$.  Its map to the first special fiber is projection onto the plane \eqref{mbc:geom-plane-parametrisation}, followed by its inclusion.  Lemma~\ref{mbc:lem:open} verifies smoothness and the punctured product, so part~\ref{item:homotopy-single} applies to both steps.  For monomial $\rho$, the same calculation gives products over every coordinate hyperplane, and part~\ref{item:homotopy-several} proves contractibility of the final total space.  The formulas hold over the full affine coefficient base of Theorem~\ref{mbc:moduli:theorem}, with no excluded parameters; hence its universal total space is equivalent to that base and is also contractible.  These conclusions do not use stable polynomiality.
		
		The displayed Koras--Russell cylinders of Theorem~\ref{thm:russell-cylinder-flexible} require a separate argument: projection to $x$ has singular zero fiber $\{z^2+t^e=0\}\times\mathbb A^2$.
	\end{remark}
	
	Proposition~\ref{prop:modification-homotopy}\ref{item:homotopy-single} makes the handle analogy precise at the level of homotopy types.  The exceptional fiber is an affine-space bundle over the chosen center; in the analogy, the center specifies the attaching region and the exceptional fiber the piece inserted in its place, and the proposition identifies the total-space map with the suspension of the inclusion of that center in the old special fiber.  For one parameter, the first modification in our two-stage construction has homotopy type $\mathbb P^1\wedge D$, whereas the second has homotopy type $\mathbb P^1\wedge\mathbb A^2\simeq *$.  The second modification therefore cancels the homotopy contributed by the first, even when its total space is not affine space.  Stabilization enlarges the center as in Lemma~\ref{lem:modification-properties}\ref{item:modification-cylinder}, providing a further comparison with handle theory.
	
	The following table summarizes the dictionary in the limited setting of Proposition~\ref{prop:modification-homotopy}\ref{item:homotopy-single}, for a modification $X'\to X$ along $s=0$ with center $C\subset E=X_0$.  The entries in the right-hand column marked ``analogy'' are not used in any argument.
	
	\begin{center}
		\small
		\renewcommand{\arraystretch}{1.25}
		\begin{tabular}{p{0.27\textwidth}p{0.42\textwidth}p{0.18\textwidth}}
			\toprule
			handle theory & affine modification along $s=0$ & status \\
			\midrule
			manifold before attaching & $X\simeq\mathbb P^1\wedge E$ & Prop.~\ref{prop:modification-homotopy} \\
			attaching region & center $C\subset E$ & definition \\
			the new piece & exceptional fiber $X'_0$, an affine-space bundle over $C$ & hypothesis \\
			manifold after attaching & $X'\simeq\mathbb P^1\wedge C$ & Prop.~\ref{prop:modification-homotopy} \\
			effect on homotopy type & homotopy cofiber $\mathbb P^1\wedge(E/C)$ of $X'\to X$ & Prop.~\ref{prop:modification-homotopy} \\
			cancelling pair & $C$ contractible, so $X'$ contractible (e.g.\ $C=\mathbb A^2$ in Section~\ref{mbc:section}) & Prop.~\ref{prop:modification-homotopy} \\
			framing & order $m$ of the modification & analogy \\
			product with an interval & product with $\mathbb A^1$, which enlarges the center to $C\times\{0\}$ & Lem.~\ref{lem:modification-properties} \\
			knotted attaching sphere & center preserved by no nontrivial additive group action on the divisor & Prop.~\ref{prop:rigid-modifications}; analogy \\
			Mazur manifold $W$: $W\not\cong B^4$, $W\times I\cong B^5$ & $\Spec B_\rho$: not an affine space, but $\Spec B_\rho\times\mathbb A^1$ is & Thm.~\ref{mbc:thm:main}; analogy \\
			\bottomrule
		\end{tabular}
	\end{center}
	
	The table also makes plain where the analogy stops.  Homotopy theory sees only the center up to motivic equivalence, so a knotted and an unknotted center of the same homotopy type produce motivically equivalent modifications; whatever distinguishes them must be detected by other means, and in this paper those means are the additive group actions of Proposition~\ref{prop:rigid-modifications}.
	
	Additive group actions are a different matter: they can distinguish centers of the same homotopy type, and what governs their behavior is the codimension of the center inside the divisor.  Write $\DK_f(A)$ for the subalgebra generated by the kernels of the nonzero LNDs $\delta$ of $A$ with $\delta(f)=0$.  By Lemma~\ref{lem:modification-properties}\ref{item:modification-lift}, every such $\delta$ yields a nonzero LND $f^m\delta$ of $A'$ whose kernel contains $\ker\delta$, so $\DK_f(A)\subset\DK(A')$.  The Derksen invariant of $A'$ can therefore be large, and the question is whether it sees the fractions $g/f^m$, i.e., functions with poles along $E$.  If the center has codimension at least two in the divisor, it always does.
	
	\begin{proposition}[Centers of codimension at least two]
		\label{prop:codim-two-centers}
		If $k$ is a field of characteristic $0$, $\Gamma\subset\mathbb A^n_k$ is a smooth closed subvariety of dimension $q$ with $n-q\geq2$ and ideal $I\subset R=k[x_1,\ldots,x_n]$, and $d\geq1$, then the Asanuma-type modification $A'=R[s][I/s^d]$ satisfies $\DK_k(A')=A'$.
	\end{proposition}
	
	\begin{proof}
		For a nonzero vector $\ell\in k^n$, write $\partial_\ell$ for the corresponding directional derivative on $R$, extended to $R[s]$ by $\partial_\ell(s)=0$, and put $R_\ell=\ker\partial_\ell$ and $I_\ell=I\cap R_\ell$.  Geometrically, $R_\ell$ is the coordinate ring of the quotient $\mathbb A^{n-1}$ of the projection along $\ell$, and $I_\ell$ is the ideal of the image of $\Gamma$ under this projection, so that $I_\ell R$ is the ideal of the cylinder over that image.  By Lemma~\ref{lem:modification-properties}\ref{item:modification-lift}, $s^d\partial_\ell$ is a nonzero LND of $A'$, and its kernel contains $R_\ell$, $s$, and $g/s^d$ for every $g\in I_\ell$.  Every linear form lies in some $R_\ell$, because $n\geq2$.  It therefore suffices to show that $I$ is generated by the union of the $I_\ell$: then every fraction $g/s^d$ with $g\in I$ is a sum of products of elements of the kernels.
		
		Let $I'\subset I$ be the ideal generated by the $I_\ell$.  Formation of $R_\ell$ and of $I_\ell$ commutes with extension of scalars, and $k^n$ is Zariski dense in $\bar k^n$ because $k$ is infinite, so we may check $I'=I$ after replacing $k$ by an algebraic closure; we do so.  We use two standard facts about general projections: if $\ell$ lies outside a proper closed subset of directions determined by the closure of $\Gamma$ in $\mathbb P^n$, then the projection $\pi_\ell$ along $\ell$ restricts to a finite morphism on $\Gamma$, so that $\pi_\ell(\Gamma)$ is closed; and the directions of lines through a given point $P$ that meet $\Gamma$ form a subset of $\mathbb P^{n-1}$ of dimension at most $q<n-1$.  If $P\notin\Gamma$, choose $\ell$ with $\pi_\ell|_\Gamma$ finite and with the line through $P$ in direction $\ell$ disjoint from $\Gamma$; then $\pi_\ell(P)\notin\pi_\ell(\Gamma)$, so some element of $I_\ell$ does not vanish at $P$.  Thus $V(I')=\Gamma$.  If $P\in\Gamma$, choose $\ell$ with $\pi_\ell|_\Gamma$ finite, $\ell\notin T_P\Gamma$, and $\pi_\ell^{-1}(\pi_\ell(P))\cap\Gamma=\{P\}$; the restriction of $\pi_\ell$ to $\Gamma$ is then finite, unramified at $P$ and injective over $\pi_\ell(P)$, hence an isomorphism onto its image near $\pi_\ell(P)$, and the cylinder $V(I_\ell R)$ is smooth at $P$ with tangent space $T_P\Gamma\oplus k\ell$.  Since $n-q\geq2$, we may choose $\ell_1,\ldots,\ell_{n-q}$ in this way and linearly independent modulo $T_P\Gamma$; the tangent spaces of the corresponding cylinders then intersect in $T_P\Gamma$.  The intersection of these cylinders is therefore a closed subscheme containing $\Gamma$ whose Zariski tangent space at $P$ has dimension $q$; its local ring at $P$ is regular of dimension $q$ and surjects onto the local ring of $\Gamma$, which is a domain of the same dimension, so the two agree, i.e., the ideal generated by $I_{\ell_1},\ldots,I_{\ell_{n-q}}$ agrees with $I$ near $P$.  Hence $I'$ and $I$ have the same localization at every point, and $I'=I$.
	\end{proof}
	
	Proposition~\ref{prop:codim-two-centers} is the conceptual reason for the vanishing results of Section~\ref{subsec:ML-vanishing}: functions with poles along the divisor are invariant under suitable additive group actions, so the valuation along the divisor is invisible to the kernels.  When the center is a hypersurface in the divisor, which will be the case for both of the modifications in Section~\ref{mbc:section}, this mechanism is no longer available, and the following statement explains what one can then hope to prove.  It is the logical skeleton of the computation in Section~\ref{mbc:ML-section}.
	
	\begin{proposition}[Rigid modifications]
		\label{prop:rigid-modifications}
		Suppose $k$ is a field of characteristic $0$, $A$ is a normal noetherian $k$-algebra that is a domain, $f\in A$ is a prime element, $I\subset A$ is an ideal containing $f^m$, and $A'=A[I/f^m]$ is different from $A$.  Write $J=I+fA$, and suppose $D$ is an LND of $A'$ with $D(A)\subset A$.
		\begin{enumerate}[noitemsep,topsep=1pt,label=(\roman*)]
			\item\label{item:rigid-kills-f} The derivation $D$ kills $f$.
			\item\label{item:rigid-divisible} If $fA'\cap A\subset J$, and no nonzero LND of $A/fA$ preserves the ideal $J/fA$, then $D=f^m\delta_0$ for an LND $\delta_0$ of $A$ with $\delta_0(f)=0$.
		\end{enumerate}
		Conversely, $f^m\delta_0$ is an LND of $A'$ for every LND $\delta_0$ of $A$ with $\delta_0(f)=0$.  Finally, the hypothesis $D(A)\subset A$ holds for every LND $D$ of $A'$ if $\DK_k(A')=A$, and this is the case if $\DK_f(A)=A$ and the kernel of every nonzero LND of $A'$ is contained in $A$.
	\end{proposition}
	
	When $J$ is radical, so that it is the ideal of the reduced center, the two hypotheses in \ref{item:rigid-divisible} have simple geometric meanings: the first says that the exceptional divisor maps onto a dense subset of the center, and the second, which is the heart of the matter, says that no nontrivial additive group action on the divisor $E$ preserves the center.  The second hypothesis concerns all additive group actions on $E$, not only those that extend to $X$, so it is formally stronger than what the proof uses; in our applications, it is exactly what can be verified.  If, under these hypotheses, every LND of $A'$ preserves $A$, then every LND of $A'$ is of the form $f^m\delta_0$, so the group $\SAut_k(X')$ is generated by the automorphisms $\exp(f^m\delta_0)$ and preserves $f$; in particular $f\in\ML_k(A')$.
	
	\begin{proof}
		For \ref{item:rigid-kills-f}, let $\nu$ be the discrete valuation of the fraction field of $A$ defined by the prime $f$.  Since $A$ is normal, an element of $A[f^{-1}]$ with $\nu\geq0$ lies in $A$, so the hypothesis $A'\neq A$ provides $b\in A'$ with $\nu(b)<0$.  Because $D$ preserves $A$, it preserves the discrete valuation ring $A_{(f)}$.  If $D(f)$ were a unit of $A_{(f)}$, then writing $b=f^{-j}c$ with $j\geq1$ and $c$ a unit of $A_{(f)}$, the formula $D(b)=-jf^{-j-1}cD(f)+f^{-j}D(c)$ would show that $\nu(D(b))=\nu(b)-1$, and by induction $D^N(b)\neq0$ for all $N$, contradicting local nilpotence.  Thus $D(f)\in fA_{(f)}\cap A=fA$, and Lemma~\ref{mbc:lem:lnd} gives $D(f)=0$.
		
		For \ref{item:rigid-divisible}, the restriction of $D$ to $A$ is an LND that kills $f$, and $D$ is determined by it, since $A'\subset A[f^{-1}]$.  We may assume that this restriction is nonzero.  By the Krull intersection theorem, there is a largest $e\geq0$ with $D(A)\subset f^eA$, and $\delta=f^{-e}D|_A$ is then an LND of $A$ with $\delta(f)=0$ and $\delta(A)\not\subset fA$.  Suppose $e<m$.  For $g\in I$, we have $\delta(g)=f^{-e}D(f^m\cdot g/f^m)=f^{m-e}D(g/f^m)$, which lies in $fA'\cap A\subset J$.  Since also $\delta(fA)\subset fA$, the derivation $\delta$ maps $J$ into itself, so it induces an LND of $A/fA$ that preserves $J/fA$ and is nonzero because $\delta(A)\not\subset fA$.  This contradicts the second hypothesis, so $e\geq m$, and $\delta_0=f^{e-m}\delta$ has the required properties.  The converse is Lemma~\ref{lem:modification-properties}\ref{item:modification-lift}.
		
		For the final assertions, recall that every automorphism of $A'$ preserves $\DK_k(A')$.  If $\DK_k(A')=A$ and $a\in A$, then $\exp(tD)(a)$ is a polynomial in $t$ with coefficients in $A'$ whose values at every $t\in k$ lie in $A$; since $k$ is infinite, its coefficients lie in $A$, and in particular $D(a)\in A$.  If every kernel is contained in $A$, then $\DK_k(A')\subset A$, while $\DK_f(A)\subset\DK_k(A')$ as observed before Proposition~\ref{prop:codim-two-centers}.
	\end{proof}
	
	\subsubsection*{Principal centers along monomial divisors}
	\label{subsec:principal-centers}
	In Section~\ref{mbc:section}, the second center will become principal after pulling back to a line bundle, and the resulting modification along a monomial divisor is then a hypersurface.  We record three general facts about this situation: the hypersurface presentation, a graded counterpart of Proposition~\ref{prop:rigid-modifications} that requires no assumption that a derivation preserve the smaller ring, and the lifting of additive group actions to line bundles, which is what allows one to pass to the line bundle in the first place.  Throughout, $r\geq1$, $a_1,\ldots,a_r\geq1$, $e\geq1$, and $\rho=s_1^{a_1}\cdots s_r^{a_r}$.
	
	\begin{lemma}[Principal centers]\label{lem:principal-center}
		Suppose $\mathcal C$ is a domain and $0\neq v\in\mathcal C$.  The ideal $\langle\rho^eV-v\rangle\subset\mathcal C[s_1,\ldots,s_r,V]$ is saturated with respect to each $s_i$, and $V\mapsto v/\rho^e$ induces an isomorphism of $\mathcal C[s_1,\ldots,s_r,V]/\langle\rho^eV-v\rangle$ onto the subring $\mathcal C[s_1,\ldots,s_r,v/\rho^e]$ of $\mathcal C[s_1^{\pm1},\ldots,s_r^{\pm1}]$.  In particular, this algebra is a domain.
	\end{lemma}
	
	\begin{proof}
		If $s_iQ=(\rho^eV-v)Q'$, then reducing modulo $s_i$ gives $vQ'\equiv0$ in $\mathcal C[s_j:j\neq i][V]$, so $s_i$ divides $Q'$ because $v$ is a nonzero element of the domain $\mathcal C$; cancelling $s_i$ gives $Q\in\langle\rho^eV-v\rangle$.  The homomorphism is surjective by definition.  After inverting $\rho$, the element $\rho^eV-v$ is a unit multiple of $V-v/\rho^e$, so it generates the kernel of the localized homomorphism.  Hence every element of the kernel becomes a multiple of $\rho^eV-v$ after multiplication by a power of $\rho$, and saturation shows that it was a multiple already.
	\end{proof}
	
	The graded counterpart of Proposition~\ref{prop:rigid-modifications} is the following.  A derivation of the hypersurface of Lemma~\ref{lem:principal-center} that kills $V$ and is homogeneous for the parameter grading descends to a derivation of the coefficient ring that moves $v$ only slightly, in the sense that $E^2(v)=0$.  The parameter degrees determine $E$, while an auxiliary grading on $\mathcal C$ only controls its weight shift, and we keep the two separate.  In Section~\ref{mbc:ML-section}, this is the algebraic heart of the computation of the Makar-Limanov invariant.
	
	\begin{lemma}[Extraction]\label{mbc:lem:extraction}
		Suppose $K$ is a field of characteristic zero, $\mathcal C$ is a finitely generated $K$-domain, $0\neq v\in\mathcal C$, $e\geq2$ and $a_1,\ldots,a_r\geq1$.  Give
		\[
		T=\mathcal C[s_1,\ldots,s_r,V]/\langle\rho^eV-v\rangle
		\]
		the $\mathbb Z^r$-grading with $\deg(\mathcal C)=0$, $\deg(s_i)=\epsilon_i$ (the $i$th standard basis vector) and $\deg(V)=-e\mathbf a$, where $\mathbf a=(a_1,\ldots,a_r)$.  If $\delta$ is a nonzero $K$-LND of $T$, homogeneous for this grading, with $\delta(V)=0$, then $\mathcal C$ admits a nonzero $K$-LND $E$ with $E^2(v)=0$.  If, in addition, $\mathcal C$ is graded with $v$ homogeneous of positive weight $w$, we give $s_i$ weight zero and $V$ weight $w$, and $\delta$ preserves these weights, then $E$ may be chosen homogeneous of nonpositive weight shift.
	\end{lemma}
	
	\begin{proof}
		\noindent{\em Step 1: $T$ as a subring.}  By Lemma~\ref{lem:principal-center}, $T$ embeds in $\mathcal C[s_1^{\pm1},\ldots,s_r^{\pm1}]$ via $V\mapsto v/\rho^e$; in particular, $T$ is a domain.
		
		\smallskip
		\noindent{\em Step 2: homogeneous components.}  We show that each homogeneous component of $T$ is a free $\mathcal C$-module of rank at most one, generated by a single monomial.  For a degree $\mathbf m\in\mathbb Z^r$, put
		\[
		h=\max\Bigl(0,\max_i\Bigl\lceil\frac{-m_i}{ea_i}\Bigr\rceil\Bigr),\qquad\beta=\mathbf m+eh\mathbf a,\qquad\mathcal M=\mathbf s^\beta V^h.
		\]
		Here $h$ is the least power of $V$ that occurs in degree $\mathbf m$, and $\beta\geq0$.  Every monomial of degree $\mathbf m$ has the form $\mathbf s^{\mathbf m+ej\mathbf a}V^j=\mathcal Mv^{j-h}$ with $j\geq h$, so $T_{\mathbf m}=\mathcal M\mathcal C$.
		
		\smallskip
		\noindent{\em Step 3: the derivation $E$.}  Let $\mathbf m$ be the degree shift of $\delta$, and let $\mathcal M$ be the corresponding monomial from Step 2.  Since $\delta$ maps $\mathcal C=T_0$ into $T_{\mathbf m}=\mathcal M\mathcal C$, and $\mathcal M$ is a nonzerodivisor, we may define $E\colon\mathcal C\to\mathcal C$ by $\delta(c)=\mathcal ME(c)$; cancelling $\mathcal M$ in the Leibniz rule shows that $E$ is a derivation.  It is nonzero.  Otherwise $\delta$ kills $\mathcal C$, and in particular kills $v=\rho^eV$; since the kernel of $\delta$ is factorially closed (Lemma~\ref{mbc:lem:lnd}), it then contains every $s_i$, and together with $\delta(V)=0$ this makes $\delta$ kill every generator of $T$.  To see that $E$ is locally nilpotent, write $\nu=\nu_\delta$ for the degree function of Lemma~\ref{mbc:lem:lnd}.  Whenever $E(c)\neq0$, additivity of $\nu$ gives
		\begin{equation}\label{mbc:eq:decrease}
			\nu(E(c))=\nu(c)-1-\nu(\mathcal M),
		\end{equation}
		so successive nonzero iterates of $E$ have strictly decreasing nonnegative degrees.
		
		\smallskip
		\noindent{\em Step 4: the parameters moved by $\delta$.}  Call $s_i$ a {\em moving parameter} if $\delta(s_i)\neq0$.  The element $\delta(s_i)$ lies in the component of degree $\mathbf m+\epsilon_i$, which by Step 2 is generated by a monomial whose power of $V$ is either $h$ or $h-1$.  In the first case, that monomial is $\mathbf s^{\beta+\epsilon_i}V^h$, so $s_i$ divides $\delta(s_i)$, and $\delta(s_i)=0$ by the last assertion of Lemma~\ref{mbc:lem:lnd}.  In the second case, the monomial is $\mathbf s^{\beta+\epsilon_i-e\mathbf a}V^{h-1}$, and it is not divisible by $s_i$ only if
		\begin{equation}\label{mbc:eq:unique-moving}
			\beta_i=ea_i-1,\qquad\beta_j\geq ea_j\quad(j\neq i).
		\end{equation}
		These conditions cannot hold for two different indices, since the first condition for one index contradicts the second condition for the other.  Thus at most one parameter moves.
		
		\smallskip
		\noindent{\em Step 5: $E^2(v)=0$.}  If no parameter moves, then $\delta$ kills $v=\rho^eV$, so $E(v)=0$.  Otherwise, let $s_i$ be the moving parameter and put $N_i=\nu(s_i)>0$.  The other parameters and $V$ have degree zero for $\nu$, so
		\[
		\nu(\mathcal M)=\beta_iN_i=(ea_i-1)N_i,\qquad\nu(v)=ea_iN_i,\qquad\nu(E(v))=N_i-1
		\]
		by \eqref{mbc:eq:unique-moving} and \eqref{mbc:eq:decrease}.  A nonzero $E^2(v)$ would then have degree $(2-ea_i)N_i-2<0$ by \eqref{mbc:eq:decrease}, which is impossible because $e\geq2$.
		
		\smallskip
		\noindent{\em Step 6: weights.}  Under the additional grading, $\mathcal M=\mathbf s^\beta V^h$ has weight $wh$, and $\delta$ preserves weights, so $E$ has weight shift $-wh\leq0$.
	\end{proof}
	
	Finally, additive group actions lift to $\mathbb G_m$-torsors of line bundles.  When the torsor is trivial this is elementary: a locally nilpotent derivation kills units, so every LND of $\mathcal C[t,t^{-1}]$ extending an LND $\partial$ of $\mathcal C$ kills $t$, and $\partial\otimes1$ is the unique lift.  For a nontrivial torsor the same reasoning still gives uniqueness, but existence can no longer be checked locally, because the open sets over which the torsor is trivial need not be stable under the action.  It is replaced by a global condition: the pullbacks of the line bundle along the action map and along the projection $\mathbb A^1\times X\to X$ must be isomorphic, and this holds whenever the Picard group is homotopy invariant.  In the case of interest here, a smooth and hence normal ring, polynomial invariance of the Picard group is classical, and goes back at least to Bass and Murthy \cite{BassMurthy1967}; Traverso later extended it to seminormal rings \cite[Thm.3.6]{Tra70}.  Brion treats linearization of line bundles under actions of algebraic groups \cite[Lem.2.9, Prop.2.10, Thm.2.14]{Bri15}; for the additive group, whose Picard group is trivial, no tensor power is needed.  An elementary divisor-theoretic proof of the polynomial invariance we need may also be assembled from \cite[Tags 056S, 0AG0, 0BE9, 00KV]{StacksProject}.
	
	\begin{lemma}[Lifting additive actions]\label{lem:lift-line-bundle}
		Every additive group action on a smooth integral affine variety over a field of characteristic zero lifts uniquely to an action on any line bundle that is linear on fibers and is the identity over the identity of the group.  The lifted action commutes with fiber scaling, and its infinitesimal generator is a locally nilpotent derivation of the coordinate ring of the complement of the zero section.  Conversely, every locally nilpotent derivation of that ring which preserves the coordinate ring of the variety and restricts there to the generator of the action is the generator of this lift.
	\end{lemma}
	
	\begin{proof}
		Write $X=\Spec\mathcal C$, let $\mathcal L$ be the line bundle, $\alpha\colon\mathbb A^1\times X\to X$ the action, and $\pi$ the projection.  Because $X$ is smooth, polynomial invariance of the Picard group identifies $\Pic(\mathbb A^1\times X)$ with $\Pic(X)$, and since $\alpha^*\mathcal L$ and $\pi^*\mathcal L$ agree at $0$, they are isomorphic.  Normalize an isomorphism to be the identity at $0$.  Any two such isomorphisms differ by a unit of $\mathcal C[t]$, hence a unit of $\mathcal C$, which the normalization makes equal to one.  The obstruction to the action identity is likewise a unit of $\mathcal C[t_1,t_2]$ that restricts to one at $t_1=0$, hence is one.  This constructs the unique lifted action, which commutes with fiber scaling; its infinitesimal generator is locally nilpotent, because every image under the action is polynomial in the group parameter.
		
		Commuting with fiber scaling is in fact automatic.  Let $\widetilde{\mathcal C}$ be the coordinate ring of the complement of the zero section, graded by fiber weight; each graded piece is an invertible $\mathcal C$-module, so $\widetilde{\mathcal C}$ is a finitely generated graded domain with nonzero pieces in every weight.  Suppose $D$ is an LND of $\widetilde{\mathcal C}$ with $D(\mathcal C)\subseteq\mathcal C$, and decompose it into finitely many homogeneous components.  A component of nonzero weight kills $\mathcal C$, so it is $\mathcal C$-linear; since the $\mathcal C$-derivations of $\widetilde{\mathcal C}$ are the multiples of the Euler derivation $E$, which multiplies an element of weight $w$ by $w$, it has the form $fE$ with $f$ homogeneous of that weight $m$.  The component of largest weight is again locally nilpotent, by Lemma~\ref{mbc:lem:leading}\ref{item:leading-filtration} applied to the degree function given by the largest weight, and similarly for the smallest weight.  But if $f\neq0$ and $m\neq0$, then for any nonzero $g$ of weight $w$ with the same sign as $m$, the element $(fE)^j(g)=w(w+m)\cdots(w+(j-1)m)f^jg$ is nonzero for every $j$, so $fE$ is not locally nilpotent.  Hence $D$ has weight zero, $\exp(tD)$ commutes with fiber scaling and is linear on fibers, and by uniqueness it is the lift constructed above.
	\end{proof}
	
	\subsubsection*{Stable polynomiality}
	\label{not:stable-polynomiality}
	For a commutative ring $R$, we write $R^{[n]}$ for a polynomial ring in $n$ variables over $R$.  As in the introduction, and following Sathaye, a finitely generated flat $R$-algebra $A$ is an \emph{affine-space fibration of relative dimension $n$} if $A\otimes_R\kappa(\q)\cong\kappa(\q)^{[n]}$ for every prime ideal $\q\subset R$, where $\kappa(\q)$ is the residue field at $\q$.
	
	Whether such fibrations are trivial is a subtle question, as recalled in Section~\ref{subsec:intro-cultural-context}, but Asanuma showed that they become symmetric algebras of projective modules after adding variables: if $R$ is noetherian, then a polynomial ring in sufficiently many variables over $A$ is the symmetric algebra of a finitely generated projective $R$-module \cite[Thm.3.4, p.115]{Asanuma1987PolynomialFibreRings}.  When $R$ is itself a polynomial ring over a field, the Quillen--Suslin theorem makes this projective module free, and we obtain the following statement, which is the form in which we use Asanuma's theorem.
	
	\begin{theorem}[Stable polynomiality, after Asanuma]\label{thm:asanuma-stable-polynomiality}
		
		If $k$ is a field, $R=k^{[r]}$, and $A$ is an affine-space fibration of relative dimension $n$ over $R$, then there is an integer $N\geq0$ such that $A^{[N]}\cong R^{[n+N]}$ as $R$-algebras.  In particular, if $X=\Spec A$, then $X\times\mathbb A^N_k\cong\mathbb A^{r+n+N}_k$ compatibly with the morphisms to $\Spec R=\mathbb A^r_k$.
	\end{theorem}
	
	\begin{proof}
		
		Since $R$ is noetherian, Asanuma's structure theorem for algebras with polynomial fibers provides an integer $m\geq0$ and an $R$-algebra isomorphism between $A^{[m]}$ and the symmetric algebra of a finitely generated projective $R$-module $M$ (see \cite[Thm.3.4, p.115]{Asanuma1987PolynomialFibreRings}).  Its rank is $n+m$, as one sees by computing at any prime, where the fiber of $A^{[m]}$ is a polynomial ring in $n+m$ variables.  Now $R$ is a polynomial ring over a field, so the Quillen--Suslin theorem tells us that $M$ is free \cite{Quillen1976ProjectiveModules,Suslin1976ProjectiveModules}.  The symmetric algebra of a free module of rank $n+m$ is a polynomial ring in $n+m$ variables, so $A^{[m]}\cong R^{[m+n]}$ and we may take $N=m$.  The geometric assertion follows because $R^{[m+n]}=k^{[r+m+n]}$.
	\end{proof}
	
	\begin{remark}[Asanuma varieties after stabilization]
		\label{rem:asanuma-stabilized}
		For the Asanuma algebras of the introduction, the language of affine modifications gives a direct argument with explicit control on the number of variables.  Suppose $\iota\colon\mathbb A^q_k\hookrightarrow\mathbb A^n_k$ is a closed embedding with ideal $I\subset R=k[x_1,\ldots,x_n]$, so that $A_{\iota,d}=R[s][I/s^d]$.  Applying Lemma~\ref{lem:modification-properties}\ref{item:modification-cylinder} $N$ times shows that $A_{\iota,d}[w_1,\ldots,w_N]$ is the Asanuma algebra of the composite $\iota_N$ of $\iota$ with the inclusion $\mathbb A^n=\mathbb A^n\times\{0\}\subset\mathbb A^{n+N}$: stabilization enlarges the center, but leaves the divisor unchanged.  If $n+N\geq2q+2$, the embedding theorem of Jelonek, Kaliman, Nori and Srinivas \cite{Jelonek1987ExtensionEmbeddings,Kaliman1991ExtensionIsomorphisms,Srinivas1991EmbeddingDimension} provides an automorphism of $\mathbb A^{n+N}$ carrying $\iota_N$ to a coordinate embedding.  Extending this automorphism by fixing $s$ identifies $A_{\iota_N,d}$ with the Asanuma algebra of a coordinate subspace, which is $k[s,x_1,\ldots,x_q,x_{q+1}/s^d,\ldots,x_{n+N}/s^d]\cong k^{[n+N+1]}$.  Thus $X_{\iota,d}\times\mathbb A^N$ is an affine space as soon as $N\geq2q+2-n$; for Shastri's embeddings of the trefoil and figure-eight knots ($q=1$, $n=3$), one variable suffices.  In the terminology above, stabilization enlarges the attaching region until it can be straightened, and the knotting of $\iota$ is invisible after one stabilization.  Asanuma's own argument gives the bound $N=q$, which improves on this one only in codimension one \cite[Cor.~4.2]{Asanuma1999Nonlinearizable}.  Stabilizing the embedding, rather than the variety, can therefore hide the knotting entirely.  The product of Shastri's trefoil embedding with the identity of $\mathbb A^n$, for $n\geq1$, is a closed embedding $\mathbb A^{n+1}\hookrightarrow\mathbb A^{n+3}$ that is not rectifiable over $\mathbb R$ (see Section~\ref{subsec:intro-cultural-context}), but its Asanuma varieties are affine spaces: the ideal of the product embedding is generated by the ideal of Shastri's embedding, so each of its Asanuma algebras is a polynomial ring in $n$ variables over the corresponding Asanuma algebra of Shastri's embedding, and the latter becomes a polynomial ring after adjoining one variable, by the bound just quoted.
	\end{remark}
	
	The proof of Theorem~\ref{thm:asanuma-stable-polynomiality} gives no control over the number of variables that must be adjoined.  In practice, the varieties we construct below become affine spaces after adding a single variable, and the mechanism is always the same: an additive group action that translates the defining equation.  The slice theorem explains why one should expect this.  If $\Delta$ is an LND of $P$ with $\Delta(H)=1$, then $H$ is a slice, and Lemma~\ref{lem:slice-theorem} gives $P=(\ker\Delta)[H]$ with $\ker\Delta\cong P/\langle H\rangle$; thus the ambient space is the cylinder over the hypersurface $H=0$, and the variable that is added is the parameter of the action.  If instead $\Delta(H)=a$ is a nonzerodivisor of $R$, then $H$ is a local slice and the same conclusion holds after inverting $a$; the second hypothesis of Theorem~\ref{thm:one-variable-stabilisation-criterion} is what allows the argument to extend over the locus $a=0$.  To formulate this, we use an additive group action over a ring $R$ in its polynomial form, i.e., an $R$-algebra homomorphism $\alpha_t\colon P\to P[t]$ whose evaluation at $t=0$ is the identity and which satisfies $\alpha_u\circ\alpha_t=\alpha_{t+u}$ (in the composite, each homomorphism is extended by fixing the other parameter).  If $R$ contains $\mathbb Q$ and $\Delta$ is an LND of $P$ over $R$, then $\alpha_t=\exp(t\Delta)$ is such an action, and if $\Delta(H)=a$ is a constant, then $\alpha_t(H)=H+at$.
	
	\begin{theorem}[A one-variable stabilization criterion]
		\label{thm:one-variable-stabilisation-criterion}
		
		Suppose $R$ is a commutative ring, $a\in R$ is a nonzerodivisor, $C=R[z_1,\ldots,z_n]$, $P=C[L]$, and $H\in P$.  If there is an additive group action $\alpha_t$ on $P$ over $R$ with $\alpha_t(H)=H+at$, and the substitution $L\mapsto H$ induces a $(C/aC)$-algebra automorphism of $(C/aC)[L]$, then there is an $R$-algebra isomorphism
		\begin{equation}
			(P/\langle H\rangle)[w]\cong_R C[v]=R^{[n+1]}.
		\end{equation}
	\end{theorem}
	
	In words: the action converts stabilization by one variable into a change of the defining equation from $H$ to $H+aw$.  If $a$ is a unit, then this equation can be solved for $w$, and the hypersurface it defines is the graph of a function on $\Spec P$; this is the situation of the slice theorem (Lemma~\ref{lem:slice-theorem}), where $H/a$ is a slice and $\Spec P$ is the cylinder over the hypersurface $H=0$.  In general, $H/a$ is only a local slice, and solving for $w$ is possible only after inverting $a$.  What one obtains is the subring $P[H/a]$ of $P[a^{-1}]$, i.e., the affine modification of $\Spec P$ along the divisor $a=0$ with center $a=H=0$.  The second hypothesis says that, modulo $a$, the function $H$ is a coordinate; it implies that the center is also cut out by $a$ and $L-L_*$ for some $L_*\in C$, so the modification simply replaces the variable $L$ by $(L-L_*)/a$.  In the terminology of the discussion before Proposition~\ref{prop:codim-two-centers}, the center is a coordinate hyperplane in the divisor, and the modification is a cancelling pair; the additive group action is what converts stabilization into a modification of this kind.  The action need not preserve $C$, and the isomorphism need not respect the chosen copy of $C$; this flexibility is exactly what makes the criterion useful.
	
	\begin{proof}
		\noindent{\em Step 1: translating the equation.}  Extend $\alpha_t$ to $P[w]$ by fixing $w$, and then substitute $t=w$; write $\alpha_w$ for the resulting $R[w]$-algebra endomorphism of $P[w]$.  The identity $\alpha_u\circ\alpha_t=\alpha_{t+u}$ shows that $\alpha_{-w}$ is inverse to $\alpha_w$.  Since $\alpha_w(H)=H+aw$, the automorphism $\alpha_w$ identifies $(P/\langle H\rangle)[w]=P[w]/\langle H\rangle$ with
		\[
		T=P[w]/\langle H+aw\rangle,
		\]
		and it remains to identify $T$ with a polynomial ring over $C$.
		
		\smallskip
		\noindent{\em Step 2: identifying $T$ with an affine modification.}  We first observe that $a$ is a nonzerodivisor on $T$.  Write $\overline H$ for the image of $H$ in $(C/aC)[L]$.  Since $L$ is a nonzerodivisor in $(C/aC)[L]$ and $L\mapsto\overline H$ is an automorphism, $\overline H$ is a nonzerodivisor too.  If $af=Hg$ in $P$, then reducing modulo $a$ gives $\overline H\,\overline g=0$, so $g=ag'$; as $a$ is a nonzerodivisor on the polynomial ring $P$, we conclude $f=Hg'$.  Thus $a$ is a nonzerodivisor on $P/\langle H\rangle$, hence on $(P/\langle H\rangle)[w]$, and hence, via $\alpha_w$, on $T$.  Consequently $T$ embeds in $T[a^{-1}]=P[a^{-1}][w]/\langle w+H/a\rangle\cong P[a^{-1}]$, where the last isomorphism sends $w$ to $-H/a$, and the image of $T$ is the subring $P[H/a]$.
		
		\smallskip
		\noindent{\em Step 3: identifying the center.}  Choose $K\in C[L]$ lifting the inverse automorphism, so that $\overline H(\overline K(L))=L$ and $\overline K(\overline H(L))=L$ in $(C/aC)[L]$, and put $L_*=K(0)\in C$.  Evaluating the first identity at $L=0$ shows that $H(L_*)=ah_*$ for some $h_*\in C$, and since $H(L)-H(L_*)$ is divisible by $L-L_*$, there is $Q\in C[L]$ with
		\[
		H=(L-L_*)Q+ah_*.
		\]
		The second identity, together with the fact that $K(X)-K(0)$ is divisible by $X$, provides $R_1,U\in C[L]$ with $K(H(L))=L+aR_1(L)$ and $K(H(L))-K(0)=H(L)U(L)$, and hence
		\[
		L-L_*=HU-aR_1.
		\]
		Dividing both displayed identities by $a$ shows that $H/a$ and $v=(L-L_*)/a$ generate the same subring over $P$, i.e., $P[H/a]=P[v]$ inside $P[a^{-1}]$.
		
		\smallskip
		\noindent{\em Step 4: conclusion.}  Since $L=L_*+av$, we have $P[v]=C[L][v]=C[v]$, and $v$ is transcendental over $C$ because $C[v]\to C[a^{-1}][L]$ becomes an isomorphism after inverting the nonzerodivisor $a$.  Combining Steps 1--3 gives $(P/\langle H\rangle)[w]\cong T\cong P[H/a]=C[v]$.
	\end{proof}
	
	\subsection{Vanishing of the Makar-Limanov invariant for Asanuma algebras}
	\label{subsec:ML-vanishing}
	Recall from the introduction that if $\iota\colon\mathbb A^m_k\hookrightarrow\mathbb A^n_k$ is a closed immersion with ideal $I\subset R=k[x_1,\ldots,x_n]$, then the Asanuma algebra $A_{\iota,d}=R[s,I/s^d]$ is the subalgebra of $R[s,s^{-1}]$ generated by $R$, $s$ and the fractions $g/s^d$ with $g\in I$.  Our goal in this section is to show that, from the point of view of the Makar-Limanov invariant, Asanuma algebras attached to embeddings of codimension at least two carry no information whatsoever: whether or not $\iota$ is rectifiable, the invariant is trivial.  This is in sharp contrast with Gupta's positive-characteristic counterexamples recalled in Section~\ref{subsec:intro-cultural-context}, and the argument below explains why no such obstruction survives in characteristic zero once the codimension is at least two.
	
	\begin{theorem}\label{thm:general-embedding-ML}
		If $k$ is a field of characteristic zero and $\iota\colon\mathbb A^m_k\hookrightarrow\mathbb A^n_k$ is a closed immersion with $m\geq1$ and $n-m\geq2$, then, writing $I\subset R=k[x_1,\ldots,x_n]$ for its ideal,
		\[
		\ML_k\bigl(R[s,I/s^d]\bigr)=k\qquad\text{for every integer }d\geq1.
		\]
	\end{theorem}
	
	Let us explain the idea before getting into details.  After inverting every nonzero function pulled back along a suitable projection $\mathbb A^n\to\mathbb A^m$, the embedded copy of $\mathbb A^m$ becomes a finite set of points, and the Asanuma algebra becomes a cylinder over a Danielewski surface $s^du=P(w)$, with at least one free variable precisely because the codimension is at least two.  Such cylinders have LNDs that move $s$.  Clearing denominators produces an LND of $A_{\iota,d}$ moving $s$, while the ambient translations $s^d\partial/\partial x_i$ already cut the invariant down to $k[s]$.  For smooth centers, Proposition~\ref{prop:codim-two-centers} explains the phenomenon in the language of affine modifications: the center has codimension at least two in the divisor $s=0$, so functions with poles along the divisor are invariant under suitable translations, and already the Derksen invariant is everything.  The vanishing of the Makar-Limanov invariant requires the finer argument below.
	
	The appearance of cylinders here is no accident.  For fixed $P$ and varying $d$, the Danielewski surfaces $s^du=P(w)$ are total spaces of $\ga$-torsors over a non-separated scheme that depends only on $P$, and the Danielewski fiber product trick shows that the isomorphism class of their cylinders is independent of $d$; see Fieseler \cite{Fieseler1994} and Dubouloz \cite{Dubouloz2005} for further discussion.  The next lemma writes down an explicit LND on such a cylinder that moves $s$.  The formulas are special cases of the explicit formulas of Moser-Jauslin and Poloni \cite[\S\,5.2]{MoserJauslinPoloni2021} (Proposition~5.2.1 in the arXiv version).  We include the elementary verification because the flexibility results of Section~\ref{subsec:flexibility} need the derivation to be defined over a coefficient ring, not just over a field.
	
	\begin{lemma}\label{lem:explicit-moving-s-derivation}
		Suppose $C$ is an integral domain containing $\mathbb Q$, and $P\in C[w]$ is a monic polynomial of positive degree whose derivative $P'$ is invertible in $C[w]/(P)$.  If $d\geq1$ is an integer, then the algebra
		\[
		B_d=\frac{C[s,w,u,v]}{(s^du-P(w))}
		\]
		admits a locally nilpotent $C$-derivation $\delta$ with $\delta(s)=P'(w+sv)$.  In particular, $\delta(s)\neq0$, and the image of $\delta(s)$ in $B_d/(s)$ is a unit.
	\end{lemma}
	
	When $C=K$ is a field, the hypotheses on $P$ say simply that $P$ is monic and has no repeated roots in an algebraic closure of $K$.
	
	\begin{proof}
		Write $K$ for the fraction field of $C$.  Division by the polynomial $P(w)-s^du$, which is monic in $w$, shows that $B_d$ is a free $C[s,u,v]$-module with basis $1,w,\ldots,w^{\deg P-1}$.  Consequently, $B_d$ embeds in $K\otimes_CB_d=K[s,w,u,v]/(s^du-P(w))$, and we may verify identities in the latter ring.  That ring is a domain, since its defining polynomial is linear in $u$ and primitive over the unique factorization domain $K[s,w,v]$; its fraction field is $K(s,w,v)$.
		
		\smallskip
		\noindent{\em Step 1: an auxiliary polynomial.}  We first build $f\in C[w]$ with
		\begin{equation}
			f\equiv w\pmod P,\qquad P^d\mid P(f).
		\end{equation}
		To this end, choose $g\in C[w]$ with $gP'\equiv1\pmod P$, put $f_1=w$, and set $f_{j+1}=f_j-gP(f_j)$.  Each $f_j$ is congruent to $w$ modulo $P$.  If $P^j$ divides $P(f_j)$, then Taylor expansion gives
		\[
		P(f_{j+1})\equiv P(f_j)\bigl(1-gP'(f_j)\bigr)\equiv0\pmod{P^{j+1}},
		\]
		because $gP'(f_j)\equiv gP'(w)\equiv1\pmod P$.  Thus $f=f_d$ has the required properties.  These congruences also imply
		\begin{equation}\label{eq:auxiliary-derivative-divisibility}
			P^{d-j}\mid f^{(j)}\qquad(1\leq j<d).
		\end{equation}
		Indeed, the invertibility of $P'$ modulo $P$ means that $P$ has distinct roots in a splitting field.  At each root $\alpha$, we have $f(\alpha)=\alpha$, and writing $P(X)=(X-\alpha)P_1(X)$ with $P_1(\alpha)\neq0$, the divisibility $P^d\mid P(f)$ forces $(w-\alpha)^d\mid f(w)-\alpha$; differentiating $j$ times gives $(w-\alpha)^{d-j}\mid f^{(j)}$.  Since the roots are distinct, $P^{d-j}$ divides $f^{(j)}$ in $K[w]$, and therefore in $C[w]$, because the remainder after division by the monic polynomial $P^{d-j}$ already lies in $C[w]$.
		
		\smallskip
		\noindent{\em Step 2: new generators.}  In $B_d$, put
		\begin{equation}
			Z=w+sv,\qquad Y=\frac{P(Z)}s,\qquad Q=\frac{w-f(Z)}{s^d}.
		\end{equation}
		These fractions lie in $B_d$.  For $Y$, expand $P(w+sv)$ and use $P(w)=s^du$.  For $Q$, expand $f(w+sv)=\sum_jf^{(j)}(w)(sv)^j/j!$: the constant term contributes $w-f(w)$, which is divisible by $P(w)=s^du$; for $1\leq j<d$, the $j$th term is divisible by $s^jP(w)^{d-j}$ by \eqref{eq:auxiliary-derivative-divisibility}, hence by $s^d$; the remaining terms are visibly divisible by $s^d$.  Division by the monic polynomial $P$ shows that $a(Z)=(Z-f(Z))/P(Z)$ and $b(Z)=P(f(Z))/P(Z)^d$ are polynomials with coefficients in $C$, and a direct computation gives
		\begin{equation}\label{eq:explicit-cylinder-inverse}
			\begin{aligned}
				w&=f(Z)+s^dQ,\\
				v&=a(Z)Y-s^{d-1}Q,\\
				u&=b(Z)Y^d+\sum_{j=1}^{\deg P}\frac{P^{(j)}(f(Z))}{j!}\,s^{d(j-1)}Q^j.
			\end{aligned}
		\end{equation}
		The coefficients $1/j!$ lie in $C$ because $\mathbb Q\subset C$.  Therefore $s,Z,Y,Q$ generate $B_d$ as a $C$-algebra.
		
		\smallskip
		\noindent{\em Step 3: the derivation.}  The first two formulas in \eqref{eq:explicit-cylinder-inverse} show that $K(s,w,v)=K(s,Z,Q)$; comparing transcendence degrees, $s$, $Z$ and $Q$ are algebraically independent over $K$.  There is consequently a unique $K$-derivation $\delta$ of this field with
		\[
		\delta(s)=P'(Z),\qquad\delta(Z)=Y=\frac{P(Z)}s,\qquad\delta(Q)=0,
		\]
		and the quotient rule gives $\delta(Y)=0$.  Since $\delta$ sends each of the generators $s,Z,Y,Q$ into $B_d$, it preserves $B_d$.  Moreover, $\delta^2(Z)=0$ and, by induction, $\delta^j(s)=P^{(j)}(Z)Y^{j-1}$ for $j\geq1$, which vanishes once $j>\deg P$.  The elements killed by some power of $\delta$ form a subalgebra, again by the Leibniz rule; it contains the generators, so $\delta$ is locally nilpotent.  Finally, $\delta(s)=P'(Z)=P'(w+sv)$ is nonzero, because $Z$ is transcendental over $K$ and $P'\neq0$ in characteristic zero, and its image in $B_d/(s)=(C[w]/(P))[u,v]$ is $P'(w)$, which is a unit by hypothesis.
	\end{proof}
	
	Both proofs below reduce an Asanuma algebra, over a suitable coefficient ring, to a cylinder over a Danielewski surface; they differ only in how the coefficient ring is found.  The reduction itself is the following elementary observation.
	
	\begin{lemma}[Cylinder presentations]
		\label{lem:cylinder-presentation}
		Suppose $C$ is a commutative ring, $I\subset C[w,z_2,\ldots,z_c]$ is an ideal, and $I=(P(w),z_2-Q_2(w),\ldots,z_c-Q_c(w))$ for a monic polynomial $P\in C[w]$ and polynomials $Q_j\in C[w]$.  For every $d\geq1$, the assignments $u\mapsto P(w)/s^d$ and $v_j\mapsto(z_j-Q_j(w))/s^d$, together with the identity on $C[s,w]$, induce an isomorphism
		\[
		\frac{C[s,w,u,v_2,\ldots,v_c]}{(s^du-P(w))}\cong C[w,z_2,\ldots,z_c]\Bigl[s,\frac I{s^d}\Bigr].
		\]
	\end{lemma}
	
	\begin{proof}
		The homomorphism is surjective, because the displayed fractions generate $I/s^d$ and $z_j=Q_j(w)+s^dv_j$, and it becomes an isomorphism after inverting $s$.  Division by $P(w)-s^du$, which is monic in $w$, shows that its source is a free $C[s,u,v_2,\ldots,v_c]$-module with basis $1,w,\ldots,w^{\deg P-1}$, so multiplication by $s$ is injective on the source, which therefore embeds in its localization at $s$.  The homomorphism is consequently injective.
	\end{proof}
	
	\begin{proof}[Proof of Theorem~\ref{thm:general-embedding-ML}]
		Put $A=R[s,I/s^d]$ and $c=n-m\geq2$.  The ring $A$ is a domain, since it is a subring of $R[s,s^{-1}]$.
		
		\smallskip
		\noindent{\em Step 1: reduction to a Danielewski cylinder over a field.}  Suppose $\iota$ is given by polynomials $f_1,\ldots,f_n\in k[t_1,\ldots,t_m]$.  Since these generate $k[t_1,\ldots,t_m]$, some $m$ of them form a transcendence basis of $k(t_1,\ldots,t_m)$ over $k$; after reordering the ambient coordinates, we may assume $f_1,\ldots,f_m$ are algebraically independent.  Put $C=k[x_1,\ldots,x_m]$, which therefore maps injectively to $R/I$, and let $K$ be its fraction field.  The ring $L=K\otimes_C(R/I)$ is a localization of $k[t_1,\ldots,t_m]$, hence a domain, and it is generated over $K$ by finitely many algebraic elements; it is consequently a field, namely $k(t_1,\ldots,t_m)$, and $L/K$ is finite and separable.
		
		By the primitive element theorem, and since $k$ is infinite, a general $k$-linear combination $w$ of $x_{m+1},\ldots,x_n$ has image generating $L$ over $K$.  Complete $w$ to $k$-linear coordinates $w,z_2,\ldots,z_c$ on the span of $x_{m+1},\ldots,x_n$, let $P\in K[w]$ be the minimal polynomial of the image of $w$, which is monic with no repeated roots, and write the image of each $z_j$ as $Q_j(w)$ with $Q_j\in K[w]$.  The ideal $(P(w),z_2-Q_2(w),\ldots,z_c-Q_c(w))$ is contained in $I_K=I\,K[w,z_2,\ldots,z_c]$, and the quotient by it is the field $K[w]/(P)$, which maps onto $L$.  Therefore
		\[
		I_K=(P(w),z_2-Q_2(w),\ldots,z_c-Q_c(w)).
		\]
		Geometrically: over the generic point of $\mathbb A^m$, the embedded $\mathbb A^m$ is a finite set of geometric points, the coordinate $w$ separates them, and every other coordinate is a polynomial in $w$ on those points.  This is the ``shape lemma'' of Gianni and Mora (see \cite[Lemma~1.4 and Proposition~1.6]{GianniMora1989}).
		
		Now $A_K=K\otimes_CA$ is the localization $(C\setminus\{0\})^{-1}A=K[w,z_2,\ldots,z_c][s,I_K/s^d]$, so Lemma~\ref{lem:cylinder-presentation}, applied over $K$, gives
		\[
		A_K\cong\frac{K[s,w,u,v_2,\ldots,v_c]}{(s^du-P(w))},\qquad u=\frac{P(w)}{s^d},\quad v_j=\frac{z_j-Q_j(w)}{s^d}.
		\]
		
		\smallskip
		\noindent{\em Step 2: a derivation moving $s$ over $K$.}  Because $c\geq2$, the presentation of $A_K$ contains the free variable $v_2$, and $P$ is monic and separable.  Lemma~\ref{lem:explicit-moving-s-derivation}, applied with coefficient field $K$ to $K[s,w,u,v_2]/(s^du-P(w))$, therefore provides a locally nilpotent $K$-derivation with nonzero value on $s$.  Extending it by zero on $v_3,\ldots,v_c$ gives an LND $\delta$ of $A_K$ that is $K$-linear and moves $s$.
		
		\smallskip
		\noindent{\em Step 3: clearing denominators.}  The derivation $\delta$ kills $C\setminus\{0\}$, so we may multiply it by a suitable nonzero element of $C$ to obtain an LND $D$ of $A$ with $D(s)\neq0$ (see Lemma~\ref{lem:clearing-denominators}).
		
		\smallskip
		\noindent{\em Step 4: bounding the invariant.}  For each $i$, the partial derivative $\partial/\partial x_i$ of $R[s]$ kills $s$, so $D_i=s^d\partial/\partial x_i$ is an LND of $A$ (see Lemma~\ref{lem:modification-properties}\ref{item:modification-lift}), and the common kernel of $D_1,\ldots,D_n$ in $R[s,s^{-1}]$ is $k[s,s^{-1}]$.  Evaluation at the $k$-point $\iota(0)$ defines a homomorphism $R[s,s^{-1}]\to k[s,s^{-1}]$ fixing $k[s,s^{-1}]$, and it maps $A$ into $k[s]$ because every element of $I$ vanishes at $\iota(0)$.  It follows that $A\cap k[s,s^{-1}]=k[s]$, so $\ML_k(A)\subseteq k[s]$.  Finally, if $h\in k[s]$ is killed by $D$, then $0=D(h)=h'(s)D(s)$; since $A$ is a domain and $D(s)\neq0$, we get $h'=0$, so $h\in k$ in characteristic zero.  We conclude that $\ML_k(A)=k$.
	\end{proof}
	
	\begin{remark}
		It is worth isolating exactly where codimension two enters the argument above, and to compare it with Gupta's analysis in positive characteristic \cite{Gupta2014}.  The proof uses one free variable $v_2$ in the presentation of $A_K$, and the number of free variables available is $c-1=n-m-1$.  This explains both the scope of the argument and its limitation: it applies to every closed embedding of codimension at least two, whether or not the embedding is rectifiable, but it says nothing in codimension one.
		
		Gupta considers, over a field of characteristic $p>0$, algebras
		\[
		G=k[a,b,z,t]/(a^\ell b+z^{p^e}+t+t^{hp}),
		\]
		with $\ell>1$ and suitable restrictions on $e$ and $h$ (see \cite[Theorem~1.1 and Proposition~3.6]{Gupta2014}).  The embedded line in this construction has codimension one.  Fixing $z$ leaves a polynomial in $t$ with derivative $1$, but no extra free variable; fixing $t$ instead leaves a polynomial in $z$ whose derivative vanishes identically.  Her examples thus involve, in addition, an inseparability phenomenon that seems specific to positive characteristic.
		
		In characteristic zero, the Abhyankar--Moh--Suzuki theorem shows that closed embeddings of the affine line in the affine plane are rectifiable \cite{AbhyankarMoh1975,Suzuki1974}.  We do not know whether there exist non-rectifiable embeddings $\mathbb A^m\hookrightarrow\mathbb A^{m+1}$ with $m\geq2$; that there are none is the assertion of the Abhyankar--Sathaye conjecture \cite[\S\,4]{Kraft1996}.
	\end{remark}
	
	\subsection{Flexibility results}\label{subsec:flexibility}
	Triviality of the Makar-Limanov invariant says that additive group actions have no common invariants.  A much stronger property asks that these actions move every smooth point in every direction.  The difference is that triviality of the Makar-Limanov invariant is a condition on functions, whereas flexibility is a pointwise condition on tangent vectors.  If $X=\Spec A$ is smooth, then $\ML(A)=k$ says that every nonconstant regular function is changed by some locally nilpotent derivation somewhere on $X$, whereas flexibility says that the values of locally nilpotent derivations span the tangent space at every point, or equivalently that the $A$-linear combinations of locally nilpotent derivations exhaust $\operatorname{Der}_k(A)$.  Flexibility implies triviality of the Makar-Limanov invariant, but not conversely: Kovalenko constructs smooth Gizatullin surfaces with trivial Makar-Limanov invariant that have points fixed by every automorphism, and such points cannot be flexible \cite[Ex.~4.9]{Kovalenko2013NonHomogeneous}.  Between the two lies the existence of a single flexible point: for an irreducible affine variety $X$ over an algebraically closed field of characteristic zero, this is equivalent to $\SAut(X)$ acting on $X$ with an open orbit, and to triviality of the \emph{field} Makar-Limanov invariant, the field of rational $\SAut(X)$-invariants \cite[Prop.~5.1]{ArzhantsevEtAl2013Flexible}.  Triviality of the field invariant implies $\ML(X)=k$, but the converse fails in general \cite[Ex.~5.3(2)]{ArzhantsevEtAl2013Flexible}.  The notion was systematized by Arzhantsev, Flenner, Kaliman, Kutzschebauch and Zaidenberg \cite{ArzhantsevEtAl2013Flexible}, who related it to infinite transitivity of the group generated by additive group actions; earlier, Kaliman and Zaidenberg had used affine modifications to produce affine hypersurfaces with very transitive automorphism groups \cite{KalimanZaidenberg1999AffineModifications}.  If $k$ is a field and $X$ is an irreducible affine $k$-variety, let us write $X_{\mathrm{reg}}$ for its smooth locus.
	
	\begin{defn}
		A point $p\in X_{\mathrm{reg}}$ is called \emph{flexible} if
		\[
		T_pX=\operatorname{span}_k\{D(p):D\text{ is a locally nilpotent derivation of }k[X]\},
		\]
		where $D(p)$ is the tangent vector sending $f\in k[X]$ to $D(f)(p)$.  We will say that $X$ is \emph{flexible} if every point of $X_{\mathrm{reg}}$ is flexible.
	\end{defn}
	
	There are various well-studied equivalent characterizations of flexibility, and we mention some here.
	
	\begin{lemma}
		If $k$ is algebraically closed and $X$ is an irreducible affine $k$-variety of dimension at least two, then the following conditions are equivalent:
		\begin{enumerate}[noitemsep,topsep=1pt]
			\item[(i)] $X$ is flexible;
			\item[(ii)] there are finitely many LNDs $D_1,\ldots,D_q$ of $k[X]$ whose values span $T_pX$ at every $p\in X_{\mathrm{reg}}$;
			\item[(iii)] $\SAut(X)$ acts transitively on $X_{\mathrm{reg}}$;
			\item[(iv)] $\SAut(X)$ acts infinitely transitively on $X_{\mathrm{reg}}$: for every $m\geq1$ and any two ordered $m$-tuples $(p_1,\ldots,p_m)$ and $(q_1,\ldots,q_m)$ of distinct smooth points, there is $g\in\SAut(X)$ with $g(p_i)=q_i$ for all $i$.
		\end{enumerate}
	\end{lemma}
	
	\begin{proof}
		The equivalence of (i), (iii) and (iv) is \cite[Theorem 0.1]{ArzhantsevEtAl2013Flexible}.  To obtain (ii) from (i), choose at each smooth point finitely many LNDs whose values span the tangent space there.  The same collection spans on an open neighborhood, because in a local trivialization of the tangent bundle spanning is the nonvanishing of a maximal minor.  Since $X_{\mathrm{reg}}$ is noetherian, hence quasi-compact, finitely many of these neighborhoods suffice, and the union of the chosen collections gives (ii).  The converse is immediate from the definition.
	\end{proof}
	
	\subsubsection*{Flexibility of Asanuma varieties}
	We now show that the Asanuma varieties attached to embeddings of codimension at least two, rectifiable or not, are flexible.  The argument follows the proof of Theorem~\ref{thm:general-embedding-ML}, but requires more control: there, it sufficed to construct a derivation moving $s$ over the generic point of $\mathbb A^m$, whereas here we must construct one that moves $s$ at every point of a prescribed fiber.
	
	\begin{theorem}\label{thm:general-embedding-flexible}
		If $k$ is algebraically closed of characteristic zero and $\iota\colon\mathbb A^m_k\hookrightarrow\mathbb A^{m+r}_k$ is a closed immersion with $m\geq1$ and $r\geq2$, then, putting $n=m+r$ and writing $I\subset k[x_1,\ldots,x_n]$ for its ideal, the variety
		\[
		X_{\iota,d}=\Spec k[x_1,\ldots,x_n]\left[s,\frac I{s^d}\right]
		\]
		is a smooth, irreducible, flexible affine variety of dimension $n+1$ for every $d\geq1$.
	\end{theorem}
	
	The generic argument used a primitive element for the extension of function fields; to work over a neighborhood of a prescribed fiber, we instead need a projection that is \'etale along that fiber.
	
	\begin{lemma}\label{lem:finite-reduced-projection}
		Suppose $k$ is a field of characteristic zero, and $Y\subset\mathbb A^n_k$ is the image of a closed immersion of $\mathbb A^m_k$ with $1\leq m<n$.  For every $p\in Y(k)$, there are ambient affine linear coordinates $q_1,\ldots,q_m,z_1,\ldots,z_{n-m}$ such that $q\colon Y\to\mathbb A^m_k$ is finite and flat and is \'etale at every point of $q^{-1}(q(p))$.  In particular, this fiber is geometrically reduced, and there is an open neighborhood $U$ of $q(p)$ such that $q^{-1}(U)\to U$ is finite \'etale.
	\end{lemma}
	
	\begin{proof}
		Translate $p$ to the origin over $k$.  The ambient linear forms vanishing at $0$ restrict to a linear system on $Y$ with base locus exactly $\{0\}$, so by the characteristic zero Bertini theorem, successive general members cut out a scheme that is smooth away from $0$ and of the expected dimension \cite[\S\,4]{Kleiman1998Bertini}.  Since the ambient linear forms span $T_0^*Y$, we may also require their differentials at $0$ to be independent at each stage, which makes each successive intersection smooth at $0$ as well.  Thus, for general linear forms $q_1,\ldots,q_m$, the scheme $Y\cap V(q_1,\ldots,q_m)$ is zero-dimensional and smooth, hence reduced.
		
		We can simultaneously require the projection to be finite: if $\overline Y\subset\mathbb P^n$ is the projective closure, its part at infinity has dimension at most $m-1$, and the condition that the common projective kernel of the $q_i$ miss it is a nonempty open condition on their coefficients.  All these requirements hold on a nonempty open subset of the coefficient space defined over $k$, whose nonemptiness may be checked over an algebraic closure; since $k$ is infinite, this open set has a $k$-rational point.  Consequently, $q=(q_1,\ldots,q_m)\colon Y\to\mathbb A^m$ is finite, with reduced fiber over $0$.
		
		The map $q$ is flat by miracle flatness, since its source is smooth, hence Cohen--Macaulay, its target is regular, and its fibers are zero-dimensional \cite[Tag~00R4]{StacksProject}.  After extension to an algebraic closure, at every point $y$ of the fiber over $0$, smoothness of that zero-dimensional fiber says that $\ker(dq_y)=0$; since source and target of $dq_y$ have dimension $m$, it is an isomorphism, and the Jacobian criterion shows that $q$ is \'etale there.  \'Etaleness may be checked after extending the ground field, so $q$ is \'etale along the entire fiber over $0$.  The complement of the \'etale locus is closed, its image is closed because $q$ is finite, and it does not contain $0$; removing this image gives $U$.  Finally, independence of the $dq_i$ at $0$ implies independence of the linear forms $q_i$, which can therefore be completed to ambient linear coordinates; translating back proves the assertion.
	\end{proof}
	
	\begin{proof}[Proof of Theorem~\ref{thm:general-embedding-flexible}]
		Write $A=A_{\iota,d}$ and $Y=\iota(\mathbb A^m)$.  The ring $A$ is a finitely generated domain with $A[s^{-1}]=k[s,s^{-1},x_1,\ldots,x_n]$, so $\dim A=n+1$.  Every point of $s=0$ maps to $Y$, since $g=s^d(g/s^d)$ vanishes there for every $g\in I$.  We must keep the coefficients over a neighborhood of a prescribed fiber, rather than merely over a fraction field, and clear denominators without making the resulting derivation vanish on that fiber.
		
		\smallskip
		\noindent{\em Step 1: a cylinder presentation near a fiber.}  Fix $p\in Y$, and choose ambient affine linear coordinates $q_1,\ldots,q_m,z_1,\ldots,z_r$ such that $q|_Y$ is finite and flat and \'etale along $q^{-1}(a)$, where $a=q(p)$ (see Lemma~\ref{lem:finite-reduced-projection}).  Set $S_0=k[q_1,\ldots,q_m]$ and $B=k[Y]$.  The argument below applies to any finite projection with a nonempty reduced fiber over $a$, since finite flatness then follows from miracle flatness as before.
		
		Write $q^{-1}(a)=\{y_1,\ldots,y_b\}$, so that its coordinate ring is $k^b$.  Choose a linear combination $w$ of the remaining ambient coordinates taking distinct values at these points; such choices exist because each pair of points excludes just one proper hyperplane of coefficients.  Complete $w$ to linear coordinates $w,z_2,\ldots,z_r$, and write $\eta=w|_Y$.  Under the evaluation isomorphism $B/(q-a)B\cong k^b$, the elements $1,\eta,\ldots,\eta^{b-1}$ give the columns of the Vandermonde matrix $(\eta(y_i)^{j-1})$, whose determinant is nonzero because the values $\eta(y_i)$ are distinct; thus these elements form a basis of $B/(q-a)B$.  This is the point-separating coordinate of \cite[Lemma~1.4 and Proposition~1.6]{GianniMora1989}, now over a neighborhood rather than at the generic point.
		
		Because $B$ is finite and flat over $S_0$, it is locally free of constant rank $b$, so by Nakayama's lemma the map $S_0^b\to B$ given by these powers is an isomorphism at $a$, and it remains one after inverting some $h_0\in S_0$ with $h_0(a)\neq0$.  Expressing $\eta^b$ in this basis gives a monic polynomial $P$ of degree $b$ and an isomorphism $B[h_0^{-1}]\cong S_0[h_0^{-1}][w]/(P)$, whose specialization $P_a$ has the $b$ distinct roots $\eta(y_i)$.  The determinant of multiplication by $P'$ in this free algebra is therefore nonzero at $a$; inverting it as well, we obtain $C=S_0[h^{-1}]$ with $h(a)\neq0$ such that $P'$ is invertible modulo $P$.  Expressing each $z_j|_Y$ as $Q_j(\eta)$ with $Q_j\in C[w]$, we get $IC[w,z_2,\ldots,z_r]=(P(w),z_2-Q_2(w),\ldots,z_r-Q_r(w))$, since the quotient by the right-hand side is $C[w]/(P)$, which maps isomorphically to $B[h^{-1}]$.  Since $A[h^{-1}]=C[w,z_2,\ldots,z_r][s,I/s^d]$, Lemma~\ref{lem:cylinder-presentation} gives
		\begin{equation}\label{eq:pointwise-cylinder}
			A[h^{-1}]\cong C[s,w,u,v_2,\ldots,v_r]/(s^du-P(w)),\qquad u=\frac{P(w)}{s^d},\qquad v_j=\frac{z_j-Q_j(w)}{s^d}.
		\end{equation}
		
		These presentations also prove smoothness: at $s=0$, the $w$-derivative of the defining equation is $-P'(w)$, which is nonzero because $P'$ is invertible modulo $P$, and $C$ is a localization of a polynomial ring over $k$, so the Jacobian criterion applies.  Varying $p$ covers the special fiber, and the complement $s\neq0$ is already smooth.
		
		\smallskip
		\noindent{\em Step 2: a derivation moving $s$ over $C$.}  Since $r\geq2$, the variable $v_2$ is available in \eqref{eq:pointwise-cylinder}.  The ring $C$ is a domain containing $\mathbb Q$, $P$ is monic, and $P'$ is invertible in $C[w]/(P)$, so the moving-$s$ lemma (see Lemma~\ref{lem:explicit-moving-s-derivation}) gives a locally nilpotent $C$-derivation $\delta$ with $\delta(s)=P'(w+sv_2)$, which we extend by zero on $v_3,\ldots,v_r$.  Unlike the derivation in the proof of Theorem~\ref{thm:general-embedding-ML}, this one is defined over $C$, and its value on $s$ is a unit modulo $s$.
		
		\smallskip
		\noindent{\em Step 3: clearing denominators without losing the fiber.}  For a sufficiently large integer $N$, the derivation $E=h^N\delta$ preserves $A$ and is locally nilpotent (see Lemma~\ref{lem:clearing-denominators}).  At any point $\xi$ with $s(\xi)=0$ and $q(\xi)=a$, the value of $w$ is some $\eta(y_i)$, and hence
		\begin{equation}\label{eq:pointwise-nonvanishing}
			E(s)(\xi)=h(a)^NP_a'(\eta(y_i))\neq0,
		\end{equation}
		independently of the remaining normal coordinates.
		
		\smallskip
		\noindent{\em Step 4: tangent spanning.}  As in the proof of Theorem~\ref{thm:general-embedding-ML}, the commuting LNDs $D_i=s^d\partial/\partial x_i$ preserve $A$.  On every fiber $s=c\neq0$, they act by translations in the $n$ ambient coordinates, and their values span the tangent space to that fiber.  Fix one $E$ as above.  In its presentation over $C$, the coordinates $q_1,\ldots,q_m,w,v_2,\ldots,v_r$ are independent on $s=c\neq0$, and $E(s)=h(q)^NP'(w+cv_2)$; setting $q=a$ and choosing $w+cv_2$ outside the roots of $P_a'$ gives a point $\xi_0$ of this fiber with $E(s)(\xi_0)\neq0$.  For any other point $\xi$ of the same fiber, a composition $\phi$ of the automorphisms generated by the $D_i$ sends $\xi_0$ to $\xi$, since on this fiber they act by $x_i\mapsto x_i+tc^d$ and $c^d\neq0$.  The conjugate $E_\xi=(\phi^*)^{-1}\circ E\circ\phi^*$ is again locally nilpotent, and since $\phi$ fixes $s$, it satisfies $E_\xi(s)(\xi)=E(s)(\xi_0)\neq0$.  Consequently, $E_\xi(\xi)$ lies outside the tangent space to the fiber, which is the kernel of $ds$ at $\xi$ and is spanned by the $D_i(\xi)$, and these $n+1$ vectors span $T_\xi X_{\iota,d}$.
		
		Finally, for $\xi$ with $s(\xi)=0$, perform the construction with $p$ the image of $\xi$ in $Y$.  Equation~\eqref{eq:pointwise-nonvanishing} gives $E(s)(\xi)\neq0$, so the function $s$ along the orbit $\tau\mapsto\exp(\tau E)\cdot\xi$ is a polynomial with nonzero derivative at $\tau=0$, and some orbit point lies in $s\neq0$.  Conjugating the spanning LNDs there by the inverse automorphism gives LNDs spanning $T_\xi X_{\iota,d}$.  This proves flexibility at every point.
	\end{proof}
	
	\subsubsection*{Flexibility of cylinders over Koras--Russell threefolds}
	The origin of the Koras--Russell threefolds, and the role of the Makar-Limanov invariant in distinguishing the Russell cubic from affine space, were recalled in Section~\ref{subsec:intro-cultural-context}; Kaliman and Makar-Limanov extended that argument to the other Koras--Russell threefolds \cite{KalimanMakarLimanov1997}.  Since these threefolds are diffeomorphic to $\mathbb R^6$, the cylinder over the Russell cubic became a natural test case for cancellation.  As noted in Remark~\ref{remintro:trivial-ML}, Dubouloz proved that over $\mathbb C$ this cylinder has trivial Makar-Limanov invariant \cite{Dubouloz2009RussellCylinder}, so the invariant cannot distinguish it from $\mathbb C^4$.  The next result strengthens this to flexibility, for a family of threefolds that includes the Koras--Russell threefolds of the first kind; it arises from analyzing the explicit derivation in \cite[Section 7, Proposition 7.2]{DuboulozMoserJauslinPoloni2010}.  For the Russell cubic itself, Poloni had already proved flexibility of the cylinder, by constructing four explicit additive group actions on an equivalent embedding of the cylinder in ${\mathbb A}^5$ \cite{Poloni2026RussellCylinder}; for $e=3$, the derivation $E$ in the proof below agrees with one of his after a change of coordinates.
	
	\begin{theorem}\label{thm:russell-cylinder-flexible}
		If $k$ is algebraically closed of characteristic zero and $e\geq2$ is an integer, then the cylinder
		\[
		Y_e=\Spec R_e,\qquad R_e=k[x,y,z,t,w]/\langle x+x^2y+z^2+t^e\rangle,
		\]
		is flexible.  In particular, if $e\geq3$ is odd, then the cylinder over the Koras--Russell threefold of the first kind $x+x^2y+z^2+t^e=0$ is flexible; for $e=3$, this is the cylinder over the Russell cubic.
	\end{theorem}
	
	\begin{proof}
		The coordinate ring is a domain, because the defining polynomial is linear in $y$ and primitive over $k[x,z,t,w]$, and $Y_e$ is smooth, since the partial derivatives $1+2xy$, $x^2$, $2z$, $et^{e-1}$ and $0$ cannot all vanish.
		
		\smallskip
		\noindent{\em Step 1: coordinates on an open subset.}  In $R_e$, put
		\begin{equation}\label{eq:russell-cylinder-coordinates}
			\begin{aligned}
				u&=y+w^2,& b&=z+xw,& a&=xu-2wb,\\
				v&=a+1,& c&=2vw+bu,& h&=cv.
			\end{aligned}
		\end{equation}
		The defining equation becomes $xv+b^2+t^e=0$, and $cb+av=(2vw+bu)b+(xu-2wb)v=u(b^2+xv)=-ut^e$.  Since $h=2$ at the point $(0,0,0,0,1)$, we may invert $h$ and solve:
		\begin{equation}\label{eq:russell-cylinder-inverse}
			b=-\frac{av+ut^e}c,\qquad x=-\frac{b^2+t^e}v,\qquad w=\frac{c-bu}{2v},\qquad z=b-xw,\qquad y=u-w^2.
		\end{equation}
		These formulas identify $R_e[h^{-1}]$ with $k[a,c,u,t,c^{-1},(a+1)^{-1}]$, with $a,c,u,t$ independent: starting from independent $a,c,u,t$, the displayed expressions satisfy $xu-2wb=(-ut^e-bc)/v=a$ and $2vw+bu=c$, recover $y+w^2=u$ and $z+xw=b$, and satisfy $x+x^2y+z^2+t^e=xv+b^2+t^e=0$.
		
		\smallskip
		\noindent{\em Step 2: four locally nilpotent derivations.}  On this localization, let $E=h\partial_t$, fixing $a,c,u$.  Differentiating \eqref{eq:russell-cylinder-inverse} gives
		\begin{equation}\label{eq:russell-cylinder-E}
			\begin{aligned}
				E(b)&=-et^{e-1}uv,& E(x)&=-et^{e-1}(c-2bu),& E(w)&=\tfrac e2t^{e-1}u^2,\\
				E(y)&=-et^{e-1}wu^2,& E(z)&=E(b)-wE(x)-xE(w),& E(t)&=h,
			\end{aligned}
		\end{equation}
		all of which belong to $R_e$, so $E$ preserves $R_e$.  It is locally nilpotent on the localization, because $h$ does not involve $t$ and all five generators are polynomials in $t$ over $k[a,c,u,c^{-1},(a+1)^{-1}]$, and hence on $R_e$.  Together with $E$, we use
		\[
		D_z=x^2\partial_z-2z\partial_y,\qquad D_t=x^2\partial_t-et^{e-1}\partial_y,\qquad W=\partial_w,
		\]
		each of which preserves the defining equation and is triangular, hence locally nilpotent.
		
		\smallskip
		\noindent{\em Step 3: tangent spanning.}  Conjugation by an automorphism preserves local nilpotence and transports values by its differential, so it suffices to move each point to one where the four displayed values are independent.  The exponential actions are polynomial maps, and we check tangent spanning at $k$-points.
		
		First suppose $x=\xi\neq0$.  This fiber is affine three-space with coordinates $z,t,w$, which $D_z,D_t,W$ translate, the first two with nonzero speed $\xi^2$.  We may therefore move any point of the fiber to one with $w=0$, $z=1$ and $t=\alpha$, where $\alpha\neq0$ and $\xi+1+\alpha^e\neq0$.  At this point $y=-(\xi+1+\alpha^e)/\xi^2\neq0$, and since $u=y$, $b=z=1$ and $c=y$ when $w=0$, \eqref{eq:russell-cylinder-E} gives $E(x)=e\alpha^{e-1}y\neq0$.  The values of $D_z,D_t,W$ span the tangent space to the fiber, and the value of $E$ lies outside it, so the four values span the tangent space to $Y_e$.
		
		Next suppose $x=0$ and $(z,t)\neq(0,0)$.  The equation $z^2=-t^e$ forces $zt\neq0$, and substitution in \eqref{eq:russell-cylinder-E} gives $E(x)=-et^{e-1}(2w-yz-5zw^2)$.  A translation in $w$ makes this value nonzero, since the expression in parentheses is a nonzero quadratic polynomial in $w$.  At the resulting point $p$, the function $x(\exp(\lambda E)p)$ is a polynomial in $\lambda$ with nonzero derivative at zero, so some value of $\lambda$ moves $p$ into $x\neq0$, where tangent spanning is already proved.
		
		Finally, suppose $x=z=t=0$, and translate $w$ to $1$.  Then $a=0$, $v=1$ and $c=2$, so $h=2$.  Since $E(t)=h$ and $E(h)=0$, the orbit satisfies $t(\exp(\lambda E)p)=2\lambda$, and for $\lambda\neq0$ it leaves $\{x=z=t=0\}$, where one of the preceding cases applies.  Conjugation transports the spanning derivations back to the original point, which proves flexibility everywhere.
	\end{proof}
	
	\subsection{Modifications of Danielewski cylinders}
	\label{mbc:section}
	In Sections~\ref{subsec:ML-vanishing} and~\ref{subsec:flexibility}, we observed that, insofar as ``classical'' invariants such as the Makar-Limanov and Derksen invariants, or, in many cases, flexibility, are concerned, the known putative counterexamples to cancellation are indistinguishable from affine space.  The example of \cite{Ope26} is different: these ``classical'' invariants {\em do} detect it, and in this section we rework it.  As sketched in the introduction, it arises from two successive affine modifications of a family of affine spaces over a line: the first is centered on a Danielewski cylinder in the special fiber, which destroys stable polynomiality, and the second is centered on an affine plane embedded in that cylinder, which repairs the special fiber so that it becomes an affine space again.
	
	This geometric description is not provided in \cite{Ope26}, and it shows that the example lies within the realm of known constructions: it is a small modification of the Danielewski constructions recalled in Section~\ref{subsec:intro-cultural-context}, and its analysis uses the techniques developed for them, above all the rigidity of locally nilpotent derivations that goes back to Makar-Limanov's work on the surfaces $x^ny=P(z)$; see also Gaifullin and Petrov for related cancellation questions and Makar-Limanov invariants \cite{GP26}.  We do not say this to diminish the example: combining existing techniques in a new way is something mathematicians have routinely called progress, and what has changed is the scale on which such combinations can now be explored.  Accordingly, the directions in which we generalize it are ones along which Danielewski's construction has long been developed:
	\begin{itemize}[noitemsep,topsep=1pt]
		\item the Danielewski surface may be any surface $x^ny=z\varphi(x,z)$ subject to a mild condition, including surfaces whose equation depends on $x$, as for the Danielewski hypersurfaces classified by Poloni \cite{Pol09};
		\item the orders $e+\ell$ and $e$ of the two modifications may vary, as the exponent $n$ does in Danielewski's original surfaces;
		\item the base may be any affine space ${\mathbb A}^r$, with the modifications taken along a monomial divisor, as for the generalized Asanuma varieties \cite{GhoshGupta2023Asanuma};
		\item varying the coefficients of $\varphi$ produces families with arbitrarily many parameters whose members are pairwise nonisomorphic (Section~\ref{mbc:moduli:section}), and the separation of parameters rests on the rigidity of locally nilpotent derivations (Lemma~\ref{mbc:lem:rigidity});
		\item the resulting fibrations give counterexamples to the Dolgachev--Weisfeiler conjecture and to the stable variable conjecture (Theorem~\ref{mbc:thm:main} and Section~\ref{mbc:complements}).
	\end{itemize}
	We develop the mechanism once and for all, and treat these directions as applications.  Two points of view on the construction recur below, and the reader may find one more congenial than the other.  Homotopically, the first modification attaches a handle and the second cancels it (Proposition~\ref{prop:modification-homotopy} and the table following it).  Algebraically, from the point of view of additive group actions, what matters is that the second center is a hypersurface in the special fiber that no nontrivial additive group action on that fiber preserves; this is the hypothesis of Proposition~\ref{prop:rigid-modifications}, and it is what fails for the centers of codimension at least two in Sections~\ref{subsec:ML-vanishing} and~\ref{subsec:flexibility}.
	
	\subsubsection*{The construction}
	The construction depends on a fair amount of data.  This is deliberate: our goal is not a single example but families with moduli, and each piece of data below is a parameter that can be varied more or less independently.  The data fall into three groups: a Danielewski surface, which determines the center of the first modification; the orders of the two modifications; and the base over which they are performed.  We describe these in turn, and then write down the two modifications.
	
	Recall that Poloni calls a surface in ${\mathbb A}^3$ defined by an equation $x^ny=Q(x,z)$, where $n\geq1$ and $Q(0,z)$ has degree at least two, a \emph{Danielewski hypersurface} \cite{Pol09}; see also Dubouloz and Poloni \cite{DuboulozPoloni2006Danielewski}.  We use the case $Q=z\varphi(x,z)$, in which one root of $Q(0,z)$ is placed at $z=0$.  Fix an integer $n\geq1$ and a polynomial $\varphi\in k[x,z]$, put $\psi(t)=\varphi(0,t)$, and assume throughout that
	\begin{equation}\label{mbc:eq:psi-condition}
		\psi\text{ is nonconstant},\qquad\psi(0)\neq0,\qquad\text{and }\psi\text{ has no repeated roots}.
	\end{equation}
	The last two conditions say that $Q(0,z)=z\psi(z)$ has no repeated roots, which makes the surface $x^ny=z\varphi(x,z)$ smooth; the first says that $Q(0,z)$ has degree at least two, so that the fiber over $x=0$ has at least two components, as for Danielewski's original surfaces.  We also fix a B\'ezout identity, which will be used to write down the second center.  Write $\varphi(x,z)=\varphi(x,0)+z\theta(x,z)$.  Since $\varphi(0,0)=\psi(0)\neq0$, the polynomials $\varphi(x,0)$ and $x^n$ are relatively prime, and we fix $\alpha,\beta\in k[x]$ with
	\begin{equation}\label{mbc:eq:bezout}
		\alpha(x)\varphi(x,0)+\beta(x)x^n=1.
	\end{equation}
	Next come the orders and the base.  Fix integers $e\geq2$ and $\ell\geq0$; the first modification will have order $e+\ell$ and the second order $e$.  Fix also $r\geq1$ and $a_1,\ldots,a_r\geq1$, which determine the base and the divisor along which we modify, and put
	\[
	\rho=s_1^{a_1}\cdots s_r^{a_r}.
	\]
	The base is ${\mathbb A}^r=\Spec k[s_1,\ldots,s_r]$, and both modifications take place along the monomial divisor $\rho=0$; the example of \cite{Ope26} has $r=1$ and $\rho=s_1$.
	
	We can now write down the first modification.  It starts from the trivial family ${\mathbb A}^3_{k[s_1,\ldots,s_r]}$ and modifies it along $\rho=0$ with center the Danielewski surface; its fiber over $\rho=0$ is the cylinder over that surface.  The {\em Danielewski threefold} and the {\em first modification} are
	\begin{equation}\label{mbc:eq:R}
		R=\frac{k[x,y,z,u]}{\langle\Delta\rangle},\qquad S_\rho=\frac{k[s_1,\ldots,s_r,x,y,z,u]}{\langle\Delta-\rho^{e+\ell}u\rangle},\qquad\Delta=x^ny-z\varphi(x,z);
	\end{equation}
	thus $S_\rho=k[s_1,\ldots,s_r,x,y,z][\Delta/\rho^{e+\ell}]$.
	
	The second modification is centered on an affine plane in this cylinder.  To describe the plane, we need coordinates adapted to it.  In $k[x,y,z,u]$, and hence in $R$ and $S_\rho$, put
	\begin{equation}\label{mbc:eq:subalgebra}
		\begin{aligned}
			Y_0&=y-x^n(x-u^3)\theta(x,z),& \sigma&=\alpha(x)Y_0+\beta(x)z,\\
			\eta&=\varphi(x,0)z-x^nY_0,& f&=x-\sigma^2-u^3.
		\end{aligned}
	\end{equation}
	The plane is cut out by $f$ and $\eta$, and the {\em second modification} is the subalgebra
	\[
	B_\rho=S_\rho\bigl[f/\rho^e,\eta/\rho^e\bigr]\subset S_\rho[\rho^{-1}],
	\]
	and we write $F=f/\rho^e$ and $J=\eta/\rho^e$.  The notation suppresses the fixed choices of $\varphi$, $n$, $e$ and $\ell$.
	
	The change of variables from $(Y_0,z)$ to $(\sigma,\eta)$ is given by a matrix of determinant one over $k[x]$, by \eqref{mbc:eq:bezout}, with inverse
	\begin{equation}\label{mbc:eq:inverse}
		z=x^n\sigma+\alpha(x)\eta,\qquad Y_0=\varphi(x,0)\sigma-\beta(x)\eta.
	\end{equation}
	Thus $x,\sigma,\eta,u$ are coordinates on ${\mathbb A}^4$.
	
	To work with $B_\rho$, we need an explicit equation for it.  In the coordinates just introduced, a direct expansion using $x^ny=x^nY_0+x^{2n}(x-u^3)\theta$ and $z\varphi=z\varphi(x,0)+z^2\theta$ gives
	\begin{equation}\label{mbc:eq:Delta-identity}
		\Delta=-\eta+\theta(x,z)\bigl(x^{2n}f-2\alpha(x)\sigma x^n\eta-\alpha(x)^2\eta^2\bigr).
	\end{equation}
	Substituting $f=\rho^eF$ and $\eta=\rho^eJ$ and dividing by $\rho^e$ leads to the polynomial
	\begin{equation}
		H_\rho=\theta(x,z)\bigl(x^{2n}F-2\alpha(x)\sigma x^nJ-\rho^e\alpha(x)^2J^2\bigr)-J-\rho^\ell u\in k[s_1,\ldots,s_r,\sigma,u,F,J],
	\end{equation}
	in which $x=\sigma^2+u^3+\rho^eF$ and $z=\sigma x^n+\rho^e\alpha(x)J$ abbreviate polynomials, not additional variables.
	
	Finally, one more change of variables will be used to identify the fibers of $B_\rho$ over $\rho=0$ with affine spaces.  Put $h=\sigma^2+u^3$, $\theta_0=\theta(h,\sigma h^n)$ and $\alpha_0=\alpha(h)$, and consider the linear change of variables
	\begin{equation}\label{mbc:eq:LM}
		\begin{aligned}
			L&=\theta_0h^{2n}F-(1+2\alpha_0\theta_0\sigma h^n)J,\\
			M&=(1-2\alpha_0\theta_0\sigma h^n)F+4\alpha_0^2\theta_0\sigma^2J
		\end{aligned}
	\end{equation}
	over $k[\sigma,u]$, whose determinant is $(1-2\alpha_0\theta_0\sigma h^n)(1+2\alpha_0\theta_0\sigma h^n)+4\alpha_0^2\theta_0^2\sigma^2h^{2n}=1$.
	
	\begin{ex}\label{mbc:ex:families}
		Two choices of $\varphi$ will concern us.
		\begin{enumerate}[noitemsep,topsep=1pt,label=(\roman*)]
			\item If $q\in k[z]$ is squarefree of degree at least two with $q(0)=0$ and $q'(0)=1$, then $\varphi=q(z)/z$ satisfies \eqref{mbc:eq:psi-condition}.  Here $\varphi(x,0)=1$, so we may take $\alpha=1$ and $\beta=0$; then $\sigma=y-x^n(x-u^3)\theta(z)$ and $\eta=z-\sigma x^n$.  Any squarefree polynomial of degree at least two can be brought to this form by translating one of its roots to $0$ and rescaling $y$.  The example of \cite[Eq.(2.1)]{Ope26} is the case $q=z(z+1)$, $n=1$, $e=2$, $\ell=1$, $r=1$, $a_1=1$: its equation is
			\[
			B_{s_1}=\frac{k[s_1,\sigma,u,F,J]}{\langle x^2F-(1+2\sigma x)J-s_1^2J^2-s_1u\rangle},\qquad x=\sigma^2+u^3+s_1^2F,
			\]
			and the plane is $(\sigma,u)\mapsto(\sigma^2+u^3,\ \sigma+\sigma^2(\sigma^2+u^3),\ \sigma(\sigma^2+u^3),\ u)$ in the cylinder over $xy=z(z+1)$.
			\item If $A\in k[x]$ has $A(0)=1$, then $\varphi=z+2A(x)$ satisfies \eqref{mbc:eq:psi-condition} with $\psi(t)=t+2$.  Here $\theta=1$, the surface is $x^ny=z(z+2A(x))$, and $\alpha$ is an inverse of $2A$ modulo $x^n$.  This choice underlies the families with many parameters in Section~\ref{mbc:moduli:section}.
		\end{enumerate}
	\end{ex}
	
	Lemma~\ref{mbc:lem:open} gives the description of the ring obtained after both modifications that we use throughout: $B_\rho$ is the hypersurface $H_\rho=0$ in $\mathbb A^{r+4}$, smooth over the base $\mathbb A^r$, with every fiber an affine three-space.  Case (i) of Example~\ref{mbc:ex:families} with $r=1$ is the family over a single base variable from \cite{Ope26} described in the introduction, and case (ii) underlies the families $B_{\mathbf c,\rho}$ of Theorem~\ref{thmintro:firstformulation}, in which the coefficient vector $\mathbf c$ is the parameter (see Section~\ref{mbc:moduli:section}).  The remaining assertions of the lemma, that $S_\rho$ and $B_\rho$ agree after inverting $\rho$ and that each $s_i$ is prime in $S_\rho$ with residue ring the Danielewski threefold $R$, are the inputs to the invariant computations below.
	
	\begin{lemma}[The two modifications]
		\label{mbc:lem:open}
		The algebras $S_\rho\subset B_\rho$ are domains, and the assignment $(\sigma,u,F,J)\mapsto(\sigma,u,f/\rho^e,\eta/\rho^e)$ induces a $k[s_1,\ldots,s_r]$-algebra isomorphism
		\[
		k[s_1,\ldots,s_r,\sigma,u,F,J]/\langle H_\rho\rangle\cong B_\rho.
		\]
		After inverting $\rho$, one has $S_\rho[\rho^{-1}]=B_\rho[\rho^{-1}]=k[s_1^{\pm1},\ldots,s_r^{\pm1}][x,y,z]$.  Each $s_i$ is prime in $S_\rho$, with $S_\rho/\langle s_i\rangle\cong R[s_j:j\neq i]$.  The morphism $\Spec B_\rho\to\Spec k[s_1,\ldots,s_r]$ is smooth and surjective of relative dimension three, and its fiber over every point $b$ is ${\mathbb A}^3_{\kappa(b)}$; over the points where $\rho$ vanishes, the fiber has coordinates $\sigma,u,M$.  Finally, the second center satisfies
		\begin{equation}
			S_\rho/\langle\rho^e,f,\eta\rangle\cong(k[s_1,\ldots,s_r]/\langle\rho^e\rangle)[\sigma,u].
		\end{equation}
	\end{lemma}
	
	\begin{proof}
		The defining polynomial $\Delta-\rho^{e+\ell}u$ of $S_\rho$ is linear in $u$ and primitive, since no $s_i$ divides $\Delta$, so $S_\rho$ is a domain, and $u=\Delta/\rho^{e+\ell}$ shows that $S_\rho[\rho^{-1}]=k[s_1^{\pm1},\ldots,s_r^{\pm1}][x,y,z]$.  Setting $s_i=0$ in its equation gives $R[s_j:j\neq i]$, which is a domain because $\Delta$ is irreducible (it is linear in $y$, and $x^n$ and $z\varphi$ are relatively prime because $\psi(0)\neq0$); thus each $s_i$ is prime.
		
		The identity \eqref{mbc:eq:Delta-identity} shows that $\rho^eH_\rho$ maps to $\Delta-\rho^{e+\ell}u=0$ in $S_\rho$, so the displayed homomorphism is well defined.  It is surjective, because the formulas
		\[
		x=\sigma^2+u^3+\rho^eF,\qquad z=x^n\sigma+\alpha(x)\rho^eJ,\qquad y=\varphi(x,0)\sigma-\beta(x)\rho^eJ+x^n(x-u^3)\theta(x,z),
		\]
		obtained from \eqref{mbc:eq:inverse}, recover the generators of $S_\rho$.  After inverting $\rho$, the same formulas and \eqref{mbc:eq:subalgebra} give mutually inverse identifications of $k[s_1^{\pm1},\ldots,s_r^{\pm1}][\sigma,u,F,J]$ with $k[s_1^{\pm1},\ldots,s_r^{\pm1}][x,y,z,u]$, under which $H_\rho=\rho^{-e}\Delta-\rho^\ell u$; in these coordinates $H_\rho$ is linear in $u$ with unit coefficient, hence irreducible, and the localized homomorphism is an isomorphism.  Modulo $s_i$, the polynomial $H_\rho$ reduces to $L$ if $\ell>0$ and to $L-u$ if $\ell=0$, which is nonzero; thus no $s_i$ divides $H_\rho$, and unique factorization in $k[s_1,\ldots,s_r,\sigma,u,F,J]$ shows that $H_\rho$ is irreducible.  Therefore the source is a domain, it injects into its localization at $\rho$, and the homomorphism is an isomorphism.
		
		The same reduction modulo $\rho$ shows that over any point where $\rho$ vanishes, the fiber has coordinates $\sigma,u,M$, using that $(F,J)\mapsto(L,M)$ is invertible.  Over points where $\rho$ does not vanish, the fiber has coordinates $x,y,z$.  Off $\rho=0$, smoothness is clear from the polynomial presentation.  Along $\rho=0$, the partial derivatives of $H_\rho$ with respect to $F$ and $J$ reduce to $\theta_0h^{2n}$ and $-(1+2\alpha_0\theta_0\sigma h^n)$, because $x$ and $z$ depend on $F$ and $J$ only through multiples of $\rho^e$; these generate the unit ideal by the determinant identity for \eqref{mbc:eq:LM}, so the Jacobian criterion \cite[Tags 00T6, 00T7]{StacksProject} gives smoothness of relative dimension three.
		
		Finally, modulo $\langle\rho^e,f,\eta\rangle$, the formulas \eqref{mbc:eq:inverse} become $x=\sigma^2+u^3$, $z=\sigma x^n$ and $y=\varphi(x,0)\sigma+x^n(x-u^3)\theta(x,z)$, which identify the quotient with $(k[s_1,\ldots,s_r]/\langle\rho^e\rangle)[\sigma,u]$; the relation $\Delta=\rho^{e+\ell}u$ holds there because both sides vanish by \eqref{mbc:eq:Delta-identity}.
	\end{proof}
	
	We can now state what we prove about $B_\rho$.  The three parts of the theorem supply the three properties a counterexample needs: invariants that distinguish $B_\rho$ from a polynomial ring, a cylinder that is an affine space, and a fibration over the base that is not Zariski locally trivial; the last of these is itself deduced from the kernel containment in part~\ref{item:main-ML}.
	
	\begin{theorem}\label{mbc:thm:main}
		Under the standing hypotheses \eqref{mbc:eq:psi-condition}, $n\geq1$, $e\geq2$, $\ell\geq0$, $r\geq1$ and $a_1,\ldots,a_r\geq1$, the following hold.
		\begin{enumerate}[noitemsep,topsep=1pt,label=(\roman*)]
			\item\label{item:main-ML} The kernel of every nonzero LND of $B_\rho$ is contained in $S_\rho$, $\DK(B_\rho)=S_\rho$, and $\ML(B_\rho)=k[s_1,\ldots,s_r]$.
			\item\label{item:main-cylinder} There is a $k[s_1,\ldots,s_r]$-algebra isomorphism $B_\rho[w]\cong k[s_1,\ldots,s_r,t_1,t_2,t_3,t_4]$.
			\item\label{item:main-DW} The morphism $\Spec B_\rho\to\Spec k[s_1,\ldots,s_r]$ is a smooth affine-space fibration of relative dimension three, and it is Zariski locally trivial over a neighborhood of a point if and only if $\rho$ does not vanish at that point.
		\end{enumerate}
		In particular, $\Spec B_\rho$ is a smooth affine $(r+3)$-fold that is not isomorphic to affine space, but whose product with ${\mathbb A}^1$ is isomorphic to ${\mathbb A}^{r+4}$; it is a counterexample to the conjecture of Dolgachev and Weisfeiler described in the introduction.
	\end{theorem}
	
	Let us outline the proof, which occupies the remainder of this subsection and the next.  The heart of the matter is the containment of kernels in \ref{item:main-ML}.  Since $S_\rho$ is cut out inside $B_\rho$ by the condition that the valuations along the parameter divisors $s_i=0$ be nonnegative, an invariant outside $S_\rho$ has positive degree for one of these valuations.  Passing to the associated graded algebra, which is again a modification of $R[s_1,\ldots,s_r]$, the center becomes the plane $\Pi\subset\Spec R$; it is not principal, but it becomes principal after pulling back to the $\mathbb G_m$-torsor of a suitable line bundle $\mathcal L$ on $\Spec R$ (the complement of its zero section), and additive group actions lift to this torsor.  On the lifted algebra, the modification has the shape $\rho^eV=v$, and a degree calculation (Lemma~\ref{mbc:lem:extraction}) extracts from the hypothetical derivation a derivation $E$ of the torsor with $E^2(v)=0$.  The decisive input is a rigidity statement (Lemma~\ref{mbc:lem:rigidity}): no such $E$ exists, essentially because the plane meets the divisor $\{x=z=0\}$ in a cusp $\sigma^2+u^3=0$, and the equation of a cusp is rigid by the polynomial $abc$ theorem.  The remaining assertions then follow from explicit derivations, from the stabilization criterion of Theorem~\ref{thm:one-variable-stabilisation-criterion}, and from the intrinsic nature of $S_\rho$.  The rest of this subsection analyzes the Danielewski threefold, its torsor, and the rigidity of the latter; Section~\ref{mbc:ML-section} then computes the Makar-Limanov invariant and completes the proof.
	
	\subsubsection*{The Danielewski threefold and the embedded plane}
	We begin with the case of \cite{Ope26}, where $n=1$ and $\varphi=z+1$, because there the relevant geometry is the standard geometry of $\mathrm{SL}_2$.  Write elements of $\mathrm{SL}_2$ as matrices $g=\left(\begin{smallmatrix}a&b\\d&c\end{smallmatrix}\right)$ with $ac-bd=1$, and let the diagonal torus $T\cong\mathbb G_m$ act by right multiplication, so that the first column has weight one and the second weight $-1$.  The ring of invariants is generated by $x=ab$, $y=cd$ and $z=bd$, subject to the single relation $xy=(1+bd)bd=z(z+1)$; thus $\mathrm{SL}_2/T$ is the Danielewski surface $xy=z(z+1)$, which becomes $xy=z(1-z)$ after replacing $z$ by $-z$.
	
	If $B$ and $B^-$ are the Borel subgroups of upper and lower triangular matrices, the maps $g\mapsto gB$ and $g\mapsto gB^-$ record the lines spanned by the two columns of $g$, and together they identify $\mathrm{SL}_2/T$ with the complement of the diagonal in $\mathrm{SL}_2/B\times\mathrm{SL}_2/B^-=\mathbb P^1\times\mathbb P^1$ (compare \cite[Lem.2.1]{BS19}).  This is the standard Jouanolou device over $\mathbb P^1$; in particular, $\mathrm{SL}_2/T$ is motivically equivalent to $\mathbb P^1$.  Each projection to $\mathbb P^1$ is an $\mathbb A^1$-bundle, so $\mathrm{SL}_2/T$ is covered by two copies of $\mathbb A^2$: the loci $b\neq0$ and $a\neq0$, which are the complements of the disjoint lines $\{x=0,z=0\}$ and $\{x=0,z=-1\}$.  Line bundles are equally transparent: since $\mathrm{SL}_2$ is factorial with only constant units, $\Pic(\mathrm{SL}_2/T)$ is the character group of $T$, a generator is the line bundle pulled back from a tautological line bundle on one factor of $\mathbb P^1\times\mathbb P^1$, and its torsor is $\mathrm{SL}_2\to\mathrm{SL}_2/T$ itself.
	
	For general $n$ and $\varphi$, the surface $x^ny=z\varphi(x,z)$ is no longer a homogeneous space, but part of this picture survives; for simplicity, assume here that $k$ is algebraically closed.  If $\gamma$ is a root of $z\psi(z)$, then the complement of the lines $\{x=0,z=\gamma'\}$ with $\gamma'\neq\gamma$ is an $\mathbb A^1$-bundle over the $x$-line, hence a copy of $\mathbb A^2$.  These $\deg\psi+1$ copies of $\mathbb A^2$ cover the surface, and any two of them meet in the open set $x\neq0$, which is isomorphic to $\mathbb G_m\times\mathbb A^1$.  Since the pieces are $\mathbb A^1$-contractible and all their intersections are motivically equivalent to $\mathbb G_m$, a standard homotopy pushout computation shows that the surface is motivically equivalent to a wedge of $\deg\psi$ copies of $\Sigma\mathbb G_m\simeq\mathbb P^1$, independently of $n$; this is an explicit instance of the geometric models for suspensions constructed in \cite{AsokDuboulozOstvar2021Suspensions}.  What is lost is the group, and this is the first point at which our arguments become genuinely more involved than the case of \cite{Ope26} requires: the Picard group becomes free of rank $\deg\psi$, and the line bundle and its torsor that we need, which came for free from $\mathrm{SL}_2$, must now be written down by equations (Lemmas~\ref{mbc:geom:center} and~\ref{mbc:lem:bundle}).  The plane along which the second modification is centered, by contrast, must be analyzed by hand even in the case of \cite{Ope26}, because it is not visible in the geometry of $\mathrm{SL}_2$ (Lemma~\ref{mbc:geom:center}).
	
	These computations also determine the homotopy types of the modifications.  Suppose first that $r=1$, so $\rho=s_1^{a_1}$.  Both projections to the $s_1$-line are smooth with compatible origin sections and common punctured family $\mathbb G_m\times\mathbb A^3$, as checked in Remark~\ref{rem:modification-homotopy-families}.  Proposition~\ref{prop:modification-homotopy}\ref{item:homotopy-single} identifies the modification map with $\mathbb P^1\wedge \Pi\to\mathbb P^1\wedge\Spec R$, where $\Pi$ is the plane in Lemma~\ref{mbc:geom:center}.  Consequently $\Spec B_\rho$ is contractible.  Over an algebraically closed field, the preceding surface calculation identifies $\Spec S_\rho$ with a wedge of $\deg\psi$ copies of $S^{4,2}$; in the case of \cite{Ope26}, it is a single such sphere.  This is the sense in which the second modification cancels the homotopy contributed by the first.  Over a field where the roots do not split we retain the description $\mathbb P^1\wedge\Spec R$, while the contractibility conclusion is unchanged.  For $r>1$, the products over all coordinate hyperplanes supplied by \eqref{mbc:eq:LM} give contractibility of the final space by Proposition~\ref{prop:modification-homotopy}\ref{item:homotopy-several}.
	
	We now study the Danielewski threefold $R$ of \eqref{mbc:eq:R}, which is a cylinder over the Danielewski surface $x^ny=z\varphi(x,z)$.  The ring $R$ is the fiber of the first modification $S_\rho$ over each divisor $s_i=0$ (Lemma~\ref{mbc:lem:open}).  The second modification replaces it by an affine space in the fiber of $B_\rho$, but $R$ survives as the residue ring of the valuations along these divisors, and it is through these valuations that the classical invariants detect $B_\rho$.  In $R$, we use the same letters $\sigma,f,\eta$ for the residues of the elements \eqref{mbc:eq:subalgebra}, and put
	\[
	W=x^{2n}(x-u^3)-z^2,\qquad I=\langle f,\eta\rangle\subset R,\qquad \Pi=\Spec(R/I).
	\]
	Write $D_0\subset\Spec R$ for the divisor $\{x=0,\ z=0\}$.  The other irreducible components of $\{x=0\}$ lie over the roots of $\psi$; when $k$ is algebraically closed, we write $D_\gamma=\{x=0,\ z=\gamma\}$ for each root $\gamma$ of $z\psi(z)$.
	
	\begin{lemma}[The embedded plane and its divisor class]
		\label{mbc:geom:center}
		The ring $R$ is smooth, and $\Pi$ is the affine plane parametrized by
		\begin{equation}\label{mbc:geom-plane-parametrisation}
			(\sigma,u)\longmapsto\bigl(x,y,z,u\bigr)=\bigl(h,\ \sigma\varphi(h,\sigma h^n),\ \sigma h^n,\ u\bigr),\qquad h=\sigma^2+u^3.
		\end{equation}
		The plane $\Pi$ meets $D_0$ in the cusp $\sigma^2+u^3=0$ and is disjoint from the other components of $\{x=0\}$.  If $k$ is algebraically closed, then the divisors $D_\gamma$ are Cartier, and
		\begin{equation}\label{mbc:geom-centre-picard}
			\Pic(R)\cong\frac{\bigoplus_\gamma\mathbb Z[D_\gamma]}{\langle\sum_\gamma[D_\gamma]\rangle}\cong\mathbb Z^{\deg\psi},
		\end{equation}
		in which the class $[D_0]$ is primitive.  Moreover, $W\in I$, $\eta=\theta W$ in $R$, and
		\[
		\operatorname{div}(W)=\Pi+2nD_0;
		\]
		consequently, the invertible ideal $I$ has class $[I]=-[\Pi]=2n[D_0]$.
	\end{lemma}
	
	\begin{proof}
		\noindent{\em Step 1: smoothness.}  The ring $R$ is the coordinate ring of the cylinder over the surface $\Delta=0$, so it suffices to check that the surface is smooth.  At a point with $x\neq0$, the partial derivative of $\Delta$ with respect to $y$ is $x^n\neq0$.  At a point with $x=0$, the equation forces $z\psi(z)=0$, and the partial derivative of $\Delta$ with respect to $z$ is minus the derivative of $z\psi(z)$, which is nonzero at its roots by \eqref{mbc:eq:psi-condition}.
		
		\smallskip
		\noindent{\em Step 2: the plane $\Pi$.}  In the coordinates $x,\sigma,\eta,u$ of \eqref{mbc:eq:inverse}, the identity \eqref{mbc:eq:Delta-identity} shows that $\Delta\equiv\theta x^{2n}f$ modulo $\eta$, so
		\[
		R/I=k[x,\sigma,u]/\langle x-\sigma^2-u^3\rangle\cong k[\sigma,u].
		\]
		Thus $\Pi$ is an affine plane, and reading off $x$, $z$ and $y$ from \eqref{mbc:eq:inverse} with $\eta=0$ gives the parametrization \eqref{mbc:geom-plane-parametrisation}.  On $\Pi$, the condition $x=0$ forces $h=0$ and hence $z=\sigma h^n=0$; so $\Pi$ is disjoint from the components of $\{x=0\}$ other than $D_0$, and meets $D_0$ along the cusp $h=\sigma^2+u^3=0$.
		
		\smallskip
		\noindent{\em Step 3: the function $W$.}  Using $z=x^n\sigma+\alpha\eta$ from \eqref{mbc:eq:inverse}, we have
		\[
		x^{2n}f-2\alpha \sigma x^n\eta-\alpha^2\eta^2=x^{2n}(x-u^3)-(x^n\sigma+\alpha\eta)^2=W,
		\]
		so \eqref{mbc:eq:Delta-identity} becomes $\eta=\theta W$ in $R$.  The same computation gives $W=x^{2n}f-\alpha\eta(z+x^n\sigma)$, so $W\in I$.  Conversely, after inverting $x$, the last identity expresses $f$ in terms of $W$ and $\eta=\theta W$, so $IR[x^{-1}]=\langle W\rangle$.
		
		\smallskip
		\noindent{\em Step 4: the Picard group.}  Assume that $k$ is algebraically closed.  Inverting $x$ gives the factorial ring $R[x^{-1}]=k[x,x^{-1},z,u]$, whose units are $k^*x^{\mathbb Z}$.  Every divisor class of $R$ is therefore represented by a divisor supported on $x=0$, whose irreducible components are the $D_\gamma$.  Each $D_\gamma$ is Cartier: since $z\varphi(x,z)\equiv z\psi(z)$ modulo $x$, the equation of $R$ shows that $z\psi(z)$ lies in the ideal generated by $x$; so on the open set where $z\psi(z)/(z-\gamma)$ is invertible, $z-\gamma$ lies in that ideal, and the ideal of $D_\gamma$ is generated by $x$.  This open set and $\{z\neq\gamma\}$ cover $\Spec R$, because $\gamma$ is a simple root of $z\psi(z)$.  The divisor of $x$ is $\sum_\gamma D_\gamma$, each with multiplicity one, and a principal divisor supported on $x=0$ is the divisor of a unit $cx^j$ of $R[x^{-1}]$.  Thus the only relation among the classes $[D_\gamma]$ is $\sum_\gamma[D_\gamma]=0$, and omitting any one nonzero root gives a basis containing $[D_0]$.  Since $R$ is smooth, $\Pic(R)$ is its divisor class group, which proves \eqref{mbc:geom-centre-picard}.
		
		\smallskip
		\noindent{\em Step 5: the divisor of $W$.}  Away from $x=0$, the divisor of $W$ is $\Pi$, since $W$ generates $I$ there (Step 3) and $R/I$ is reduced (Step 2).  Along the other components of $\{x=0\}$, the function $z$ is a root of $\psi$, hence nonzero because $\psi(0)\neq0$, and $W=-z^2\neq0$.  On the open set $\{\varphi\neq0\}$, which contains the generic point of $D_0$, the function $q=y/\varphi$ is regular and equals $z/x^n$; there $R[\varphi^{-1}]$ is a localization of $k[x,q,u]$, with $z=x^nq$ and $y=q\varphi(x,x^nq)$, and
		\[
		W=x^{2n}(x-q^2-u^3).
		\]
		In this chart $D_0$ is defined by $x=0$, and $x-q^2-u^3$ restricts to the nonzero function $-q^2-u^3$ on it, so $W$ vanishes to order $2n$ along $D_0$.  Thus $\operatorname{div}(W)=\Pi+2nD_0$.  Since $I$ is the ideal of the smooth divisor $\Pi$, its class is $[I]=-[\Pi]$, and the principal divisor $\operatorname{div}(W)$ gives $-[\Pi]=2n[D_0]$.
	\end{proof}
	
	The class of $I$ is $2n$ times the primitive class $[D_0]$, so $I$ is not principal.  This matters because of how the Derksen invariant will be computed.  The proof of Proposition~\ref{mbc:prop:invariants} replaces $B_\rho$ by an associated graded algebra, which is the modification $G=R[s_1,\ldots,s_r,I/\rho^e]$ of $R[s_1,\ldots,s_r]$ with center $I$ (see \eqref{mbc:eq:G}), and controls the additive group actions on it by the degree argument of Lemma~\ref{mbc:lem:extraction}.  That argument applies only to a modification with principal center, that is, to an algebra $\mathcal C[s_1,\ldots,s_r,V]/\langle\rho^eV-v\rangle$ with $v\in\mathcal C$ (see Lemma~\ref{lem:principal-center}).  If the plane $\Pi$ were cut out by one function $v\in R$, then $G$ would have this form with $\mathcal C=R$; since $I$ is not principal, no such presentation is available on $\Spec R$.
	
	The standard remedy is to pass to a space on which the relevant line bundle becomes trivial.  Since $[I]$ is a multiple of $[D_0]$, the ideal $I$ becomes principal after pulling back to the $\mathbb G_m$-torsor of the line bundle $\mathcal L=\OO(D_0)$, i.e., the complement of the zero section in its total space.  This is a $\mathbb G_m$-torsor over $\Spec R$, so nothing is lost by passing to it: $R$ is recovered as the subring of invariants, and the pullback is faithfully flat.  In the case of \cite{Ope26}, it is the torsor $\mathrm{SL}_2\to\mathrm{SL}_2/T$ described at the beginning of this subsection, times $\mathbb A^1$: the defining relation of $\widetilde R$ in the following lemma becomes $ac-bd=1$, and its fiber weights are those of $T$ acting on the columns of $\left(\begin{smallmatrix}a&b\\d&c\end{smallmatrix}\right)$.  In general, there is no group in sight, and the lemma writes the torsor down by equations.
	
	\begin{lemma}[A torsor principalizing the center]
		\label{mbc:lem:bundle}
		Put
		\[
		\widetilde R=\frac{k[a,d,b,c,u]}{\langle a^nc-\varphi(ab,b^nd)\rangle},\qquad v=a^{2n}(ab-u^3)-d^2,
		\]
		graded by the {\em fiber weights} $(1,n,-1,-n,0)$ on $(a,d,b,c,u)$, and map $R\to\widetilde R$ by $x=ab$, $y=cd$, $z=b^nd$.  Then $\Spec\widetilde R\to\Spec R$ is the complement of the zero section in the total space of $\mathcal L=\OO(D_0)$; in particular, $R\to\widetilde R$ is faithfully flat, $R$ is the subring of elements of weight zero, and $\widetilde R$ is a smooth domain.  Moreover, $v$ has weight $2n$, and $I\widetilde R=\langle v\rangle$.
	\end{lemma}
	
	\begin{proof}
		We first check that the map is well defined, then show that $\Spec\widetilde R\to\Spec R$ is a $\mathbb G_m$-torsor by trivializing it over an open cover, then identify the line bundle, and finally compare the two ideals at height-one primes.
		
		\smallskip
		\noindent{\em Step 1: $\widetilde R$ is a domain, and the map is well defined.}  The defining polynomial of $\widetilde R$ is linear in $c$ and primitive, since $\varphi(ab,b^nd)$ is not divisible by $a$ (its value at $a=0$ is $\psi(b^nd)\neq0$), so $\widetilde R$ is a domain.  The relation shows $x^ny=z\varphi$, so the map from $R$ is well defined.
		
		\smallskip
		\noindent{\em Step 2: local triviality.}  The open subsets $\{x\neq0\}$, $\{\varphi\neq0\}$ and $\{z\neq0\}$ cover $\Spec R$, since $\varphi(0,0)\neq0$.  Over them we have, respectively,
		\[
		\begin{aligned}
			\widetilde R[x^{-1}]&=R[x^{-1}][a^{\pm1}],&&b=\frac xa,\quad d=\frac{a^nz}{x^n},\quad c=\frac{\varphi}{a^n};\\
			\widetilde R[\varphi^{-1}]&=R[\varphi^{-1}][a^{\pm1}],&&b=\frac xa,\quad d=\frac{a^ny}{\varphi},\quad c=\frac{\varphi}{a^n};\\
			\widetilde R[z^{-1}]&=R[z^{-1}][b^{\pm1}],&&a=\frac xb,\quad d=\frac z{b^n},\quad c=\frac{yb^n}z,
		\end{aligned}
		\]
		where in each case the indicated variable is invertible because of the relation (for instance, $a^nc=\varphi$), and one checks directly that the displayed formulas are inverse to the given map.  Thus $\Spec\widetilde R\to\Spec R$ is a Zariski locally trivial $\mathbb G_m$-torsor, with $\mathbb G_m$ acting through the fiber weights; it is therefore the complement of the zero section of a line bundle, faithfully flat and smooth, and $R$ is its subring of invariants.
		
		\smallskip
		\noindent{\em Step 3: identifying the line bundle.}  To see which line bundle this is, we find the divisor of a weight-one function.  The weight-one element $a$ is a fiberwise linear function that is invertible over $\{x\neq0\}$ and $\{\varphi\neq0\}$ and equals $x/b$ over $\{z\neq0\}$; it therefore vanishes exactly along the components of $\{x=0\}$ other than $D_0$, with multiplicity one, because $x$ vanishes to order one along each of them.  Since $\operatorname{div}(x)$ is the sum of all these components, weight-one functions are sections of $\OO(\operatorname{div}(x)-D_0)\cong\OO(-D_0)$, and the line bundle is $\OO(D_0)$.
		
		\smallskip
		\noindent{\em Step 4: the ideal $I\widetilde R$ is principal.}  The weight of $v$ is $2n$ by inspection.  Both $I\widetilde R$ and $v\widetilde R$ are invertible ideals of the normal domain $\widetilde R$, so to prove they are equal it suffices to compare them at height-one primes.  Over $\{x\neq0\}$, the first chart gives $v=(a/x)^{2n}W$, a unit multiple of $W$, and $IR[x^{-1}]=\langle W\rangle$ by Lemma~\ref{mbc:geom:center}.  The remaining height-one primes contain $ab$.  The prime $\langle b\rangle$ lies over the generic point of $D_0$, which is not in $\Pi$, and $v\equiv-a^{2n}u^3-d^2\neq0$ in $\widetilde R/\langle b\rangle=k[a,d,c,u]/\langle a^nc-\psi(0)\rangle$.  The minimal primes over $\langle a\rangle$ lie over the generic points of the components of $\{x=0\}$ other than $D_0$, which are not in $\Pi$, and there $v\equiv-d^2$ with $d\neq0$, since $b^nd=z$ is a root of $\psi$ and $\psi(0)\neq0$.  At all these primes both ideals are the unit ideal, which proves $I\widetilde R=\langle v\rangle$.
	\end{proof}
	
	\subsubsection*{Rigidity of the torsor}
	We conclude the analysis of the torsor with the rigidity statement on which the computation of the Makar-Limanov invariant ultimately rests.  In Section~\ref{mbc:ML-section}, a derivation of $B_\rho$ with an invariant outside $S_\rho$ will be shown to produce an LND $E$ of $\widetilde R$ that is homogeneous for the fiber weights, with nonpositive shift, and satisfies $E^2(v)=0$.  The lemma below shows that no such $E$ exists.  For $n=1$ and $\varphi=z+1$, this is the rigidity calculation of \cite[Prop.6.3]{Ope26}; its second part will be needed for the families with many parameters in Section~\ref{mbc:moduli:section}.
	
	The reason for rigidity is the cusp.  Above $D_0$, the coordinate $b$ vanishes and $v=-a^{2n}\bigl((d/a^n)^2+u^3\bigr)$, so $v$ restricts to the equation of the cusp in which the plane $\Pi$ meets $D_0$ (Lemma~\ref{mbc:geom:center}).  To make this cusp visible to leading forms, we use one more degree function on $\widetilde R$, chosen for this calculation alone.  Give the generators the {\em auxiliary degrees}
	\[
	\begin{array}{c|rrrrr}
		&a&d&b&c&u\\\hline
		\text{fiber weight}&1&n&-1&-n&0\\
		\text{auxiliary degree}&0&3n&-3&0&2n
	\end{array}
	\]
	and define the auxiliary degree of an element of $\widetilde R$ to be the largest auxiliary degree of a monomial in its normal form with respect to division by $a^nc-\varphi(ab,b^nd)$ (lexicographic order with $c$ first).  Since $b^nd$ has degree zero and $ab$ has negative degree, the leading form of $\varphi(ab,b^nd)$ is $\psi(b^nd)$.  Since $d^2$ and $a^{2n}u^3$ both have degree $6n$, while $a^{2n+1}b$ has degree $-3$, the leading form of $-v$ is the cuspidal expression
	\[
	N=d^2+a^{2n}u^3.
	\]
	
	What makes the cusp rigid is the polynomial $abc$ theorem, due to Mason and Stothers \cite{Mas84,Sto81}; its use in excluding locally nilpotent derivations has precedents in \cite[Sec.2]{FM10}.  Because the proof is so short, and to keep the discussion self-contained, we include the Wronskian argument.
	
	\begin{lemma}[Polynomial $abc$ inequality]\label{mbc:lem:abc}
		Suppose $K$ is a field of characteristic zero.  If $P,Q,T\in K[t]$ are nonzero, pairwise relatively prime, not all constant, and $P+Q=T$, then their largest degree is at most the number of distinct roots of $PQT$ in an algebraic closure of $K$, minus one.
	\end{lemma}
	
	\begin{proof}
		The Wronskian $\mathcal W=P'Q-PQ'$ is nonzero: otherwise coprimality would make $P$ divide $P'$, and then all three polynomials would be constant.  A root of multiplicity $m$ of any of the three polynomials is a root of multiplicity at least $m-1$ of $\mathcal W$, using whichever of the equal Wronskians furnished by $P+Q=T$ involves that polynomial.  Thus $\deg\mathcal W\geq\deg P+\deg Q+\deg T-\mathcal R$, where $\mathcal R$ is the number of distinct roots.  Forming the Wronskian from the two polynomials other than one of largest degree $\mathcal M$ gives $\deg\mathcal W\leq\deg P+\deg Q+\deg T-\mathcal M-1$, and combining the bounds proves the assertion.
	\end{proof}
	
	The polynomial $abc$ inequality implies that the equation of a cusp cannot be moved, even along a line, by a polynomial curve.  This is the form in which it enters.
	
	\begin{lemma}[Rigidity of the cusp]
		\label{mbc:lem:cusp}
		Suppose $K$ is a field of characteristic zero, $n\geq1$, and $a(t),d(t),u(t)\in K[t]$ are nonzero polynomials such that $d(t)^2+a(t)^{2n}u(t)^3$ is nonzero of degree at most one.  Then either $a(t)$, $d(t)$ and $u(t)$ are constant, or $n=1$, $u(t)=u$ is constant, $a(t)$ and $d(t)$ have the same positive degree, and $-u^3$ is a square in $K$.
	\end{lemma}
	
	\begin{proof}
		The two summands are relatively prime, since a common root would be a root of multiplicity at least two of the nonzero sum, whose degree is at most one.  If both summands are constant, so are $a(t)$, $d(t)$ and $u(t)$.  Otherwise, both have the same positive degree, for otherwise the sum would have degree at least two.  Writing $m_a,m_d,m_u$ for the degrees of $a(t),d(t),u(t)$, the polynomial $abc$ inequality (Lemma~\ref{mbc:lem:abc}) gives
		\[
		2m_d=2nm_a+3m_u\leq m_d+m_a+m_u,\qquad\text{hence}\qquad(n-1)m_a+\tfrac12m_u\leq0.
		\]
		If $n\geq2$, this forces $m_a=m_u=m_d=0$, a contradiction.  If $n=1$, it forces $m_u=0$ and $m_d=m_a>0$, and since the sum has degree less than $2m_d$, the leading coefficients satisfy $\mathrm{lc}(d)^2=-\mathrm{lc}(a)^2u^3$, so $-u^3$ is a square in $K$.
	\end{proof}
	
	\begin{lemma}[Rigidity of the torsor]
		\label{mbc:lem:rigidity}
		Assume \eqref{mbc:eq:psi-condition} and $n\geq1$.
		\begin{enumerate}[noitemsep,topsep=1pt,label=(\roman*)]
			\item\label{item:rigidity-main} There is no nonzero LND $E$ of $\widetilde R$, homogeneous for the fiber weights with shift $\varepsilon\leq0$, satisfying $E^2(v)=0$.
			\item\label{item:rigidity-kernel} If $E$ is a nonzero LND of $\widetilde R$ with $E(v)=0$, then the leading LND of $E$ for the auxiliary degree has kernel $k[a,d,u]$.
		\end{enumerate}
	\end{lemma}
	
	\begin{proof}
		The argument passes to leading forms, where $v$ becomes the cuspidal expression $N$; the polynomial $abc$ inequality then shows that the leading derivation must kill $a$, $d$ and $u$, and a short computation of its kernel finishes the proof.
		
		\smallskip
		\noindent{\em Step 1: leading forms.}  Division by $a^nc-\varphi(ab,b^nd)$ gives unique normal forms, with basis the monomials not divisible by $a^nc$.  The replacement $a^nc\mapsto\varphi(ab,b^nd)$ does not increase auxiliary degree, and in highest degree it is the replacement $a^nc\mapsto\psi(b^nd)$.  Consequently, the same monomials form a basis of
		\[
		\widetilde R_0=k[a,d,b,c,u]/\langle a^nc-\psi(b^nd)\rangle,
		\]
		and $\widetilde R_0$ is the associated graded algebra.  It is a domain, because its defining polynomial is linear in $c$ and $a^n$ and $\psi(b^nd)$ are relatively prime; hence the auxiliary degree is additive, and normal forms provide exact representatives.  The relation has fiber weight zero, so the filtration is compatible with the fiber grading.  By Lemma~\ref{mbc:lem:leading}, a nonzero LND $E$ of $\widetilde R$ has a nonzero leading LND $E_0$ on $\widetilde R_0$, with the same fiber-weight shift if $E$ is fiber-homogeneous.  Comparing highest parts, $E^2(v)=0$ implies $E_0^2(N)=0$, and $E(v)=0$ implies $E_0(N)=0$.
		
		\smallskip
		\noindent{\em Step 2: $E_0$ kills $a$, $d$ and $u$.}  In either case, $E_0^2(N)=0$, so $\exp(tE_0)$ moves $N$ only linearly in $t$.  The fraction field of $\widetilde R_0$ is $k(a,d,b,u)$, since $c=\psi(b^nd)/a^n$.  Exponentiating $E_0$ over this field gives polynomials $a(t),d(t),u(t)$, all nonzero because $\exp(tE_0)$ is injective, with
		\begin{equation}\label{mbc:eq:orbit}
			d(t)^2+a(t)^{2n}u(t)^3=N+tE_0(N).
		\end{equation}
		The right side is nonzero, since $N\neq0$, and has degree at most one.  By Lemma~\ref{mbc:lem:cusp}, either $a(t),d(t),u(t)$ are constant, or $n=1$ and $-u^3$ is a square in $k(a,d,b,u)$, which is absurd because $u^3$ has odd order along $u=0$.  Thus $a(t),d(t),u(t)$ are constant, i.e., $E_0$ kills $a$, $d$ and $u$.
		
		\smallskip
		\noindent{\em Step 3: the kernel of $E_0$.}  The kernel of $E_0$ is the intersection of $\widetilde R_0$ with the kernel of the extension of $E_0$ to $\widetilde R_0\otimes_k\bar k$, so we may assume that $k$ is algebraically closed.  Over the field $K_0=k(a,d,u)$ of invariants, $\widetilde R_0$ becomes the polynomial ring $K_0[b]$, and $E_0$ remains nonzero there, since killing $b$ would force it to kill $c$ by the relation.  By Lemma~\ref{lem:one-variable-LND}, $E_0$ is a nonzero multiple of $\partial/\partial b$ over $K_0$, so $E_0(b)\in K_0^*$ and the kernel of $E_0$ is $\widetilde R_0\cap K_0$.  It remains to show that
		\[
		\widetilde R_0\cap K_0=k[a,d,u].
		\]
		Since $\widetilde R_0[a^{-1}]=k[a^{\pm1},d,b,u]$, an element of the intersection has the form $a^{-m}g(a,d,u)$; suppose $m>0$ is minimal.  Then $g(0,d,u)=0$ in $\widetilde R_0/\langle a\rangle=k[d,b,c,u]/\langle\psi(b^nd)\rangle$.  If $\beta\neq0$ is a root of $\psi$, the substitution $d\mapsto\beta b^{-n}$ defines a homomorphism from this quotient to $k[b^{\pm1},c,u]$ that is injective on $k[d,u]$; hence $g(0,d,u)=0$ already, contradicting minimality.  This proves \ref{item:rigidity-kernel}.
		
		\smallskip
		\noindent{\em Step 4: conclusion for \ref{item:rigidity-main}.}  By Step 3, $E_0(b)$ is a nonzero element of $k[a,d,u]$.  It has fiber weight $\varepsilon-1<0$, whereas $a$, $d$ and $u$ have nonnegative fiber weights, so $E_0(b)=0$, a contradiction.  This proves \ref{item:rigidity-main}.
	\end{proof}
	
	The geometric content of Lemma~\ref{mbc:lem:rigidity} is the following statement about the plane itself; part~\ref{item:rigidity-main} of the lemma is the technical strengthening needed in Section~\ref{mbc:ML-section}, where a derivation is not known in advance to preserve the plane.
	
	\begin{corollary}[Rigidity of the plane]
		\label{mbc:cor:plane-rigid}
		If $K\supset k$ is a field, then no nonzero $K$-linear LND of $R_K=R\otimes_kK$ preserves the ideal $I_K=I\otimes_kK$ of the plane $\Pi_K$; equivalently, no nontrivial additive group action on $\Spec R_K$ preserves $\Pi_K$.
	\end{corollary}
	
	\begin{proof}
		Since the constructions and lemmas of this subsection hold over any field of characteristic zero, we may work over $K$ and drop it from the notation.  Suppose $\delta$ is a nonzero LND of $R$ with $\delta(I)\subset I$.  By Lemma~\ref{lem:lift-line-bundle}, $\delta$ lifts to an LND $E$ of $\widetilde R$; it has fiber-weight shift zero, because the lifted action is linear on fibers, and it is nonzero, because $R\to\widetilde R$ is injective.  Since $E$ restricts to $\delta$ on $R$, it preserves $I\widetilde R=\langle v\rangle$ (Lemma~\ref{mbc:lem:bundle}), so $E(v)\in v\widetilde R$, and Lemma~\ref{mbc:lem:lnd} gives $E(v)=0$.  This contradicts Lemma~\ref{mbc:lem:rigidity}\ref{item:rigidity-main}.
	\end{proof}
	
	\subsection{Computing the Makar-Limanov invariant}
	\label{mbc:ML-section}
	We now compute the Makar-Limanov invariant of $B_\rho$, following the strategy outlined after Theorem~\ref{mbc:thm:main}, and complete the proof of that theorem.
	
	\subsubsection*{Valuations along the parameter divisors}
	We first characterize $S_\rho$ inside $B_\rho$ by the valuations along the parameter divisors $s_i=0$ (see \eqref{mbc:eq:intersection}), and compute the associated graded algebras, which turn out to be modifications of $R[s_1,\ldots,s_r]$ centered on the plane $\Pi$; this is where the geometry of Section~\ref{mbc:section} enters.  In the weights below, $u=\Delta/\rho^{e+\ell}$ has degree zero because the first modification has already made it regular and nonzero along these divisors, while $F$ and $J$ have degree $ea_i$ because the second modification divides by $\rho^e$.
	
	\begin{lemma}\label{mbc:lem:filtrations}
		For each $i$, let $\deg_i=-\ord_{s_i}$ be the degree function on the common fraction field of $S_\rho$ and $B_\rho$ given by the discrete valuation ring $(S_\rho)_{\langle s_i\rangle}$.  On $B_\rho$ it is computed by the presentation weights
		\[
		\deg_i(s_i)=-1,\quad\deg_i(s_j)=0\ (j\neq i),\quad\deg_i(\sigma)=\deg_i(u)=0,\quad\deg_i(F)=\deg_i(J)=ea_i,
		\]
		in the sense that $B_\rho$ has exact representatives with respect to the generators $s_1,\ldots,s_r,\sigma,u,F,J$.  The associated graded algebra is
		\begin{equation}\label{mbc:eq:G}
			G=R[s_1,\ldots,s_r,I/\rho^e]\subset R[s_1^{\pm1},\ldots,s_r^{\pm1}],
		\end{equation}
		with the $i$th grading, and it is smooth.  Moreover,
		\begin{equation}\label{mbc:eq:intersection}
			S_\rho=\{b\in B_\rho:\deg_i(b)\leq0\text{ for every }i\}.
		\end{equation}
	\end{lemma}
	
	\begin{proof}
		The noetherian local domain $(S_\rho)_{\langle s_i\rangle}$ has maximal ideal generated by $s_i$, hence is a discrete valuation ring, and for $b\in S_\rho$, clearing a denominator outside $\langle s_i\rangle$ and using primality repeatedly shows that $\ord_{s_i}(b)\geq m$ if and only if $s_i^m$ divides $b$ in $S_\rho$.  The residues of $\sigma,u,f,\eta$ in $R[s_j:j\neq i]$ are nonzero: $\sigma$ and $u$ restrict to the coordinates of the plane, $f$ restricts to $-\alpha(0)^2y^2-u^3$ on $D_0$, and $\eta=\theta W$ is a product of two nonzero elements of the domain $R$ (the polynomial $\theta$ is nonzero because $\psi$ is nonconstant, and $x,z$ are algebraically independent in $R$).  This proves the listed weights.
		
		Let $H_{\rm top}=H_\rho+\rho^\ell u$, which is homogeneous of degree $ea_i$ for these weights, and consider the homomorphism
		\[
		k[s_1,\ldots,s_r,\sigma,u,F,J]\longrightarrow R[s_1^{\pm1},\ldots,s_r^{\pm1}],\qquad(s_j,\sigma,u,F,J)\longmapsto(s_j,\sigma,u,f/\rho^e,\eta/\rho^e).
		\]
		Its image contains $R$, by the formulas in the proof of Lemma~\ref{mbc:lem:open}, and so it is $G$.  Its kernel contains $H_{\rm top}$ by \eqref{mbc:eq:Delta-identity}; after inverting $\rho$, the same coordinate change as before shows that the kernel is $\langle H_{\rm top}\rangle$, and since $H_{\rm top}$ is irreducible after inverting $\rho$ and not divisible by any $s_j$ (it reduces to $L$), the kernel is $\langle H_{\rm top}\rangle$ before localizing as well.  The residue field of $(S_\rho)_{\langle s_i\rangle}$ contains $\Frac(R[s_j:j\neq i])$, in which the other parameters are invertible, so the ring above computes the initial forms for the $i$th valuation.
		
		If a representative $Q$ of a nonzero element of $B_\rho$ has maximum weight larger than the degree of that element, then its highest part is $H_{\rm top}Q'$ with $Q'$ homogeneous; replacing $Q$ by $Q-H_\rho Q'$ replaces that part by $\rho^\ell uQ'$, of weight $(e+\ell)a_i$ less.  The maximum weight strictly decreases and is bounded below by the degree, so the process terminates in an exact representative; this proves \eqref{mbc:eq:G}.  The ring $G$ is smooth: off $\rho=0$ it is the Laurent extension of the smooth ring $R$, and along $\rho=0$ the partial derivatives of $H_{\rm top}$ with respect to $F$ and $J$ generate the unit ideal, exactly as in the proof of Lemma~\ref{mbc:lem:open}.
		
		Finally, write an element of $B_\rho\subset S_\rho[\rho^{-1}]$ as $b/\rho^N$ with $b\in S_\rho$.  All its orders are nonnegative exactly when every $s_i^{Na_i}$ divides $b$; since the $s_i$ are pairwise nonassociated primes, this means $\rho^N$ divides $b$, which proves \eqref{mbc:eq:intersection}.
	\end{proof}
	
	As explained after Lemma~\ref{mbc:geom:center}, $G$ is the affine modification of $R[s_1,\ldots,s_r]$ along $\rho^e$ with center $I$ (Section~\ref{subsec:affine-modifications}), and since $I$ is not principal we pass to the torsor of Lemma~\ref{mbc:lem:bundle}, where $I$ becomes the principal ideal $\langle v\rangle$.  Since $\widetilde R$ is flat over $R$, we have $G\otimes_R\widetilde R=\widetilde R[s_1,\ldots,s_r,v/\rho^e]$ inside $\widetilde R[s_1^{\pm1},\ldots,s_r^{\pm1}]$, and Lemma~\ref{lem:principal-center}, applied with $\mathcal C=\widetilde R$, gives
	\begin{equation}\label{mbc:eq:lifted}
		G\otimes_R\widetilde R=\frac{\widetilde R[s_1,\ldots,s_r,V]}{\langle\rho^eV-v\rangle},
	\end{equation}
	and this algebra is a domain.
	
	The pullback $G\otimes_R\widetilde R$ carries two kinds of gradings, which play different roles below.  The {\em fiber grading} comes from the action of $\mathbb G_m$ on the torsor: it extends the fiber weights of $\widetilde R$ by weight zero on the $s_i$ and weight $2n$ on $V$, the latter forced by $V=v/\rho^e$ and reflecting the class $[I]=2n[D_0]$.  The {\em $i$th valuation grading} extends the grading of Lemma~\ref{mbc:lem:filtrations}: it is zero on $\widetilde R$ and on the parameters $s_j$ with $j\neq i$, $-1$ on $s_i$, and $ea_i$ on $V$, recording that $V$, like $F$ and $J$, has a pole of order $ea_i$ along $s_i=0$.
	
	\subsubsection*{Two tools}
	We now have the algebras on which the argument takes place, namely $G$ and its pullback $G\otimes_R\widetilde R$ to the torsor.  To move a hypothetical derivation onto them, we use two general tools from Section~\ref{subsec:principal-centers}: the extraction lemma (Lemma~\ref{mbc:lem:extraction}) turns a homogeneous LND of a hypersurface of the shape \eqref{mbc:eq:lifted} into an LND of its coefficient ring, keeping track of what it does to $v$, and the lifting of additive actions to line bundles (Lemma~\ref{lem:lift-line-bundle}), in the form of the following lemma, moves a homogeneous LND of $G$ to $G\otimes_R\widetilde R$ without changing its degrees.  Together with the rigidity of the torsor (Lemma~\ref{mbc:lem:rigidity}), they rule out the hypothetical derivation.
	
	\begin{lemma}[Lifting to the torsor]\label{mbc:lem:lift}
		A nonzero LND $\partial$ of $G$, homogeneous of degree $j$ for its $i$th grading, lifts to a nonzero LND of $G\otimes_R\widetilde R$, homogeneous of degree $j$ for the $i$th grading and of fiber-weight shift zero.
	\end{lemma}
	
	\begin{proof}
		We apply Lemma~\ref{lem:lift-line-bundle} to the pullback of $\mathcal L=\OO(D_0)$ to $\Spec G$, which is smooth by Lemma~\ref{mbc:lem:filtrations}; by base change, the torsor of this pullback is $\Spec(G\otimes_R\widetilde R)$.  The $i$th grading is the action of $\mathbb G_m$ fixing $R$ and scaling $s_i$ by $\lambda^{-1}$; it lifts by fixing $\widetilde R$ and the other parameters and sending $s_i\mapsto\lambda^{-1}s_i$ and $V\mapsto\lambda^{ea_i}V$.  If $\partial$ has degree $j$, conjugation by this action multiplies $\partial$ by $\lambda^j$, and uniqueness of the normalized lift gives the same conjugation formula upstairs.  Thus the lifted LND has degree $j$, preserves fiber weights, and is nonzero because $G\to G\otimes_R\widetilde R$ is injective.
	\end{proof}
	
	\subsubsection*{Kernel containment}
	We now assemble the pieces.  The first proposition is the kernel containment at the heart of Theorem~\ref{mbc:thm:main}; it shows that $S_\rho$ is an intrinsic subalgebra of $B_\rho$.  The remaining two propositions extract further invariants from $S_\rho$: the parameter divisors, and hence the Makar-Limanov invariant, and then the cylinder over the Danielewski surface together with the plane $\Pi$, which is what distinguishes the members of our families.
	
	\begin{proposition}\label{mbc:prop:invariants}
		If $D$ is a nonzero LND of $B_\rho$, then $\ker D\subset S_\rho$.  Moreover, the kernels of nonzero LNDs generate $S_\rho$, so $\DK(B_\rho)=S_\rho$, and every automorphism of $B_\rho$ preserves $S_\rho$.
	\end{proposition}
	
	\begin{proof}
		\noindent{\em Step 1: reduction to the valuations.}  By \eqref{mbc:eq:intersection}, it suffices to show that every element $g$ of $\ker D$ has nonpositive $i$th degree for every $i$.  Suppose, to the contrary, that $\deg_i(g)>0$ for some $i$.  By Lemma~\ref{mbc:lem:leading}, the leading LND of $D$ for the $i$th degree is a nonzero homogeneous LND of $G$ that kills the initial form of $g$, an element of positive degree.
		
		\smallskip
		\noindent{\em Step 2: lifting to the torsor.}  By Lemma~\ref{mbc:lem:lift}, this leading LND lifts to a nonzero LND of $G\otimes_R\widetilde R$ of the same degree and fiber-weight shift zero, which still kills the initial form of $g$.  Among the generators of $G\otimes_R\widetilde R$, only $V$ has positive $i$th degree, so every homogeneous element of positive degree is divisible by $V$.  The kernel of the lifted derivation thus contains a nonzero multiple of $V$, and since this kernel is factorially closed (Lemma~\ref{mbc:lem:lnd}), it contains $V$.
		
		\smallskip
		\noindent{\em Step 3: extraction and rigidity.}  We now refine to the $\mathbb Z^r$-grading of Lemma~\ref{mbc:lem:extraction}, with $\deg(s_j)=\epsilon_j$, $\deg(V)=-e\mathbf a$ and $\deg(\widetilde R)=0$.  The multigraded part of Lemma~\ref{mbc:lem:leading} provides a nonzero homogeneous component of the lifted derivation that still kills $V$ and preserves fiber weights.  Lemma~\ref{mbc:lem:extraction}, applied with $\mathcal C=\widetilde R$, turns it into a nonzero LND $E$ of $\widetilde R$, homogeneous for the fiber weights with nonpositive shift, such that $E^2(v)=0$.  This contradicts Lemma~\ref{mbc:lem:rigidity}\ref{item:rigidity-main}, and so $\ker D\subset S_\rho$.
		
		\smallskip
		\noindent{\em Step 4: the kernels generate $S_\rho$.}  It suffices to show that each of the generators $s_1,\ldots,s_r,x,y,z,u$ of $S_\rho$ lies in the kernel of some nonzero LND of $B_\rho$.  On $B_\rho[\rho^{-1}]=k[s_1^{\pm1},\ldots,s_r^{\pm1}][x,y,z]$, the three coordinate translations kill $\rho$; multiplying them by a power of $\rho$ gives nonzero LNDs of $B_\rho$ (see Lemma~\ref{lem:clearing-denominators}) whose kernels contain $s_1,\ldots,s_r$ and two of $x,y,z$.  For $u$, let $E$ be the derivation of $S_\rho$ fixing $k[s_1,\ldots,s_r]$, $x$ and $u$, with $E(z)=x^n$ and $E(y)=\varphi+z\partial_z\varphi$.  It kills $\Delta-\rho^{e+\ell}u$, so it is well defined, and it is locally nilpotent because it is triangular in $z,y$ over $k[s_1,\ldots,s_r,x,u]$.  Since $E$ kills $\rho$ and $B_\rho=S_\rho[\langle\rho^e,f,\eta\rangle/\rho^e]$, the derivation $\delta=\rho^eE$ extends to a nonzero LND of $B_\rho$ that kills $u$ (see Lemma~\ref{lem:modification-properties}\ref{item:modification-lift}).
		
		\smallskip
		\noindent{\em Step 5: conclusion.}  By Steps 3 and 4, the kernels of nonzero LNDs lie in $S_\rho$ and together generate it, so $\DK(B_\rho)=S_\rho$.  Conjugation by an automorphism permutes the nonzero LNDs, and hence preserves $\DK(B_\rho)=S_\rho$.
	\end{proof}
	
	Since $S_\rho$ is intrinsic, so are the places where $B_\rho$ is strictly larger than $S_\rho$; these are the parameter divisors, and they determine the Makar-Limanov invariant.
	
	\begin{proposition}\label{mbc:prop:ML}
		The height-one primes $\q$ of $S_\rho$ for which $(S_\rho)_\q\to B_\rho\otimes_{S_\rho}(S_\rho)_\q$ is not an isomorphism are exactly the ideals $\langle s_i\rangle$.  Every automorphism of $B_\rho$ permutes these ideals, every LND of $B_\rho$ kills every $s_i$, and $\ML(B_\rho)=k[s_1,\ldots,s_r]$.
	\end{proposition}
	
	\begin{proof}
		\noindent{\em Step 1: the parameter divisors.}  At a height-one prime other than the $\langle s_i\rangle$, the element $\rho$ is a unit, and the two rings agree because $B_\rho[\rho^{-1}]=S_\rho[\rho^{-1}]$.  At $\langle s_i\rangle$, the element $f$ is a unit, since its residue is nonzero (see the proof of Lemma~\ref{mbc:lem:filtrations}); thus the larger ring contains $F=f/\rho^e$, hence $s_i^{-1}$, and the inclusion is strict.
		
		\smallskip
		\noindent{\em Step 2: automorphisms and LNDs.}  Every automorphism of $B_\rho$ preserves $S_\rho$ (Proposition~\ref{mbc:prop:invariants}), so it permutes the primes of Step 1, and therefore preserves their intersection $\langle s_1\cdots s_r\rangle$ and its extension to $B_\rho$.  If $D$ is an LND of $B_\rho$, then applying this to the automorphisms $\exp(tD)$ for $t\in k$ and comparing coefficients of $t$ gives $D(s_1\cdots s_r)\in(s_1\cdots s_r)B_\rho$.  By the last assertion of Lemma~\ref{mbc:lem:lnd}, $D$ kills the product $s_1\cdots s_r$, and since $\ker D$ is factorially closed, it contains every factor $s_i$.  Thus $k[s_1,\ldots,s_r]\subseteq\ML(B_\rho)$.
		
		\smallskip
		\noindent{\em Step 3: the Makar-Limanov invariant.}  Conversely, the cleared coordinate translations of Step~4 of the proof of Proposition~\ref{mbc:prop:invariants} have common kernel $B_\rho\cap k[s_1^{\pm1},\ldots,s_r^{\pm1}]$.  This is $k[s_1,\ldots,s_r]$: evaluation at $\sigma=u=F=J=0$ is a $k[s_1,\ldots,s_r]$-algebra retraction $B_\rho\to k[s_1,\ldots,s_r]$ (note that $H_\rho$ vanishes there, since then $x=z=0$), and its localization fixes $k[s_1^{\pm1},\ldots,s_r^{\pm1}]$.  Hence $\ML(B_\rho)=k[s_1,\ldots,s_r]$.
	\end{proof}
	
	Proposition~\ref{prop:rigid-modifications}, applied one parameter at a time together with the rigidity of the plane (Corollary~\ref{mbc:cor:plane-rigid}), determines all additive group actions on $\Spec B_\rho$, and not just their common invariants.
	
	\begin{proposition}[The special automorphism group]
		\label{mbc:prop:SAut}
		Write $\LND_{k[s_1,\ldots,s_r]}(S_\rho)$ for the set of LNDs of $S_\rho$ that kill each $s_i$.  Then
		\[
		\LND(B_\rho)=\{\rho^e\partial:\partial\in\LND_{k[s_1,\ldots,s_r]}(S_\rho)\},
		\]
		and $\partial$ is determined by $\rho^e\partial$.  Consequently, $\SAut(\Spec B_\rho)$ is generated by the automorphisms $\exp(\rho^e\partial)$ with $\partial\in\LND_{k[s_1,\ldots,s_r]}(S_\rho)$; it preserves every fiber of the projection to $\mathbb A^r$, and on the fiber over any point where $\rho$ vanishes, with coordinates $\sigma,u,M$ as in Lemma~\ref{mbc:lem:open}, it acts through automorphisms of the form $(\sigma,u,M)\mapsto(\sigma,u,M+c(\sigma,u))$.  In particular, $\Spec B_\rho$ is not flexible, although its cylinder is an affine space.
	\end{proposition}
	
	\begin{proof}
		\noindent{\em Step 1: what we already know.}  Suppose $D$ is a nonzero LND of $B_\rho$.  By Proposition~\ref{mbc:prop:ML}, $D$ kills every $s_j$.  Every automorphism of $B_\rho$ preserves $\DK(B_\rho)=S_\rho$ (Proposition~\ref{mbc:prop:invariants}), so $D$ preserves $S_\rho$, by the argument in the last paragraph of the proof of Proposition~\ref{prop:rigid-modifications}.  The ring $S_\rho$ is a domain by Lemma~\ref{mbc:lem:open}, and it is smooth, hence normal: it is $\Spec k[s_1^{\pm1},\ldots,s_r^{\pm1}]\times\mathbb A^3$ away from $\rho=0$, and along $\rho=0$ the gradient of its defining equation $\Delta-\rho^{e+\ell}u$ with respect to $x,y,z$ is that of $\Delta$, which does not vanish on $\Delta=0$ because the Danielewski surface is smooth.
		
		\smallskip
		\noindent{\em Step 2: one parameter at a time.}  Fix $i$, invert the other parameters, and write $S_i=S_\rho[s_j^{-1}:j\neq i]$ and $B_i=B_\rho[s_j^{-1}:j\neq i]$.  Since $D$ kills every $s_j$, it extends to an LND of $B_i$ that preserves $S_i$.  In $S_i$, the element $\rho^e$ is a unit times $s_i^{a_ie}$, so $B_i=S_i[\langle s_i^{a_ie},f,\eta\rangle/s_i^{a_ie}]$ is an affine modification along the single element $s_i$; it differs from $S_i$, because $f$ is a unit along $s_i=0$ (see the proof of Lemma~\ref{mbc:lem:filtrations}).  The ring $S_i$ is normal and noetherian, and $s_i$ is prime in $S_i$, because $S_i/s_iS_i\cong R\otimes_kk[s_j^{\pm1}:j\neq i]$ is a domain (Lemma~\ref{mbc:lem:open}).  We verify the two hypotheses of Proposition~\ref{prop:rigid-modifications}\ref{item:rigid-divisible} for $A=S_i$, the prime $s_i$ and $m=a_ie$, for which the ideal $I+fA$ of that proposition is $\langle s_i,f,\eta\rangle$.
		
		\smallskip
		\noindent{\em Step 3: the exceptional divisor dominates the center.}  Reducing the equation $H_\rho$ modulo $s_i$ gives $L$ or $L-u$, as in the proof of Lemma~\ref{mbc:lem:open}, so $B_i/s_iB_i\cong k[s_j^{\pm1}:j\neq i][\sigma,u,M]$.  The homomorphism $S_i/s_iS_i\to B_i/s_iB_i$ kills $f$ and $\eta$, because these become multiples of $\rho^e$, and it therefore factors through $(R/I)\otimes_kk[s_j^{\pm1}]=k[s_j^{\pm1}][\sigma,u]$, which it maps injectively.  Hence $s_iB_i\cap S_i\subset\langle s_i,f,\eta\rangle$, which is the first hypothesis.
		
		\smallskip
		\noindent{\em Step 4: the center is rigid.}  The image of $\langle s_i,f,\eta\rangle$ in $S_i/s_iS_i=R\otimes_kk[s_j^{\pm1}:j\neq i]$ is the ideal generated by $I$.  An LND of this ring kills the units $s_j^{\pm1}$, since its kernel is factorially closed (Lemma~\ref{mbc:lem:lnd}), so it is $k[s_j^{\pm1}]$-linear and extends to a $K$-linear LND of $R_K$, where $K=k(s_j:j\neq i)$; the extension is nonzero if the original derivation is, and it preserves $I_K$ if the original derivation preserves this image.  By Corollary~\ref{mbc:cor:plane-rigid}, no nonzero LND of $S_i/s_iS_i$ preserves this image, which is the second hypothesis.  Proposition~\ref{prop:rigid-modifications}\ref{item:rigid-divisible} therefore shows that, on $B_i$, the derivation $D$ has the form $s_i^{a_ie}\delta_0$ for an LND $\delta_0$ of $S_i$.
		
		\smallskip
		\noindent{\em Step 5: reassembling.}  If $g\in S_\rho$, then $D(g)\in S_\rho$, and by Step 4 it is divisible by $s_i^{a_ie}$ in $S_i$ for each $i$, i.e., it vanishes to order at least $a_ie$ along each divisor $s_i=0$.  Since $S_\rho$ is normal and $\rho$ is a unit at every other height-one prime, $D(g)/\rho^e$ lies in $S_\rho$.  Thus $\partial=\rho^{-e}D$ maps $S_\rho$ into itself; it kills each $s_i$, and it is locally nilpotent because $(\rho^{-e}D)^j=\rho^{-ej}D^j$.  It is unique because $B_\rho$ is a domain, and $D=\rho^e\partial$ because $B_\rho\subset S_\rho[\rho^{-1}]$.  Conversely, if $\partial\in\LND_{k[s_1,\ldots,s_r]}(S_\rho)$, then $\rho^e\partial(f/\rho^e)=\partial(f)$ and $\rho^e\partial(\eta/\rho^e)=\partial(\eta)$ lie in $S_\rho$, so $\rho^e\partial$ is an LND of $B_\rho$ (Lemma~\ref{lem:modification-properties}\ref{item:modification-lift}).
		
		\smallskip
		\noindent{\em Step 6: the action on the fibers.}  Each $\rho^e\partial$ kills each $s_i$, so $\SAut(\Spec B_\rho)$ acts on every fiber of the projection to $\mathbb A^r$.  Over a point $b$ where $\rho$ vanishes, the fiber is $\Spec\kappa(b)[\sigma,u,M]$, and the derivation induced by $\rho^e\partial$ kills $\sigma$ and $u$, which lie in $S_\rho$, because $\rho^e$ vanishes at $b$.  It is therefore locally nilpotent over $\kappa(b)[\sigma,u]$, hence of the form $c(\sigma,u)\partial/\partial M$ by Lemma~\ref{lem:one-variable-LND} applied over the fraction field of $\kappa(b)[\sigma,u]$, and its exponential is $M\mapsto M+t\,c(\sigma,u)$.  At such a point, the values of all LNDs of $B_\rho$ span at most the line in the direction of $M$, so the tangent space is not spanned by LNDs and $\Spec B_\rho$ is not flexible.
	\end{proof}
	
	In the terms of Section~\ref{subsec:affine-modifications}, Proposition~\ref{mbc:prop:SAut} says that the second modification is a rigid cell: the additive group actions on $\Spec B_\rho$ are exactly those of $\Spec S_\rho$ over the base, slowed down by the factor $\rho^e$, and over the divisor $\rho=0$ they can move points only along the lines of a single coordinate.  Stabilization destroys this rigidity, as it must, since the cylinder is an affine space.  The proposition reduces the special automorphism group of $\Spec B_\rho$ to the locally nilpotent derivations of $S_\rho$ over $k[s_1,\ldots,s_r]$; we do not know a complete description of the latter (see Section~\ref{subsec:open-questions}).
	
	Finally, $B_\rho$ remembers more than its base.  Call the pair $(\Spec R,\Pi)$, consisting of the cylinder over the Danielewski surface and the plane $\Pi$ in it, the {\em marked threefold} of the construction.  The next proposition shows that it can be recovered from $B_\rho$; this is what we use to distinguish members of our families.
	
	\begin{proposition}\label{mbc:prop:marked-pair}
		Suppose $B_\rho$ and $B'_{\rho'}$ are two algebras of the above form, built from data $(\varphi,n,e,\ell,\rho)$ and $(\varphi',n',e',\ell',\rho')$.  Every $k$-algebra isomorphism $B'_{\rho'}\to B_\rho$ induces an isomorphism of marked threefolds $(\Spec R,\Pi)\cong(\Spec R',\Pi')$.
	\end{proposition}
	
	\begin{proof}
		By Proposition~\ref{mbc:prop:ML}, the isomorphism identifies the Makar-Limanov invariants, which are polynomial rings in the base variables, so the two algebras have the same number $r$ of base variables.  By Propositions~\ref{mbc:prop:invariants} and~\ref{mbc:prop:ML}, the isomorphism carries $S'_{\rho'}$ onto $S_\rho$ and the set of primes $\langle s'_i\rangle$ onto the set of primes $\langle s_i\rangle$.  It therefore carries the ideal $\mathfrak p'=\langle s'_1,\ldots,s'_r\rangle S'_{\rho'}$ onto $\mathfrak p=\langle s_1,\ldots,s_r\rangle S_\rho$, and their extensions to the larger rings onto each other.  On the unprimed side, $S_\rho/\mathfrak p=R$ and $B_\rho/\mathfrak pB_\rho=k[\sigma,u,M]$ (see Lemma~\ref{mbc:lem:open}), and the induced map $R\to k[\sigma,u,M]$ is the parametrization \eqref{mbc:geom-plane-parametrisation} of the plane $\Pi$, whose kernel is $I$ (see Lemma~\ref{mbc:geom:center}).  The same holds on the primed side, and the isomorphism induces a commutative square identifying the two maps.  It therefore induces an isomorphism $R'\cong R$ carrying $I'$ onto $I$, i.e., an isomorphism of marked threefolds.
	\end{proof}
	
	\subsubsection*{The polynomial cylinder}
	We turn to part \ref{item:main-cylinder} of Theorem~\ref{mbc:thm:main}, which is independent of the preceding calculation.  The mechanism is the one isolated in Theorem~\ref{thm:one-variable-stabilisation-criterion}: translation in the variable $u$ moves the defining equation $H_\rho$ by a multiple of $\rho^{e+\ell}$, and modulo $\rho^{e+\ell}$ the equation is a coordinate.
	
	In the case treated in \cite{Ope26}, this is the explicit change of coordinates of \cite[Prop.~2.2, Eqs.~(2.5)--(2.16)]{Ope26}.  Its key step, an exponential change of coordinates, is attributed there to El Kahoui and Ouali \cite[Lem.~3.1, proof of Thm.~1.1]{EO18} and to Dutta and Lahiri \cite[Lem.~3.3, Thm.~3.4]{DL21}, in the presentation of El Kahoui's computation given by Blanc and Poloni \cite{BlancPoloni2022}, and Maubach's coordinate criterion \cite[Thm.~4.5]{Mau03} is mentioned as another way to handle this case; the last step is also an instance of the transfer theorem of Edo and V\'en\'ereau \cite[Thm.~7]{EV01}.  The criterion has the advantage of working over the whole base $k[s_1,\ldots,s_r]$ and for every $\ell\geq0$.\footnote{Showing that two defining polynomials are stably equivalent and showing that their quotient algebras cancel are related but distinct problems; see \cite{MRSY04} for a discussion of the difference.}
	
	\begin{lemma}\label{mbc:lem:cylinder}
		There is a $k[s_1,\ldots,s_r]$-algebra isomorphism $B_\rho[w]\cong k[s_1,\ldots,s_r,t_1,t_2,t_3,t_4]$.
	\end{lemma}
	
	\begin{proof}
		We apply Theorem~\ref{thm:one-variable-stabilisation-criterion} over the coefficient ring $k[s_1,\ldots,s_r]$, with $k[s_1,\ldots,s_r,\sigma,u,M]$ in the role of $C$ and $P=k[s_1,\ldots,s_r,\sigma,u,M][L]$, which equals $k[s_1,\ldots,s_r,\sigma,u,F,J]$ by the linear change of variables \eqref{mbc:eq:LM}, and with $H=H_\rho$ and $a=\rho^{e+\ell}$.  By Lemma~\ref{mbc:lem:open}, $P/\langle H_\rho\rangle=B_\rho$, so it remains to check the two hypotheses of the criterion.
		
		\smallskip
		\noindent{\em Step 1: the action.}  The proof of Lemma~\ref{mbc:lem:open} identifies $P[\rho^{-1}]$ with $k[s_1^{\pm1},\ldots,s_r^{\pm1}][x,y,z,u]$, and on the latter we consider the derivation $\delta=-\rho^e\partial/\partial u$.  Its values on the generators of $P$ are
		\[
		\begin{aligned}
			\delta(u)&=-\rho^e,&\qquad\delta(\sigma)&=-3\rho^e\alpha(x)x^nu^2\theta(x,z),\\
			\delta(F)&=(3+6\alpha(x)\theta(x,z)\sigma x^n)u^2,&\qquad\delta(J)&=3x^{2n}u^2\theta(x,z),
		\end{aligned}
		\]
		which lie in $P$; so $\delta$ restricts to a derivation of $P$, locally nilpotent because it is so after inverting $\rho$.  Since $H_\rho=\rho^{-e}\Delta-\rho^\ell u$ and $\Delta$ does not involve $u$, we have $\delta(H_\rho)=\rho^{e+\ell}$, and $\exp(t\delta)$ is an additive group action with $H_\rho\mapsto H_\rho+\rho^{e+\ell}t$.
		
		\smallskip
		\noindent{\em Step 2: the equation is a coordinate modulo $\rho^{e+\ell}$.}  We must show that $L\mapsto H_\rho$ induces an automorphism of $(k[s_1,\ldots,s_r,\sigma,u,M]/\rho^{e+\ell})[L]$.  Modulo $\rho^e$, we have $x\equiv h$ and $z\equiv \sigma h^n$, so $H_\rho+\rho^\ell u\equiv L$, and we may write $H_\rho=L-\rho^\ell u+\rho^e\Psi(L)$ with $\Psi\in k[s_1,\ldots,s_r,\sigma,u,M][L]$.  Modulo $\rho^{e+\ell}$, the substitution $L\mapsto H_\rho$ is therefore the composite of the translation $L\mapsto L-\rho^\ell u$ with an endomorphism that is the identity modulo the nilpotent ideal generated by $\rho^e$, and such an endomorphism is an automorphism.  The criterion now gives $B_\rho[w]\cong k[s_1,\ldots,s_r,\sigma,u,M,v]$.
	\end{proof}
	
	\subsubsection*{Proof of Theorem~\ref{mbc:thm:main}}
	\begin{proof}
		Part \ref{item:main-ML} combines Propositions~\ref{mbc:prop:invariants} and~\ref{mbc:prop:ML}, and part \ref{item:main-cylinder} is Lemma~\ref{mbc:lem:cylinder}.  It remains to prove part \ref{item:main-DW} and the final assertions.
		
		\smallskip
		\noindent{\em Step 1: the fibration.}  By Lemma~\ref{mbc:lem:open}, the morphism $\Spec B_\rho\to\Spec k[s_1,\ldots,s_r]$ is smooth, hence flat, every fiber is an affine three-space, and the morphism is trivial over the open set where $\rho$ does not vanish.
		
		\smallskip
		\noindent{\em Step 2: failure of local triviality where $\rho$ vanishes.}  Suppose the morphism were trivial over a neighborhood of a point where $\rho$ vanishes.  Shrinking the neighborhood, there would be $g\in k[s_1,\ldots,s_r]$, not vanishing at the point, and an isomorphism $B_\rho[g^{-1}]=k[s_1,\ldots,s_r][g^{-1}][v_1,v_2,v_3]$.  We show that this forces $B_\rho[g^{-1}]=S_\rho[g^{-1}]$.  Multiplying each $\partial/\partial v_j$ by a power of $g$ gives a nonzero LND $D_j$ of $B_\rho$ (see Lemma~\ref{lem:clearing-denominators}).  For each $j$, choose $m_j\geq0$ with $g^{m_j}v_j\in B_\rho$, and an index $j'\neq j$.  Then $D_{j'}$ kills $g^{m_j}v_j$, so $g^{m_j}v_j\in S_\rho$ by Proposition~\ref{mbc:prop:invariants}.  Thus $B_\rho[g^{-1}]=S_\rho[g^{-1}]$.  Now choose a parameter $s_i$ vanishing at the point; since $g$ does not vanish there, $s_i$ does not divide $g$, and every element of $S_\rho[g^{-1}]$ has nonnegative order along $s_i=0$.  But $F\in B_\rho$ has order $-ea_i$ there, because its numerator $f$ has nonzero residue (see the proof of Lemma~\ref{mbc:lem:filtrations}).  This contradiction proves \ref{item:main-DW}.
		
		\smallskip
		\noindent{\em Step 3: the final assertions.}  The variety $\Spec B_\rho$ is smooth and affine by Step 1, and it has dimension $r+3$, since its fraction field is that of $k[s_1^{\pm1},\ldots,s_r^{\pm1}][x,y,z]$ \cite[Tag 00P0]{StacksProject}.  The Makar-Limanov invariant of a polynomial ring is $k$, while that of $B_\rho$ is $k[s_1,\ldots,s_r]\neq k$ because $r\geq1$, so $\Spec B_\rho$ is not an affine space.  Its product with ${\mathbb A}^1$ is an affine space by part \ref{item:main-cylinder}, and part \ref{item:main-DW} shows that it is a counterexample to the conjecture of Dolgachev and Weisfeiler.
	\end{proof}
	
	\begin{remark}[On the hypotheses]
		Every base variable must occur in $\rho$: if an exponent $a_i$ were zero, then $s_i$ would be a free polynomial variable, and the cylinder calculation could make the resulting ring polynomial.  The hypothesis $e\geq2$ enters the degree estimate in Step~5 of the proof of Lemma~\ref{mbc:lem:extraction}; the cylinder calculation works for $e=1$ as well, but the degree estimate there need not hold.  Finally, all the individual valuations in \eqref{mbc:eq:intersection} are needed, and one total degree on the base does not suffice: if $\rho=s_1s_2$, then $s_1^{2e}F$ has total degree zero when both parameters have degree $-1$, but it has a pole along $s_2=0$.
	\end{remark}
	
	\subsubsection*{Varying the Danielewski surface}
	As a first application, we vary the Danielewski surface as in Example~\ref{mbc:ex:families}(i).  By Proposition~\ref{mbc:prop:marked-pair}, any invariant of the marked threefold is an invariant of $\Spec B_\rho$, and Lemma~\ref{mbc:geom:center} already provides two integer invariants: the rank of the Picard group, and the divisibility of the class of the plane.
	
	\begin{proposition}\label{mbc:prop:discrete-invariants}
		Suppose $q\in k[z]$ is squarefree of degree $m\geq2$ with $q(0)=0$ and $q'(0)=1$, $\varphi=q(z)/z$, and $B_\rho$ is constructed as above.  The isomorphism class of the $(r+3)$-fold $\Spec B_\rho$ determines both $m$ and $n$.  In particular, changing either integer gives nonisomorphic varieties, for any choices of $e\geq2$, $\ell\geq0$ and $\rho$ with $r$ fixed.
	\end{proposition}
	
	\begin{proof}
		Since an isomorphism over $k$ gives one over $\bar k$, we may assume that $k$ is algebraically closed.  By Proposition~\ref{mbc:prop:marked-pair}, the isomorphism class of $B_\rho$ determines the marked threefold $(\Spec R,\Pi)$, and hence the pair $(R,I)$, up to isomorphism.  By Lemma~\ref{mbc:geom:center}, the group $\Pic(R)$ is free of rank $\deg\psi=m-1$, so it determines $m$.  The same lemma gives $[I]=2n[D_0]$ with $[D_0]$ primitive, so $2n$ is the largest positive integer $j$ with $[I]\in j\Pic(R)$, which determines $n$.
	\end{proof}
	
	This proposition gives infinitely many isomorphism classes, distinguished by integer-valued invariants.  It does not show that varying the coefficients of $q$ at fixed degree and fixed $n$ gives nonisomorphic varieties; that would require an invariant that remembers the positions of the roots, rather than only their number.  In the next section, we instead let the Danielewski surface depend on $x$, and recover the coefficients themselves.
	
	\subsection{Families with arbitrarily many parameters}
	\label{mbc:moduli:section}
	We now construct the families announced at the start of Section~\ref{mbc:section}, which give Theorem~\ref{thmintro:firstformulation}.  Questions about moduli of this kind are familiar from the study of exotic algebraic structures on affine spaces \cite{Zaidenberg2000ExoticAffineSpaces}.  Dubouloz and Ghosh have constructed algebraic families of smooth affine $\mathbb A^1$-contractible varieties of every dimension at least four that are not isomorphic to affine spaces \cite{DuboulozGhosh2025Families}.  (For positive characteristic, see the discussion of Gupta's work in Section~\ref{subsec:intro-cultural-context}.)  In characteristic zero, the construction of Section~\ref{mbc:section} already varies discretely with the Danielewski surface, and Proposition~\ref{mbc:prop:discrete-invariants} recovers two integer invariants.  To obtain continuous families, we let the Danielewski surface depend on $x$, as in Example~\ref{mbc:ex:families}(ii).  Two roots suffice, provided their dependence on $x$ is retained.  Fix $n\geq3$, put $m=n-2$, and for $\mathbf c=(c_2,\ldots,c_{n-1})\in\mathbb A^m$ set
	\[
	\alpha_{\mathbf c}(x)=\frac12\Bigl(1-x+\sum_{j=2}^{n-1}c_jx^j\Bigr),
	\]
	as in Theorem~\ref{thmintro:firstformulation}.  Let $A_{\mathbf c}$ be the polynomial of degree less than $n$ inverse to $2\alpha_{\mathbf c}$ modulo $x^n$, and put $\beta_{\mathbf c}=(1-2A_{\mathbf c}\alpha_{\mathbf c})/x^n$, so that $2A_{\mathbf c}\alpha_{\mathbf c}+x^n\beta_{\mathbf c}=1$.  Both depend polynomially on $\mathbf c$, with integer coefficients, since the coefficients of $(2\alpha_{\mathbf c})^{-1}$ modulo $x^n$ are obtained successively from its constant coefficient, which is one; in particular, $A_{\mathbf c}$ has constant and linear coefficients one, and $A_{\mathbf c}$ determines $\alpha_{\mathbf c}$, and hence $\mathbf c$.  We apply the construction of Section~\ref{mbc:section} with $\varphi=z+2A_{\mathbf c}(x)$, $e=2$ and $\ell=1$; thus, with $\rho=\prod_is_i^{a_i}$ as before,
	\begin{equation}\label{mbc:moduli:equation}
		B_{\mathbf c,\rho}=k[s_1,\ldots,s_r,\sigma,u,F,J]/\langle H_{\mathbf c,\rho}\rangle,\qquad
		H_{\mathbf c,\rho}=x^{2n}F-\bigl(1+2\alpha_{\mathbf c}(x)\sigma x^n\bigr)J-\alpha_{\mathbf c}(x)^2\rho^2J^2-\rho u,
	\end{equation}
	where $x=\sigma^2+u^3+\rho^2F$ denotes a polynomial, not an additional variable.  Write $Y_{\mathbf c,\rho}=\Spec B_{\mathbf c,\rho}$, and write $R_{\mathbf c}$, $I_{\mathbf c}$, $\Pi_{\mathbf c}$, $S_{\mathbf c,\rho}$ and $\widetilde R_{\mathbf c}$ for the rings, ideal and plane of Section~\ref{mbc:section} attached to these choices.  These are the algebras of Theorem~\ref{thmintro:firstformulation}.
	
	\begin{theorem}\label{mbc:moduli:theorem}
		For the fixed integers above, the varieties $Y_{\mathbf c,\rho}$ form an algebraic family of smooth affine varieties of dimension $N=r+3$, and for every coefficient vector,
		\[
		B_{\mathbf c,\rho}[w]\cong k[s_1,\ldots,s_r,t_1,t_2,t_3,t_4],\qquad\ML(B_{\mathbf c,\rho})=k[s_1,\ldots,s_r],
		\]
		where the first isomorphism is one of $k[s_1,\ldots,s_r]$-algebras.  Two members are isomorphic as $k$-varieties if and only if their coefficient vectors are equal.  Consequently, in each dimension $N\geq4$, there are families of cancellation counterexamples with arbitrarily many independent parameters.
		
		Moreover, let $\mathcal Y$ be the total space obtained from \eqref{mbc:moduli:equation} by treating the $c_j$ as variables.  The morphism $\mathcal Y\to\mathbb A^m_{\mathbf c}\times\mathbb A^r_{\mathbf s}$ is smooth and surjective, with every residue-field fiber isomorphic to affine three-space, and $\mathcal Y\times\mathbb A^1\cong\mathbb A^m_{\mathbf c}\times\mathbb A^{r+4}$ over $\mathbb A^m_{\mathbf c}\times\mathbb A^r_{\mathbf s}$.
	\end{theorem}
	
	Everything except the separation of parameters follows from Sections~\ref{mbc:section} and~\ref{mbc:ML-section}; the content of the theorem is that an arbitrary isomorphism of the resulting varieties recovers every coefficient.  By Proposition~\ref{mbc:prop:marked-pair}, such an isomorphism induces an isomorphism of the marked threefolds $(\Spec R_{\mathbf c},\Pi_{\mathbf c})$, and we must show that these marked threefolds remember $\mathbf c$.  This is a statement about threefolds with an embedded plane, not about the underlying surfaces; see Remark~\ref{mbc:moduli:poloni}.
	
	\begin{lemma}\label{mbc:moduli:construction}
		The constructions of Lemmas~\ref{mbc:lem:open} and~\ref{mbc:lem:cylinder} can be carried out over the coefficient ring $\mathbb Q[c_2,\ldots,c_{n-1}]$, and hence over $k[c_2,\ldots,c_{n-1}]$: no step divides by a coefficient parameter or by a polynomial in those parameters.  Consequently, the universal family $\mathcal Y$ has the smoothness, fiber and cylinder properties asserted in Theorem~\ref{mbc:moduli:theorem}.
	\end{lemma}
	
	\begin{proof}
		The changes of coordinates \eqref{mbc:eq:inverse} and \eqref{mbc:eq:LM} have coefficients in $\mathbb Q[\mathbf c][x]$ and determinant one, and the identity \eqref{mbc:eq:Delta-identity} is a polynomial identity over that ring.  The proof of Lemma~\ref{mbc:lem:open} therefore applies verbatim over the base $k[\mathbf c][s_1,\ldots,s_r]$, giving the Laurent coordinates away from $\rho=0$, the fiber coordinates $\sigma,u,M$ along $\rho=0$, and the Jacobian identity proving smoothness.  Likewise, the stabilization criterion (see Theorem~\ref{thm:one-variable-stabilisation-criterion}) applies over the coefficient ring $k[\mathbf c][s_1,\ldots,s_r]$ with the same derivation $\delta=-\rho^2\partial/\partial u$, since the automorphism argument modulo $\rho^{3}$ in the proof of Lemma~\ref{mbc:lem:cylinder} uses only that $\rho^2$ is nilpotent there.  This gives $\mathcal Y\times\mathbb A^1\cong\mathbb A^m_{\mathbf c}\times\mathbb A^{r+4}$ over the base.
	\end{proof}
	
	The marked threefolds of this family are particularly simple: each is covered by two copies of affine three-space.
	
	\begin{lemma}\label{mbc:moduli:marked}
		Write $D_0=\{x=0,z=0\}$ and $D_{-2}=\{x=0,z=-2\}$ in $\Spec R_{\mathbf c}$, where $R_{\mathbf c}=k[x,y,z,u]/\langle x^ny-z(z+2A_{\mathbf c}(x))\rangle$.  The complement of $D_{-2}$ is an affine space with coordinates $(x,q,u)$, where $z=x^nq$ and $y=q(x^nq+2A_{\mathbf c}(x))$; the complement of $D_0$ is an affine space with coordinates $(x,\hat q,u)$, where $z=x^n\hat q-2A_{\mathbf c}(x)$ and $y=\hat q(x^n\hat q-2A_{\mathbf c}(x))$; and on the overlap $x\neq0$,
		\[
		\hat q=q+\frac{2A_{\mathbf c}(x)}{x^n}.
		\]
		In the first chart, the plane $\Pi_{\mathbf c}$ is defined by $f_+=x-q^2-u^3$.  Moreover, $\Pic(R_{\mathbf c})=\mathbb Z[D_0]$ and $[\Pi_{\mathbf c}]=-2n[D_0]$.  The torsor
		\begin{equation}
			\widetilde R_{\mathbf c}=k[a,d,b,c,u]/\langle a^nc-b^nd-2A_{\mathbf c}(ab)\rangle,\qquad v=a^{2n}(ab-u^3)-d^2,
		\end{equation}
		has only constant units; the elements $a$ and $v$ are prime; and $\widetilde R_{\mathbf c}/\langle v\rangle=k[a^{\pm1},\sigma,u]$, where $\sigma=d/a^n$ has weight zero.
	\end{lemma}
	
	\begin{proof}
		The chart descriptions are immediate from the equation: on the complement of $D_{-2}$, the function $q=z/x^n=y/(z+2A_{\mathbf c})$ is regular, and on the complement of $D_0$, the function $\hat q=(z+2A_{\mathbf c})/x^n=y/z$ is regular.  The equation of the plane in the first chart was computed in the proof of Lemma~\ref{mbc:geom:center}, and the assertions about $\Pic$ and $[\Pi_{\mathbf c}]$ are the special case $\deg\psi=1$ of that lemma.
		
		For the torsor, we have
		\[
		\widetilde R_{\mathbf c}/\langle a\rangle=k[b^{\pm1},c,u],\quad d=-2b^{-n},\qquad \widetilde R_{\mathbf c}[a^{-1}]=k[a^{\pm1},d,b,u].
		\]
		The first shows that $a$ is a nonunit prime, and a unit of $\widetilde R_{\mathbf c}$ becomes a scalar times a power of $a$ in the second ring; primality of $a$ excludes every nonzero power, so the units are constant.  Modulo $a$, the element $v=-d^2$ is a unit, so $\langle a,v\rangle=\widetilde R_{\mathbf c}$ and localizing at $a$ before taking the quotient by $v$ loses nothing.  Putting $\sigma=d/a^n$, the relation $v=0$ becomes $ab=\sigma^2+u^3$, which gives the asserted quotient; it is a domain, so $v$ is prime.
	\end{proof}
	
	The heart of the matter is the following rigidity statement for marked threefolds.  It plays the role for our cylinders that the computation of automorphism groups plays for the surfaces themselves, due to Makar-Limanov for $x^ny=P(z)$ \cite{MakarLimanov2001SurfaceAutomorphisms}, Crachiola for $x^ny=z^2+h(x)z$ with $h(0)\neq0$ \cite{Crachiola2006}, and Dubouloz and Poloni for $x^ny=Q(x,z)$ \cite{DuboulozPoloni2006Danielewski}: for $n\geq2$, every automorphism of such a surface preserves the function $x$ up to scaling, and hence the fiber $x=0$.  Our surfaces $x^ny=z(z+2A_{\mathbf c}(x))$ belong to Crachiola's class.  This rigidity is lost on passing to cylinders, by Danielewski's observation, and it is the marked plane that restores it: Step~1 of the proof shows that isomorphisms of marked threefolds preserve the divisor $D_{-2}$.
	
	\begin{lemma}\label{mbc:moduli:pair-rigidity}
		The marked threefolds $(\Spec R_{\mathbf c},\Pi_{\mathbf c})$ and $(\Spec R_{\mathbf d},\Pi_{\mathbf d})$ are isomorphic if and only if $\mathbf c=\mathbf d$.  Every such isomorphism restricts on the charts with coordinates $(x,q,u)$ to
		\[
		x_{\mathbf d}\longmapsto x,\qquad q_{\mathbf d}\longmapsto q,\qquad u_{\mathbf d}\longmapsto\delta u\quad\text{with }\delta\in k^*,\ \delta^3=1.
		\]
	\end{lemma}
	
	\begin{proof}
		Since an isomorphism over $k$ gives one over $\bar k$, we may assume that $k$ is algebraically closed.  Let $\phi\colon(\Spec R_{\mathbf c},\Pi_{\mathbf c})\to(\Spec R_{\mathbf d},\Pi_{\mathbf d})$ be an isomorphism.  The argument has two parts: we first show that $\phi$ preserves $D_{-2}$, so that it restricts to the first charts, and then compute in those charts.
		
		\smallskip
		\noindent{\em Step 1: $\phi$ preserves $D_{-2}$.}  Since $\Pic$ is torsion-free of rank one and $[\Pi]=-2n[D_0]$ on both sides (see Lemma~\ref{mbc:moduli:marked}), $\phi^*$ carries $[D_0]$ to $[D_0]$.  Choosing an isomorphism of the pulled-back line bundles gives an isomorphism of their $\mathbb G_m$-torsors, i.e., a graded isomorphism $\Psi\colon \widetilde R_{\mathbf d}\to \widetilde R_{\mathbf c}$ preserving the ideals of the inverse images of the marked planes.  In calculations in $\widetilde R_{\mathbf c}$ we omit subscripts and write $v=v_{\mathbf c}$.  By Lemma~\ref{mbc:moduli:marked}, $v$ is prime and $\widetilde R_{\mathbf c}/\langle v\rangle=k[a^{\pm1},\sigma,u]$, whose homogeneous units of weight one are the scalar multiples of $a$; the same holds for $\mathbf d$.  Since $\Psi$ preserves $\langle v\rangle$, there are $\varepsilon,\kappa_a\in k^*$ and a homogeneous $H\in \widetilde R_{\mathbf c}$ with
		\begin{equation}
			\Psi(v_{\mathbf d})=\varepsilon v,\qquad f:=\Psi(a_{\mathbf d})=\kappa_aa+vH,\qquad\wt(H)=1-2n,
		\end{equation}
		and $f$ is prime.  We claim $H=0$.
		
		On $\widetilde R_{\mathbf d}$, consider the derivation $\mathcal D$ with
		\[
		\mathcal D(a)=\mathcal D(d)=0,\quad\mathcal D(u)=a^{n+1},\quad\mathcal D(b)=3a^nu^2,\quad\mathcal D(c)=3nb^{n-1}du^2+6aA_{\mathbf d}'(ab)u^2.
		\]
		Differentiating $a^nc-b^nd-2A_{\mathbf d}(ab)$ gives zero, and $\mathcal D(v_{\mathbf d})=a^{2n}(a\mathcal D(b)-3u^2\mathcal D(u))=0$.  After inverting $a$, the derivation fixes $a,d$, sends $u$ to $a^{n+1}$ and $b$ to $3a^nu^2$, so it is locally nilpotent; it is homogeneous of weight shift $n+1$.  Thus $E=\Psi\mathcal D\Psi^{-1}$ is a nonzero LND of $\widetilde R_{\mathbf c}$ killing both $f$ and $v$.  By the rigidity lemma (see Lemma~\ref{mbc:lem:rigidity}\ref{item:rigidity-kernel}), its leading LND $E_0$ for the auxiliary degree has kernel $k[a,d,u]$, which contains no nonzero homogeneous element of negative fiber weight, since $a,d,u$ have weights $1,n,0$.
		
		If $H\in a\widetilde R_{\mathbf c}$, then $f=a(\kappa_a+vH/a)$, and primality of $f$ makes $\kappa_a+vH/a$ a unit, hence a constant; since $v$ is not a unit, $H=0$.  Otherwise, the normal form of $H$ contains a monomial $d^ib^jc^{j'}u^l$ without a factor $a$.  Its fiber weight and auxiliary degree satisfy
		\[
		ni-j-nj'=1-2n,\qquad3ni-3j+2nl=3-6n+3nj'+2nl\geq3-6n,
		\]
		so $\deg_{\rm aux}(vH)\geq3>0=\deg_{\rm aux}(a)$.  Writing bars for auxiliary initial forms, this gives $\overline f=-N\overline H$.  Since $E$ kills $f$ and $v$, its leading LND kills $\overline f$ and $N$ (see Lemma~\ref{mbc:lem:leading}); since $\overline f=-N\overline H$ and the kernel of the leading LND is factorially closed, it also kills $\overline H$; but $\overline H$ is nonzero of fiber weight $1-2n<0$, a contradiction.  Thus $H=0$, and $\Psi(a_{\mathbf d})=\kappa_aa$.  Since $a$ vanishes exactly over $D_{-2}$, the isomorphism $\phi$ preserves $D_{-2}$.
		
		\smallskip
		\noindent{\em Step 2: computation in the first chart.}  It follows that $\phi$ restricts to an isomorphism of the charts with coordinates $(x,q,u)$.  Write $X,Q,U$ for the pullbacks of the coordinates of the target chart.  Preservation of the marked principal ideal gives $\kappa\in k^*$ with
		\begin{equation}\label{mbc:moduli:chart-identity}
			X-Q^2-U^3=\kappa f_+,\qquad k[f_+,Q,U]=k[f_+,q,u];
		\end{equation}
		in particular, $Q$ is a coordinate of $K[q,u]$, where $K=k(f_+)$.  For $\nu=\ord_{D_{-2}}$, preservation of this divisor gives $\nu(X)=1$, $\nu(Q)=-n$ and $\nu(U)=0$.  The identity $Q^2-\kappa q^2=X-\kappa x-U^3+\kappa u^3$ has right side regular along $D_{-2}$, so the residue of $Q/q$ is a square root $\gamma$ of $\kappa$; it lies in $k(\hat q,u)$ and is algebraic over $k$, hence $\gamma\in k^*$.  Consequently $\nu(Q+\gamma q)=-n$ and $\nu(Q-\gamma q)\geq n$.  The transition formula makes $Q-\gamma q$ a Laurent polynomial in $x$ over $k[\hat q,u]$, and the order bound gives
		\begin{equation}\label{mbc:moduli:q-correction}
			Q-\gamma q=x^nW_1(x,\hat q,u),\qquad W_1\in k[x,\hat q,u].
		\end{equation}
		
		We claim $W_1=0$.  Suppose not.  Give $q,u$ weights $3,2$ over $K$, and extend the weighted degree to rational functions by subtraction.  Then $x$ has degree six with highest part $q^2+u^3$, and since $\deg A_{\mathbf c}<n$, the transition gives
		\[
		\deg(\hat q-q)\leq-6,\qquad\deg\bigl((x-\hat q^2-u^3)-f_+\bigr)\leq-3.
		\]
		Rewrite $W_1$ as $\widetilde W(g,\hat q,u)=W_1(g+\hat q^2+u^3,\hat q,u)$, giving $g,\hat q,u$ weights $0,3,2$; if $\widetilde W$ has degree $\mathfrak d$, then substituting $g=x-\hat q^2-u^3$ preserves the highest part,
		\[
		W_1(x,\hat q,u)_{\rm top}=\widetilde W_{\mathfrak d}(f_+,q,u)\neq0,
		\]
		because every correction in the preceding inequalities lowers degree, and the coefficient polynomials in $g$ remain nonzero at $g=f_+$, which is transcendental over $k$.  Equation \eqref{mbc:moduli:q-correction} now gives
		\[
		\deg(Q-\gamma q)=6n+\mathfrak d>3,\qquad Q_{\rm top}=(q^2+u^3)^n\widetilde W_{\mathfrak d}(f_+,q,u).
		\]
		Since $Q$ is a coordinate over $K$, there is a nonzero $K$-LND of $K[q,u]$ killing $Q$: transport the derivation killing $Q$ and sending a complementary coordinate to one.  Its leading form for the weighted degree is a nonzero homogeneous LND killing $Q_{\rm top}$ (see Lemma~\ref{mbc:lem:leading}); since $Q_{\rm top}$ is divisible by $q^2+u^3$ and the kernel of this LND is factorially closed, it also kills $q^2+u^3$.  That is impossible: exponentiating would give polynomials $p(t),\varrho(t)$ over $\Frac(K[q,u])$ with $p(t)^2+\varrho(t)^3=q^2+u^3$, and Lemma~\ref{mbc:lem:cusp}, applied with $n=1$, $a(t)=1$, $d(t)=p(t)$ and $u(t)=\varrho(t)$, shows that both are constant, forcing the derivation to kill $q$ and $u$.  Thus $W_1=0$ and $Q=\gamma q$.
		
		After normalizing the scalar maps on $f_+$ and $q$, the chart isomorphism is a polynomial automorphism in $u$ over $k[f_+,q]$; its degree in $u$ times that of its inverse is one, and its linear coefficient is a unit of $k[f_+,q]$.  Thus $U=\delta u+B(f_+,q)$ with $\delta\in k^*$ and $B\in k[f_+,q]$.  Set $g=f_++q^2=x-u^3$ and expand $B(f_+,q)=\sum_jq^jB_j(g)$.  Each nonzero $B_j(g)$ has order zero along $D_{-2}$, since its residue is the nonzero polynomial $B_j(-u^3)$, so the nonzero terms have distinct orders $-nj$, and regularity of $U$ forces $B=B(g)$.  Taking the residue of $X$ in \eqref{mbc:moduli:chart-identity} gives $(\delta u+B(-u^3))^3=\kappa u^3$.  The polynomial being cubed has degree one and zero constant term; comparing its degree-one term with the terms of degree divisible by three gives $B=0$ and $\delta^3=\kappa$.  Hence
		\[
		X=\kappa x,\qquad Q=\gamma q,\qquad U=\delta u,\qquad\gamma^2=\delta^3=\kappa.
		\]
		Finally, the pullback of the coordinate $\hat q_{\mathbf d}$ of the target's second chart is regular at the generic point of $D_{-2}$ and equals
		\[
		\gamma \hat q+\frac{2A_{\mathbf d}(\kappa x)}{(\kappa x)^n}-\gamma\frac{2A_{\mathbf c}(x)}{x^n}.
		\]
		Since $A_{\mathbf c}$ and $A_{\mathbf d}$ have degree less than $n$, every monomial in this expression other than $\gamma\hat q$ has negative exponent, so these terms must cancel: $\kappa^{-n}A_{\mathbf d}(\kappa x)=\gamma A_{\mathbf c}(x)$.  Comparing the constant and linear coefficients, which are one for both polynomials, gives $\kappa^{-n}=\kappa^{1-n}=\gamma$, hence $\kappa=\gamma=1$.  Thus $A_{\mathbf d}=A_{\mathbf c}$, so $\mathbf c=\mathbf d$, and $\delta^3=1$.  Conversely, equal coefficient vectors give identical marked threefolds.
	\end{proof}
	
	\begin{proof}[Proof of Theorem~\ref{mbc:moduli:theorem}]
		Each $B_{\mathbf c,\rho}$ is an instance of the construction of Section~\ref{mbc:section}, so Theorem~\ref{mbc:thm:main} gives smoothness, dimension $r+3$, the cylinder isomorphism and $\ML(B_{\mathbf c,\rho})=k[s_1,\ldots,s_r]$; Lemma~\ref{mbc:moduli:construction} gives the assertions about the universal family.  If $B_{\mathbf d,\rho}\cong B_{\mathbf c,\rho}$, then the marked threefolds are isomorphic (see Proposition~\ref{mbc:prop:marked-pair}), and therefore $\mathbf c=\mathbf d$ (see Lemma~\ref{mbc:moduli:pair-rigidity}).  Since $r\geq1$, no member is affine space.  The number $n-2$ of coefficient parameters is independent of $r$, so taking $r=N-3$ and $n=m+2$ gives the assertion in every dimension $N\geq4$ with any prescribed number $m$ of parameters.
	\end{proof}
	
	\begin{remark}[Comparison with the classification of the surfaces]
		\label{mbc:moduli:poloni}
		Poloni's classification of Danielewski hypersurfaces already distinguishes the surfaces $x^ny=z(z+2A_{\mathbf c}(x))$ in our family \cite[Def.5.1, Thm.6.1(1)]{Pol09}.  After the substitution $z\mapsto z-A_{\mathbf c}(x)$, these surfaces are $x^ny=z^2-A_{\mathbf c}(x)^2$, which are in his standard form, and his criterion gives nonzero constants $a,b,\epsilon$ and a polynomial $g(x)$ with
		\[
		(bz+g(x))^2-A_{\mathbf d}(ax)^2\equiv\epsilon\bigl(z^2-A_{\mathbf c}(x)^2\bigr)\pmod{x^n}.
		\]
		Comparing the coefficients of $z^2$ and $z$ gives $\epsilon=b^2$ and $g\equiv0$, and the constant coefficient at $x=0$ then gives $\epsilon=1$.  Since both $A$'s have constant coefficient one, their sum is a unit modulo $x^n$, so $A_{\mathbf d}(ax)\equiv A_{\mathbf c}(x)$ modulo $x^n$, and since both have degree less than $n$, this is an equality; the coefficient of $x$ gives $a=1$, so $A_{\mathbf d}=A_{\mathbf c}$ and hence $\mathbf c=\mathbf d$.  This does not replace Lemma~\ref{mbc:moduli:pair-rigidity}: an isomorphism of the modified varieties first recovers a threefold with an embedded plane, not an isomorphism of the surfaces, which is why the marked calculation is necessary.
	\end{remark}
	
	\subsection{Complements: affine-space fibrations and stable variables}
	\label{mbc:complements}
	In this section we return to two questions raised in the introduction, each of which asks whether an algebra that looks like a polynomial ring in some weaker sense must actually be one.  The first is the Dolgachev--Weisfeiler conjecture (Conjecture~\ref{conjintro:DW}), which asks whether every affine-space fibration, in the sense defined there, is Zariski locally trivial.  In low relative dimension, there is substantial positive evidence.  Beyond the results of Kambayashi--Miyanishi and Sathaye recalled in Section~\ref{subsec:intro-cultural-context}, Kambayashi and Wright showed that flat families of affine lines are affine-line bundles \cite{KambayashiWright1985FlatFamilies}, and Asanuma and Bhatwadekar analyzed the structure of $\mathbb A^2$-fibrations over one-dimensional noetherian domains \cite{AsanumaBhatwadekar1997Structure};\footnote{The second named author aimed in \cite{Dubouloz2017A2Fibrations} to show that ${\mathbb A}^2$-fibrations between affine spaces are trivial ${\mathbb A}^2$-bundles, but this text has a subtle error.  Indeed, Lemma 3 of this paper asserts that an étale locally trivial ${\mathbb A}^n$-bundle $\pi: V \to X$ over a scheme $X$ is an affine-linear bundle if and only if there exists a locally free sheaf $E$ of rank $n$ on $X$ such that $\Omega^1_{V/X} \cong \pi^*E^{\vee}$.  If such a locally free sheaf $E$ exists, then $\pi: V \to X$ is a torsor under the rank $n$ vector bundle $p: E = \Spec(\Sym E^{\vee}) \to X$ on $X$.  Roughly speaking, the proof of this lemma attempts to apply the Bass--Connell--Wright theorem \cite{BassConnellWright1977LocallyPolynomial} over a base that need not be affine, where that theorem does not apply.} Bhatwadekar and Dutta survey the subject as it stood in the early 1990s \cite{BhatwadekarDutta1994AffineFibrations}; see also \cite{DF10,Dut15,Dut26,GMM21}.
	
	The counterexamples constructed above have relative dimension three.  Theorem~\ref{mbc:thm:main}\ref{item:main-DW} already produces them in every total dimension at least four, and by combining it with Theorem~\ref{mbc:moduli:theorem}, we obtain them in families.  The failure of local triviality is proved in \cite[Cor.7.1, p.27]{Ope26} by a different route: a finitely presented locally polynomial algebra is the symmetric algebra of a projective module \cite[Thm.3(a)]{BCW76}, which is free over a polynomial base by the Quillen--Suslin theorem \cite{Quillen1976ProjectiveModules,Suslin1976ProjectiveModules}, and this would contradict the computed Makar-Limanov invariant.  The argument via kernel containment used here also locates the failure, on the divisor $\rho=0$.
	
	\begin{corollary}\label{mbc:cor:DW-moduli}
		Suppose $m\geq1$ and $N\geq4$; put $r=N-3$, fix positive integers $a_1,\ldots,a_r$, and put $\rho=\prod_is_i^{a_i}$, where $s_1,\ldots,s_r$ are the coordinates on $\mathbb A^r$.  There is a smooth, surjective, affine morphism
		\[
		\pi\colon\mathcal Y\longrightarrow\mathbb A^m_k\times\mathbb A^r_k
		\]
		with every residue-field fiber isomorphic to affine three-space, whose restrictions $Y_{\mathbf c,\rho}$ over the slices $\{\mathbf c\}\times\mathbb A^r$ are pairwise nonisomorphic smooth affine $N$-folds with $Y_{\mathbf c,\rho}\times\mathbb A^1\cong\mathbb A^{N+1}$.  The morphism $\pi$, and each of its restrictions $Y_{\mathbf c,\rho}\to\mathbb A^r$, is Zariski locally trivial near a point if and only if $\rho$ does not vanish there.  Thus, in each total dimension $N\geq4$, counterexamples to the Dolgachev--Weisfeiler conjecture occur in algebraic families of arbitrarily large dimension, with pairwise nonisomorphic total spaces.
	\end{corollary}
	
	\begin{proof}
		Take $n=m+2$ in Theorem~\ref{mbc:moduli:theorem}, which provides the smooth morphism, its fibers, the cylinder isomorphisms and the separation of parameters, together with a trivialization over $D(\rho)$, uniformly in $\mathbf c$.  For a fixed $\mathbf c$, the restriction is not locally trivial near any point where $\rho$ vanishes, by Theorem~\ref{mbc:thm:main}\ref{item:main-DW}.  If a Zariski trivialization of $\pi$ existed on an open set meeting $V(\rho)$, that intersection would contain a closed point $(\mathbf c,\mathbf s)$, and restricting the trivialization to the slice $\{\mathbf c\}\times\mathbb A^r$ would contradict the assertion for $Y_{\mathbf c,\rho}$.
	\end{proof}
	
	\begin{remark}
		Here $m$ counts the coefficient parameters, and it is independent of the total dimension $N$ of each member.  The universal space $\mathcal Y$ has dimension $m+N$, and its base has dimension $m+N-3$; each individual fibration has base $\mathbb A^{N-3}$ and relative dimension three, so the fourfold members have base $\mathbb A^1$.  The locus $\rho=0$ is a locus of failure of Zariski local triviality, not of smoothness or of the affine-space fiber condition.
	\end{remark}
	
	\begin{remark}[The universal total space]
		\label{mbc:rem:moduli-universal-total}
		The uniform cylinder isomorphism of Theorem~\ref{mbc:moduli:theorem} gives $\mathcal Y\times\mathbb A^1\cong\mathbb A^{m+N+1}$ over the base.  In particular, $\mathcal Y$ is $\mathbb A^1$-contractible: if $\phi$ denotes this isomorphism and $i(y)=(y,0)$, then $(y,t)\mapsto\mathrm{pr}_{\mathcal Y}\bigl(\phi^{-1}(t\,\phi(i(y)))\bigr)$ joins a constant map to the identity.  Independently of this isomorphism, Proposition~\ref{prop:modification-homotopy}\ref{item:homotopy-several} over the coefficient base $\mathbb A^m$ gives $\mathcal Y\simeq\mathbb A^m$, by the uniform checks in Remark~\ref{rem:modification-homotopy-families}.  We do not know whether $\mathcal Y\cong\mathbb A^{m+N}$.
		
		Kernel containment does not hold for the universal algebra, and so our methods say nothing about its Makar-Limanov invariant.  Let $\mathcal B=\OO(\mathcal Y)$, and let $\mathcal S\subset\mathcal B$ be the universal first modification.  In the coordinates of \eqref{mbc:moduli:equation}, with the $c_j$ treated as variables, there is a nonzero LND $D$ of $\mathcal B$ with
		\[
		D(c_{n-1})=-x,\qquad D(\sigma)=\frac{\rho^2J}2,\qquad D(F)=-\sigma J,
		\]
		killing $s_1,\ldots,s_r$, $u$, $J$ and the other $c_j$.  Indeed, $D(x)=0$, $D(\alpha_{\mathbf c}(x))=-x^n/2$ (the parameter $c_{n-1}$ enters $\alpha_{\mathbf c}$ only through the term $c_{n-1}x^{n-1}/2$), and $D(H_{\mathbf c,\rho})=0$; moreover $D^2(c_{n-1})=D^2(\sigma)=D^3(F)=0$, which proves local nilpotence.  But $J$ lies in $\ker D$ and not in $\mathcal S$: its numerator has residue $-4$ on $D_{-2}$, so $\ord_{s_i}(J)=-2a_i$.  Thus this action moves the coefficient fibers, and Proposition~\ref{mbc:prop:invariants} cannot be applied to the total algebra.
	\end{remark}
	
	\subsubsection*{The stable variable conjecture}
	A polynomial $f\in k[x_1,\ldots,x_\ell]$ is a \emph{coordinate} if there are polynomials $f_2,\ldots,f_\ell$ with $k[x_1,\ldots,x_\ell]=k[f,f_2,\ldots,f_\ell]$, and it is a \emph{stable coordinate} if it becomes a coordinate after adjoining finitely many variables.  The stable variable conjecture asserts that every stable coordinate is already a coordinate.  In the form where a single variable is adjoined, it was posed by Shpilrain and Yu, who related it to the cancellation conjecture and to the embedding conjecture of Abhyankar and Sathaye, and proved it for polynomials in two and three variables \cite[Conj.3 and Prop.1.1]{ShpilrainYu2002}.  Makar-Limanov, van Rossum, Shpilrain and Yu later named it the ``stable coordinate conjecture'' and showed that, for each number of variables, it implies the cancellation conjecture \cite[p.342 and Thm.1.2]{MRSY04}.  Kaliman's theorem that polynomials with general fibers isomorphic to $k^2$ are coordinates \cite{Kaliman2002Variables} is a related positive result.  Since our varieties are hypersurfaces that violate cancellation, that implication already shows that the conjecture fails; the following corollary makes the counterexamples explicit.
	
	\begin{corollary}\label{mbc:cor:stable-variable}
		Suppose $k$ is a field of characteristic zero, $N\geq4$ and $m\geq1$.  There is a polynomial $f\in k[c_2,\ldots,c_{m+1},x_1,\ldots,x_{N+1}]$ such that every specialization $f_{\mathbf c}$ at $\mathbf c\in k^m$ is a noncoordinate of $k[x_1,\ldots,x_{N+1}]$ that becomes a coordinate after adjoining one variable.  The quotient rings $k[x_1,\ldots,x_{N+1}]/\langle f_{\mathbf c}\rangle$ are not polynomial rings and are pairwise nonisomorphic, even after extending the ground field.  In particular, these give counterexamples to the stable variable conjecture in every number of variables at least five, in families with arbitrarily many independent parameters.
	\end{corollary}
	
	\begin{proof}
		Take $r=N-3$, $n=m+2$ and $\rho=s_1\cdots s_r$ in Theorem~\ref{mbc:moduli:theorem}, and let $\mathcal B$ be the algebra \eqref{mbc:moduli:equation} with the coefficients treated as variables.  The uniform cylinder isomorphism, which is defined over the rational coefficient ring (see Lemma~\ref{mbc:moduli:construction}), gives an isomorphism $\phi\colon\mathcal B[w]\to k[c_2,\ldots,c_{m+1}][x_1,\ldots,x_{N+1}]$ over $k[c_2,\ldots,c_{m+1}]$; put $f=\phi(w)$.  Specialization gives $k[x_1,\ldots,x_{N+1}]/\langle f_{\mathbf c}\rangle\cong B_{\mathbf c,\rho}$, which is not a polynomial ring by Theorem~\ref{mbc:moduli:theorem}; since the quotient by a coordinate is a polynomial ring, $f_{\mathbf c}$ is not a coordinate.
		
		Now adjoin another variable $v$.  Renaming the stabilizing variable in $B_{\mathbf c,\rho}[w]\cong k^{[N+1]}$ gives $B_{\mathbf c,\rho}[v]\cong k^{[N+1]}$, and consequently
		\[
		k[x_1,\ldots,x_{N+1},v]\cong B_{\mathbf c,\rho}[w,v]=B_{\mathbf c,\rho}[v][w]\cong k[z_1,\ldots,z_{N+1},w],
		\]
		with $f_{\mathbf c}$ corresponding to $w$; so $f_{\mathbf c}$ becomes a coordinate after one variable is adjoined.  Finally, Theorem~\ref{mbc:moduli:theorem}, applied over any extension of $k$, distinguishes the quotient rings for distinct coefficient vectors, and an ambient automorphism carrying one hypersurface to another would induce an isomorphism of these quotients.
	\end{proof}
	
	\begin{remark}[The Abhyankar--Sathaye conjecture]
		The Abhyankar--Sathaye conjecture \cite[\S 4]{Kraft1996} asserts that a polynomial $g\in k[x_1,\ldots,x_\ell]$ whose quotient ring is $k^{[\ell-1]}$ is a coordinate.  A counterexample to the stable variable conjecture is therefore a counterexample to Abhyankar--Sathaye only if its quotient is a polynomial ring.  The polynomials of Corollary~\ref{mbc:cor:stable-variable} do not have this property: for every $a\in k$,
		\[
		k[x_1,\ldots,x_{N+1}]/\langle f_{\mathbf c}-a\rangle\cong B_{\mathbf c,\rho},
		\]
		since $f_{\mathbf c}$ corresponds to the cylinder variable $w$.  Thus the stable-variable counterexamples constructed here are not themselves counterexamples to Abhyankar--Sathaye.
	\end{remark}
	
	\subsection{Future directions}
	\label{subsec:open-questions}
	We close this section by collecting some questions that the results above leave open, and some directions they suggest, beginning with the one that the title of this paper might seem to promise.
	
	\subsubsection*{Cancellation in dimension three}
	The counterexamples of Theorem~\ref{mbc:moduli:theorem} have dimension at least four.  Over a field of characteristic zero, it remains open whether a smooth affine threefold $X$ with $X\times\mathbb A^1\cong\mathbb A^4$ must be isomorphic to $\mathbb A^3$; in positive characteristic, by contrast, Gupta's counterexamples already occur in dimension three (see Section~\ref{subsec:intro-cultural-context}).  The method of this paper cannot reach dimension three.  Our varieties are affine-space fibrations of relative dimension three over a base of dimension at least one, and in dimension three the same construction would produce an $\mathbb A^2$-fibration over the affine line.  In characteristic zero, such fibrations are trivial: by Sathaye's theorem, they are polynomial rings locally at every point of the base \cite{Sathaye1983PolynomialRingDVR}, and a finitely presented locally polynomial algebra is the symmetric algebra of a projective module \cite{BassConnellWright1977LocallyPolynomial}, which over $k[t]$ is free.
	
	What remains is what has been there all along: the Russell cubic and the other Koras--Russell threefolds.  These are not isomorphic to $\mathbb A^3$, as recalled in Section~\ref{subsec:intro-cultural-context}, but it is not known whether they are stably isomorphic to affine space.  They do pass the homotopical test that any such variety must pass: Dubouloz and Fasel showed that the Koras--Russell threefolds of the first kind are contractible in Morel--Voevodsky motivic homotopy theory \cite{DuboulozFasel2018Contractible}.  The cylinders over all Koras--Russell threefolds of the first kind have trivial Makar-Limanov invariant \cite{Dubouloz2009RussellCylinder}, \cite[Cor.~4]{Dubouloz2011AffineOpenSubsets}, and for the threefolds $x+x^2y+z^2+t^e=0$ with $e$ odd they are even flexible (Theorem~\ref{thm:russell-cylinder-flexible}).  A natural next step is to decide whether the cylinders over all Koras--Russell threefolds of the first kind are flexible.  Either answer would be informative.  Since $\mathbb A^4$ is flexible, a Koras--Russell threefold $X$ whose cylinder is not flexible satisfies $X\times\mathbb A^1\not\cong\mathbb A^4$.  By contrast, a Koras--Russell threefold whose cylinder is flexible remains a potential counterexample to cancellation in dimension three over fields of characteristic zero: if its cylinder were isomorphic to $\mathbb A^4$, it would be a counterexample.  For such threefolds, the results of Section~\ref{subsec:flexibility} show that the classical invariants built from additive group actions cannot decide the question; new tools are needed.
	
	\subsubsection*{Asanuma varieties and rectification}
	Asanuma's question, whether the varieties $X_{\iota,d}$ attached to non-rectifiable embeddings are themselves affine spaces, also remains open.  Theorems~\ref{thm:general-embedding-ML} and~\ref{thm:general-embedding-flexible} show that the classical invariants cannot distinguish them from affine space once the codimension is at least two.  As noted in Remark~\ref{remintro:trivial-ML}, several of Shastri's embeddings become rectifiable over $\mathbb C$, so the corresponding complex Asanuma varieties are affine spaces; over $\mathbb R$, the knotted embeddings are not rectifiable, and the question becomes whether the resulting real varieties are nontrivial forms of affine space.  For Shastri's trefoil, the real points of the Asanuma variety are diffeomorphic to $\mathbb R^4$, and the variety becomes affine space over $\mathbb C$, so any invariant that could detect its nontriviality must be sensitive to the ground field.  More broadly, the relationship between rectifiability and the structure of Asanuma varieties is not understood in either direction: the product of Shastri's trefoil embedding with the identity of $\mathbb A^n$ is not rectifiable over $\mathbb R$, but its Asanuma varieties are affine spaces (Remark~\ref{rem:asanuma-stabilized}).  We will return to these questions elsewhere.
	
	\subsubsection*{Other modifications}
	The handle interpretation of Proposition~\ref{prop:modification-homotopy} suggests a systematic way to vary the construction of Section~\ref{mbc:section}.  In that language, the first modification attaches handles: it replaces the special fiber by a smooth variety $E$ with nontrivial homotopy type, so that the total space becomes $\mathbb P^1\wedge E$.  The second modification is centered on a contractible subvariety $C\subset E$ and replaces $E$ by an affine-space bundle over $C$; the total space becomes $\mathbb P^1\wedge C$, and the handles are cancelled.  There are three choices to make: the intermediate variety $E$, which determines the handles; the center $C$, which plays the role of the attaching region; and the parameter divisor.  Homotopy theory constrains only the first two up to motivic equivalence.  Whether the classical invariants see the result depends instead on how $C$ sits in $E$: when $C$ is a hypersurface in $E$ that no nontrivial additive group action on $E$ preserves, the modification is rigid in the sense of Proposition~\ref{prop:rigid-modifications}; when $C$ has codimension at least two in $E$, the mechanism of Proposition~\ref{prop:codim-two-centers} suggests that functions with poles along the divisor will be invariant under suitable additive group actions, and that the classical invariants will be blind.  Two further constructions, with the same orders $s_1^3$ and $s_1^2$ as the example of \cite{Ope26}, illustrate both possibilities.
	
	The first cancels two handles at once.  The surface $D_a=\{x^2(x-1)^2y=z(z+1)\}$ is covered by two affine planes, the complements of $\{x\in\{0,1\},\ z=-1\}$ and of $\{x\in\{0,1\},\ z=0\}$, which meet in $(\mathbb A^1\setminus\{0,1\})\times\mathbb A^1$, so $D_a$ is motivically equivalent to $\mathbb P^1\vee\mathbb P^1$.  Modifying $\mathbb A^4$ along $(s_1^3,x^2(x-1)^2y-z(z+1))$ relative to $s_1^3$ produces a variety with the motivic homotopy type of $S^{4,2}\vee S^{4,2}$, whose special fiber is $D_a\times\mathbb A^1$.  A single embedded plane in this cylinder, given by the same kind of formula as \eqref{mbc:geom-plane-parametrisation}, serves as the second center, and modifying relative to $s_1^2$ cancels both handles.  The plane is a hypersurface in the special fiber, and it meets the boundary divisor $\{x=0,z=0\}$ in the cusp $\sigma^2+u^3=0$, as before.  The result is a smooth affine-space fibration over $\mathbb A^1_{s_1}$ whose cylinder is $\mathbb A^5$ and whose Makar-Limanov invariant is $k[s_1]$; it is not isomorphic, even after extending the ground field, to a member of the four-dimensional families of Section~\ref{mbc:section}.  Homotopically, these are the same two handles as those of the member of the families of Section~\ref{mbc:section} built from $xy=z\psi(z)$ with $\psi$ of degree two, whose first modification also has the motivic homotopy type of $S^{4,2}\vee S^{4,2}$.  The difference is in the attaching geometry: there, the boundary of the surface lies over the single point $x=0$ and the plane meets only one boundary component, whereas here the boundary lies over two points and the plane meets a component over each.  This difference is invisible to Proposition~\ref{prop:modification-homotopy}, but it is what distinguishes the fourfold from the earlier examples.
	
	The second keeps a single handle but changes the attaching region.  The fourfold $D_{2,2}=\{x_1^2y_1+x_2^2y_2=z(z+1)\}$ replaces the Danielewski surface; modifying $\mathbb A^6$ relative to $s_1^3$ makes the special fiber $D_{2,2}\times\mathbb A^1$, and the second center, taken relative to $s_1^2$, is an affine three-space in it.  This center has codimension two in the special fiber.  The result is again a smooth affine-space fibration, now over $\mathbb A^1_{s_1}$ with fibers $\mathbb A^5$, which is $\mathbb A^1$-contractible and whose cylinder is $\mathbb A^7$, but it is flexible; in particular, its Makar-Limanov invariant is trivial, and we do not know whether it is isomorphic to $\mathbb A^6$.  From the point of view of handles, the cancellation is as complete as in the fourfold, and the difference between the two examples lies entirely in the codimension of the attaching region.
	
	The proofs of these assertions follow those of Sections~\ref{mbc:section} and~\ref{mbc:ML-section}, but they are more involved.  For the fourfold, the Picard group of $D_a$ has rank two and the plane meets two components of the boundary, over $x=0$ and over $x=1$, so the principalization of the center and the rigidity argument must be redone; for the sixfold, flexibility requires a further change of variables and an explicit family of additive group actions.  Both constructions presumably also fit into families with moduli, as in Section~\ref{mbc:moduli:section}.  We will give the details elsewhere.
	
	Further choices include an affine line rather than an affine plane as the second center, or replacing an Asanuma parameter $s^d$ by a polynomial with several roots or a monomial in several variables.  Generalized Danielewski surfaces $q(x)y=P(z)$ provide another source of intermediate surfaces \cite{BianchiVeloso2017Danielewski,Saha2025GeneralisedDanielewski}.  These choices still require checking the geometric hypotheses, but the two examples above show that the construction of potential examples is robust.  The harder question is to find invariants that distinguish the resulting varieties from affine space, particularly when additive group actions do not.
	
	\subsubsection*{Automorphism groups and other invariants}
	Proposition~\ref{mbc:prop:SAut} describes the special automorphism group of $\Spec B_\rho$ in terms of the locally nilpotent derivations of the first modification $S_\rho$ that kill each base coordinate $s_i$, but it does not describe those derivations.  We know many of them: the cleared coordinate translations and the derivations used to show that $\DK(B_\rho)=S_\rho$ (Proposition~\ref{mbc:prop:invariants}).  Over the locus $\rho\neq0$, such a derivation is a family of additive group actions on affine three-space, and the question is which of these families extend across the degenerate fibers, where the fiber is the cylinder over a Danielewski surface.  Can one give a complete description of the $k[s_1,\ldots,s_r]$-linear LNDs of $S_\rho$, in the spirit of Makar-Limanov's description of the automorphisms of the surfaces $x^ny=P(z)$ \cite{MakarLimanov2001SurfaceAutomorphisms}, and hence of $\SAut(\Spec B_\rho)$?  What are the full automorphism groups of $\Spec S_\rho$ and $\Spec B_\rho$?  Since the cylinder over every $\Spec B_\rho$ is an affine space, such descriptions would give invariants that disappear after a single stabilization, and so would measure precisely what the cancellation counterexamples remember.
	
	Beyond the invariants built from additive group actions, we have computed a number of other invariants of the Asanuma varieties, including substantial Lie algebra cohomology calculations; these will appear separately.  The motivic point of view sketched after Theorem~\ref{thmintro:nontrivial-ML}, in which affine modifications play the role of cell and handle attachments, may help to organize existing examples, to produce new ones, and to formulate necessary conditions for $\mathbb A^1$-contractibility, though, as in geometric topology, it does not by itself distinguish a variety from affine space.
	
	\section{The history, verification, and cost of the investigation}
	\label{sec:cohomology-computation-history}
	The introduction closed by asking what information a paper should provide to help readers judge it; this section is our attempt at an answer.  This text sits at the juncture of computer calculation and LLM use, and necessarily grapples with the problems posed by each, while also surfacing new issues created by their juxtaposition.  Mathematicians have been interacting with computer calculation since the first computers were invented, so it seems natural to begin our interrogations here: how should a computer calculation be documented, and how does the use of such calculation affect the interpretation and reception of a solution?  There has been considerable discussion about these points, and mathematicians seem increasingly comfortable relying on certain kinds of computational apparatus.
	
	By contrast, the age of LLMs presents a new set of problems, which can be framed in terms of different kinds of cost.  On the one hand: there are various senses in which one may assign a price to an LLM interaction, so one may ask ``when does a problem cost too much''?  On the other: David Bessis introduces the notion of the ``theorem economy'', in which theorems themselves serve as a professional currency.  Bessis, capturing a fear expressed by many, argues that the rise of LLMs presages the fall of this system.\footnote{See David Bessis, {\em The fall of the theorem economy: how AI could destroy mathematics and barely touch it} \cite{BessisTheoremEconomy}, and his follow-up, {\em Beyond the theorem economy: right before the asteroid---and right after it} \cite{BessisBeyondTheoremEconomy}. Bessis is hardly nostalgic for a profession that distributes prestige and jobs on the perceived strength of theorems, but neither does he regard the prospect of its collapse with unmixed satisfaction: an unexpected proof could make the reputation of a mathematician to whom few had previously paid much attention.}
	
	While Bessis makes a prediction about the profession, it has also become common to hear a prescription: the professional system of mathematics must change.  Yet agreement that something must change need not imply agreement about what is wrong, still less about what ought to take its place.  It is this very appearance of agreement that makes it so easy to accept the conclusion without properly interrogating its hypotheses.  We agree that the system must change.  Our own suggestions, which we take up in Section~\ref{subsec:reimagining-theorem-economy}, concern what we ask a mathematical paper to record and what kinds of work we are prepared to recognize in print.  But before asking what will happen to the value of a theorem when proofs of certain kinds become cheap, we might ask what gave a theorem its value in the first place.
	
	One can imagine several futures for a given result: it may be {\em absorbed}, being incorporated into routine future mathematical infrastructure; it may {\em become obsolete}, e.g., when conceptual changes in mathematics render the result irrelevant; or it may generate {\em prestige collapse}, i.e., while the problem remains intelligible, after it is solved people simply stop caring.  We do not claim that this list of possible futures is complete in any sense.  It is hard to imagine that ``proving a theorem'' will retain the same bare value once proofs of certain kinds become cheap.\footnote{In some sense this is almost a tautology.  In the terms just introduced, theorems are routinely {\em absorbed}, becoming part of the infrastructure of later mathematics, and the solution of an old problem can be absorbed so thoroughly that it becomes textbook material.  To take one of many examples, the Quillen--Suslin theorem, which answered a question of Serre that had stood open for two decades \cite{Quillen1976ProjectiveModules,Suslin1976ProjectiveModules}, now appears in Lang's {\em Algebra}, by way of Vaserstein's simplification of Suslin's proof \cite[Ch.~XXI, Thm.~3.7, p.~850]{Lang2002Algebra}, and in this paper it is invoked in a line.  The bare value of a theorem has never been fixed.}  Nor was that value ever bare.  Solving a conjecture, even an old one, was never a guarantee that anyone would care: the conjecture had to be in the ``right'' area, and the solution had to use the ``right'' techniques; as with all notions of ``right,'' these are norms negotiated socially, often privately, within the mathematical community.  The difficulty with the economic metaphor is not that theorems never serve as currency; they certainly can.  But saying that they do tells us little about how a question like cancellation came to matter, whose judgment about its significance carried weight, or who had the time and resources to pursue it.  These are social and political questions about the organization of mathematical work, and they will not be settled by making theorems cheaper to produce.  Our own view is an optimistic one: that mathematics will continue, arguably more vibrantly than ever, with a vastly expanded scope.  That optimism comes with a condition, however: precisely because production is now so much easier, it must be more intentional than ever.
	
	We begin with some earlier disputes over computer-assisted mathematics, since the question of what one ought to check, and whose word one is prepared to take for the rest, did not begin with language models (Section~\ref{subsec:computational-verification}).  Our own calculation provides a case in point: rerunning the checks reproduced the same output; changing coordinates exposed the error in what we had inferred from it (Section~\ref{subsec:discarded-ML-history}).  In Section~\ref{subsec:costofcomputation} we ask what the investigation cost and how much of that cost we can recover from the record of our use of language models.
	
	In Section~\ref{subsec:mechanical} we ask what it means to call part of such work ``mechanical'', and how that label distributes credit.  Section~\ref{subsec:access} then turns to the profession itself: to the rewards attached to priority and difficulty, to the commercial framing of mathematics and the polarized responses it has provoked, to attribution and the preservation of mathematical knowledge, and to what these pressures mean for those beginning their careers.  Finally, Section~\ref{subsec:reimagining-theorem-economy} asks what all of this means for judgment, and for how we write and reward mathematics.
	
	\subsection{Tool use has never been neutral}
	\label{subsec:computational-verification}
	The history of computer-assisted mathematics is usually told as a story about trust.  It is equally a story about access, about the division of labor between people and machines, and about what the community chose to value in the result: tool use in mathematics has never been neutral.\footnote{Writing about radio and television in 1956, the philosopher G\"unther Anders, in {\em The obsolescence of the human}, anticipated the reply that everything depends on what we make of such technologies, on whether they are used for good or bad ends; he traced this optimistic argument back to the First Industrial Revolution, and called the assumption that we have freedom of use and power over technology an illusion \cite[p.~89]{Anders1956}.  The same point has more recently been made in the literature on educational technology, where new tools are often described as neutral.  In {\em Not ``just a tool'': a triadic model of technological non-neutrality}, Ellen Rose argues that technologies are non-neutral in three ways: they carry built-in biases that predispose certain uses; their widespread use gradually shapes values, beliefs and habits of mind; and their forms embed the preconceptions and interests of those who make them \cite[p.~19]{Rose2012}.  These ideas also bear on other parts of our argument.  For example, Mich\`ele Artigue, writing about computer algebra in mathematics education in {\em Learning mathematics in a CAS environment}, distinguishes the \emph{pragmatic} value of a technique (efficiency, cost, range of validity) from its \emph{epistemic} value (what it contributes to understanding the objects it involves) \cite{Artigue2002}; in these terms, the devaluation of the ``mechanical'' we will discuss in Section~\ref{subsec:mechanical} is a judgment that a technique has only pragmatic value.}  If anything, the question has become more fraught since the first version of this paper was circulated: positions on LLM use have hardened.  Some mathematicians now publicly declare themselves ``AI vegans'', while others refer dismissively to abstainers as ``AI-mish'', a label that borrows its condescension from caricatures of the Amish.  The vocabulary on both sides frames tool use as a matter of identity and purity rather than of practice.  We do not take either stance lightly, but the episodes below suggest that the questions they raise are not new, even if their scale is.
	
	\subsubsection*{Access, trust, and delegation}
	Although the tensions surrounding computation surface most prominently in the controversy over Appel and Haken's proof of the four-color theorem, for reasons of personal taste we begin the story almost a decade earlier with the work of Mark Mahowald.  Mahowald made substantial use of machine computation in his 1967 memoir {\em The Metastable Homotopy of $S^n$}, where he explicitly notes that ``the use of a large computer was important in this work''.  A companion paper with M.~D.~MacLaren was devoted to ``a machine calculation of a spectral sequence'', and Mahowald notes that Argonne National Laboratories supplied the machine time.  Miller and Ravenel later described this work as apparently the first mechanization of a problem in homological algebra, and certainly the first in algebraic topology; the resulting calculations fed directly into Mahowald's determination of metastable homotopy groups of spheres, and Mahowald and his collaborators continued to use machine calculations of Adams spectral sequences in subsequent work.  It bears emphasis that this was possible because a national laboratory provided machine time: from the outset, who could compute was a question of institutions and resources, not only of mathematical ideas.  The same is true of access more broadly: active seminars, large libraries, specialist collaborators, and powerful computers have always been geographically limited,\footnote{And while teleconferencing technologies allow a simulacrum of some of those experiences, we know of no one who would argue they are a substitute for direct human interaction.} and have consequently affected which questions mathematicians recognize as tractable (or intractable!).  The question of access persists today, in the form of access to proprietary software and to large-scale computing resources.\footnote{The first quotation is from \cite[p.~2]{Mahowald1967}; the second is the title of \cite{MahowaldMacLaren1967}.  For Haynes Miller and Douglas Ravenel's assessment, see {\em Mark Mahowald's work on the homotopy groups of spheres} \cite{MillerRavenel1993}; for a later example of machine calculation of Adams spectral sequences, see Edward Curtis, Paul Goerss, Mark Mahowald, and R.~James Milgram, {\em Calculations of unstable Adams $E_2$ terms for spheres} \cite{CurtisGoerssMahowaldMilgram1987}.}
	
	Who could compute was not the only question; there was also the question of what, and whom, to trust.  Quite independently of machines, computations in stable homotopy theory provided a striking reminder of the difficulty of deciding when a calculation should be trusted.  In the early 1970s, Oka and Toda claimed that a putative element $\gamma_1$ in the stable homotopy groups of spheres was trivial, while Thomas and Zahler claimed that it was not.  In lectures delivered while the dispute was unresolved, Adams described the situation as a contradiction and remarked that the appropriate response was to ``call in both parties to the dispute and audit their books,'' suspecting that somewhere an assertion had been accepted ``in too trusting and uncritical a fashion''.  Thomas and Zahler's conclusion that $\gamma_1\neq0$ was ultimately correct; Oka and Toda located the error in their original calculation and subsequently gave another proof of its nontriviality.  The disagreement persisted for more than a year, unusual enough that it was discussed in \emph{Science} and became the subject of a \emph{New York Times} editorial entitled ``Crisis in Mathematics''.  Zahler objected to the suggestion that the difficulty arose because the proofs were too long to check: theirs occupied only thirteen pages.  In his account, the more mundane problem was that only one mathematician outside the collaboration, J.~F.~Adams, had taken the trouble to verify its details independently.\footnote{Adams's remarks are in {\em Localisation and completion} \cite{AdamsLocalisationCompletion}.  The two sides of the dispute are represented by Emery Thomas and Raphael Zahler, {\em Nontriviality of the stable homotopy element $\gamma_1$} \cite{ThomasZahler1974}, and by Shichir\^o Oka and Hirosi Toda, {\em Non-triviality of an element in the stable homotopy groups of spheres} \cite{OkaToda1975}.  For the public discussion, see Gina Kolata, {\em Mathematical proofs: the genesis of reasonable doubt} \cite{Kolata1976}, the editorial \cite{NYTimesCrisis1976}, and Ravenel's account in \cite{RavenelComplexCobordism}; Zahler's reply is {\em Errors in mathematical proofs} \cite{Zahler1976}.}
	
	That episode had nothing to do with computers, but the same problem soon arose in a genuinely machine-assisted setting.  In 1990, Stanley Kochman published {\em Stable Homotopy Groups of Spheres: A Computer-Assisted Approach}, extending calculations of the $2$-primary stable stems through dimension $64$, with much of the procedure carried out by computer; five years later, Kochman and Mahowald published a paper whose stated purpose was, in part, to correct the computations in degrees $54$ through $64$.  Automation does not by itself prevent an erroneous calculation from entering the literature.\footnote{See \cite{Kochman1990} and Stanley Kochman and Mark Mahowald, {\em On the computation of stable stems} \cite{KochmanMahowald1995}.}
	
	The Appel--Haken result changed the scale of the problem: the four-color theorem presented a calculation too large for mathematicians to realistically check by hand.  Thomas Tymoczko's contemporary discussion identifies the resulting tension particularly well.\footnote{Surveyability was not a new concern in 1979.  As O.~Bradley Bassler argues in {\em The surveyability of mathematical proof: a historical perspective}, the issue has a long pedigree, reaching back at least to Descartes, and the four-color theorem gave it new impetus rather than introducing it; Bassler also distinguishes the \emph{local} surveyability of each step of a proof from its \emph{global} surveyability as a comprehensible whole \cite[pp.~99--100]{Bassler2006}.  We also take exception to parts of Tymoczko's account.  He is careful to leave to mathematicians the right to decide what is and what is not a theorem \cite[pp.~57--58]{Tymoczko1979}; his concern is with the concept of proof, which he treats as the guarantee of mathematical knowledge, and he argues that accepting the four-color theorem commits us to changing what ``proof'' means.  Our reservation is more basic: it is not clear to us that proof is, or ever has been, the central goal of mathematics.  Don Fallis, in {\em What do mathematicians want? Probabilistic proofs and the epistemic goals of mathematicians}, reaches a related conclusion from another direction: he argues that none of the epistemic goals currently attributed to mathematicians gives a satisfactory explanation of their rejection of probabilistic proofs in favor of deductive ones, and observes that understanding, though valued, is not something mathematicians require of a proof \cite{Fallis2002}.  The calculations, examples, frameworks, and reworkings discussed in this paper are not merely scaffolding for proofs, and an account of mathematics that measures it only through its proofs will miss much of what mathematicians actually do.  Nor do we mean to replace proof by ``understanding'' as the goal of mathematics: we doubt that the aims of mathematics can be reduced to any single one.}  In his view, a traditional proof is {\em surveyable}: competent mathematicians can in principle work through the argument and thereby verify it, however difficult or lengthy that process may be; the computer-assisted portion of the four-color proof broke this connection between deductive correctness and direct human access to the deduction.  Issues of trust resurfaced in the refereeing of Hales's computer-assisted proof of the Kepler conjecture: after an extraordinary effort, referees for the {\em Annals of Mathematics} reported that they had been unable to certify the correctness of the proof completely.  The paper was accepted in 2005, nearly seven years after its initial submission, and the {\em Annals} webpage still records this unusually long publication history and provides access to the accompanying computational resources.\footnote{See Thomas Tymoczko, {\em The four-color problem and its philosophical significance} \cite{Tymoczko1979}.  The referees' report is recounted by Thomas Hales in {\em Formal proof} \cite[p.~1378]{Hales2008FormalProof}; for the publication history, see \cite{AnnalsHalesKepler}.}
	
	These two episodes also show that what a community values in a machine-assisted result depends on how the work is divided between people and machines.  Appel and Haken split their proof into a discharging argument, which produces an unavoidable set of configurations and was checked by hand, and the reducibility of each configuration in that set, which was verified by computer.  Much of the subsequent debate, including Tymoczko's discussion of surveyability recalled above, turned on whether the second half deserved to be called a proof at all.  The reception of Hales's proof of the Kepler conjecture followed a similar pattern.  The proof combines a conceptual reduction to a finite, if enormous, optimization problem with extensive computer verification; after the refereeing difficulties recalled above, the community's eventual response was to formalize the whole argument, a project completed by Hales and his collaborators more than a decade later.  In both cases, the reception of the result turned on a judgment about which part of the work was ``mechanical'', and what that part was worth; we return to this point below.\footnote{The two halves of the four-color proof are Kenneth Appel and Wolfgang Haken, {\em Every planar map is four colorable. Part I: Discharging} \cite{AppelHaken1977}, and Kenneth Appel, Wolfgang Haken, and John Koch, {\em Part II: Reducibility} \cite{AppelHakenKoch1977}.  For the Kepler conjecture, see Thomas Hales, {\em A proof of the Kepler conjecture} \cite{Hales2005}, and Thomas Hales et al., {\em A formal proof of the Kepler conjecture} \cite{HalesEtAl2017}.  One response to such cases has been simply to enlarge the category: Jeremy Avigad sets a ``computational understanding'' alongside the conceptual kind \cite{Avigad2022}.  This resolves the difficulty in the way perhaps only a mathematician would, by definition, without interrogating what understanding entails in the first place.  Among mathematicians, discussions of understanding often treat William Thurston's {\em On proof and progress in mathematics} \cite{Thurston1994} as the last word, as though what understanding entails had not been examined at length, both outside mathematics and within it.  It has been, by many authors: outside mathematics, for instance, by Michael Polanyi \cite{Polanyi1966}, whose work we discuss in Section~\ref{subsec:mechanical}; and within it, in the philosophy of mathematical practice and in mathematics education, for instance by Don Fallis and by Keith Weber and Juan Pablo Mejia-Ramos \cite{Fallis2002,WeberMejiaRamos2011}.  Gila Hanna and Brendan Larvor, in {\em As Thurston says?}, criticize the practice of drawing general conclusions about mathematical practice from isolated quotations of famous mathematicians, and document how widely that particular paper has been used in this way \cite{HannaLarvor2020}.}
	
	\subsubsection*{What the history suggests}
	In the intervening years, mathematical practice has increasingly accepted computational arguments without making these tensions disappear.  While there is no universal standard for what the documentation of a computer-assisted proof must contain, the examples above suggest three requirements.  First, the {\em mathematical reduction} should remain surveyable: a paper should state exactly which assertions have been delegated to the computer and explain how and why the algorithms being executed establish them.  Second, computational artifacts should be sufficiently accessible for someone other than the authors to reconstruct the calculation; code, inputs, software information, and relevant outputs or certificates should be preserved, not least because retained computations can be used for purposes their authors did not foresee: in our own case, as recounted in the introduction, the programs written for an argument that failed were what made its replacement possible.  Third, whenever feasible, the central assertions should be checked through an independent implementation or a genuinely different mathematical route.  These requirements allow a computation to remain open to communal scrutiny, reconstruction, and replacement even when no individual mathematician inspects every step performed by the machine; access to code and data is therefore not just good housekeeping, but part of what makes a computation acceptable as mathematical evidence.
	
	The third requirement embodies a principle that Mahowald's students have distilled in various ways: Mike Hopkins describes it as trying to ``triangulate'' an answer, whereas Mark Behrens recalls that Mahowald advised him to ``arrive at the answer through two independent means''.  Simply reproducing a computation does not triangulate it: as Gonthier observed in discussing the four-color theorem, repeated runs of the same code give little protection against an error already present in the program.  In our own investigation, the check that mattered was of exactly this kind: rerunning our algorithm after a change of variables, as Dubouloz suggested, exposed a problem that rerunning the original checks had not resolved, and the old method collapsed.  We stress, however, that the requirements are themselves not neutral: they presuppose access to the relevant software and hardware, they reflect judgments about which steps deserve scrutiny, and, as the reception of the four-color theorem and the Kepler conjecture shows, they are bound up with decisions about what part of the work deserves credit.\footnote{Hopkins's description comes from private reminiscences with the first author; Behrens's recollection is in {\em Remembering Mark Mahowald, 1931--2013} \cite{MahowaldRemembranceUnabridged}; Georges Gonthier's observation is in {\em Formal proof---the four-color theorem} \cite{Gonthier2008}.}
	
	\subsection{Anatomy of a collapse}
	\label{subsec:discarded-ML-history}
	Section~\ref{subsec:process-orientation} tells the story of the investigation; here we record in more detail what the attempted Makar-Limanov computations actually did, and what happened once they collapsed.  Both versions of the computation were directed toward a conclusion that turned out to be false: that every locally nilpotent derivation of the Asanuma algebra attached to Shastri's trefoil fixes the modification parameter $s$ (for the notation, see the paragraph preceding Theorem~\ref{thmintro:trivial-ML}).  They used exact arithmetic throughout, but exact arithmetic in service of a false conclusion is not the same as a proof, and the difference is the subject of this subsection.
	
	\subsubsection*{The first version: filtrations and a surface lemma}
	\label{subsec:two-filtration-estimates}
	Gupta's analysis of the Asanuma varieties attached to the non-rectifiable Segre--Nagata embeddings ${\mathbb A}^1_k\to{\mathbb A}^2_k$ in positive characteristic constrains a locally nilpotent derivation by two filtrations, and then reduces, through a ``curve lemma'' and a treatment of finitely many cases that one might call specific to Danielewski-type equations, to a computation on a curve.  The version of the argument in the draft circulated on August 22 attempted to do the same, constraining a derivation both by its order along $s=0$ and by a degree in the embedding coordinates, and replacing the curve lemma by a surface version in two related directions.  On the one hand, there is an elliptic surface naturally attached to Shastri's embedding of the trefoil, which carries no nonzero locally nilpotent derivations.  On the other hand, there is a residual surface containing the Shastri line, which allows one to imitate Gupta's deformation argument.  The trouble was that the resulting computation was not quite finite: it reduced to finitely many ``normal forms'', which we believed, but could not prove, could all be eliminated.  These calculations generated many identities and candidate restrictions, but they did not justify a reduction of every locally nilpotent derivation to the homogeneous cases considered.  The material is retained in the historical archive; none of it is used as a hypothesis of the theorems in this paper.\footnote{See \cite[Lem.~3.2, Lem.~3.4]{Gupta2014}.}
	
	\subsubsection*{The second version: the fourteen-case calculation and its reuse}
	The version circulated (privately) on August 29 replaced the surface lemma by a more global and more computational argument.  It used a local-slice variable and compared the degrees of the $34$ monomials in an expanded hypersurface equation; exact linear-feasibility calculations enumerated the possible equalities among the largest degrees, leaving fourteen cases, and further programs tested polynomial substitutions and lower-degree cancellations in each.  Those checks did not prove that the accompanying argument covered every possible polynomial derivation.  In particular, the success message printed by the single script that ran all fourteen case checks in sequence was not a certificate of the claimed Makar-Limanov invariant, and rerunning the original checks could not have revealed this.  What did reveal it was triangulation, in the sense of Mahowald's advice recalled in Section~\ref{subsec:computational-verification}: rerunning the algorithm after a change of variables produced not an obstruction but a derivation moving $s$.
	
	The intended exclusion was therefore overturned, but the work was not without consequence.  Keeping the hypersurface identities, changes of coordinates, and explicit derivations is what made it possible to change the question from excluding an action to constructing one.  This is why these files belong to the history of the present results, rather than being treated either as a proof of the discarded assertion or as calculations with no mathematical consequence.  The elementary construction of a derivation moving $s$ that we now use is Lemma~\ref{lem:explicit-moving-s-derivation}, and its application gives Theorem~\ref{thm:general-embedding-ML}.
	
	\subsubsection*{After the collapse}
	As recounted in Section~\ref{subsec:process-orientation}, between September 5 and 7 the attempted proof gave way to a derivation moving $s$ and then to flexibility.  In retrospect, it helps to distinguish two questions.  The question that had organized our work since the summer was posed by a candidate: is the Asanuma variety of Shastri's trefoil an affine space?  We might instead have asked: can one build a stably polynomial variety so that the classical invariants distinguish it from affine space?  That distinction is clearer now than it was then.  What we knew in September was that the Makar-Limanov invariant would not settle the question we had asked.  We tried two rather different things next.
	
	The first was to look for finer invariants that might succeed where those built from additive group actions had failed, beginning with Lie algebra cohomology.  The natural object is the Lie algebra generated by the locally nilpotent derivations of a variety $X$, that is, the Lie algebra of the special automorphism group $\SAut_k(X)$, with coefficients in the ring of functions of $X$.  By September 11, Asok had shown that for affine $n$-space this cohomology is finite dimensional in each degree, and had computed it up to degree $n$: besides an exterior algebra pulled back from $\mathfrak{sl}_n$, there are classes coming from trace cocycles in Gelfand--Fuks cohomology.  In low degrees, the cohomology vanished both for the cylinder over the Russell cubic and for the Asanuma varieties attached to embeddings of $\mathbb A^1$ in $\mathbb A^3$, and the first potentially interesting case, in degree three, appeared to be related to the deformation theory of the ideal of the embedding.  Once again, the results were negative: in many cases, the Lie algebra cohomology ring fails to distinguish these varieties from affine space.  This thread expanded into a substantial project of its own, which we will report on elsewhere (see Section~\ref{subsec:open-questions}).
	
	The second thread was to write down an explicit isomorphism between the cylinder over the Russell cubic and affine four-space.  Taking for granted that the cylinder is an affine space, and that any two closed embeddings of a variety into an affine space of sufficiently large dimension are equivalent, a language model was set to sample triangular automorphisms over a finite field, lift them to characteristic zero, and ``hill climb'' toward a presentation that was evidently polynomial.  It ran for ten days and never converged.\footnote{For the equivalence of embeddings in large codimension, see \cite{Jelonek1987ExtensionEmbeddings,Kaliman1991ExtensionIsomorphisms,Srinivas1991EmbeddingDimension}.}
	
	The collapse also took away some of our momentum.  A hoped-for counterexample had become a question with no obvious next step, and the threads above were attempts to find one rather than the continuation of a plan.  It had been clear for some time that the relationship between rectifiability and the structure of Asanuma varieties is subtle: already on August 21, Asok had observed that the product of Shastri's trefoil embedding with the identity of $\mathbb A^n$ gives, for every $n\geq1$, an embedding $\mathbb A^{n+1}\hookrightarrow\mathbb A^{n+3}$ that is not rectifiable over $\mathbb R$, because the fundamental group of its complement is the nonabelian trefoil group, but whose Asanuma varieties are affine spaces (see Remark~\ref{rem:asanuma-stabilized}).  The later discovery that Shastri's trefoil embedding is itself rectifiable over $\mathbb C$ (see Remark~\ref{remintro:trivial-ML}) only sharpened this impression: the problem of distinguishing Asanuma varieties from affine space is considerably more subtle than we anticipated when we began.
	
	The release of OpenAI's preprint on October 6, described in Section~\ref{subsec:process-orientation}, reorganized these threads.  Its argument used the Derksen invariant, and a quick check showed that this approach does not apply to the Asanuma variety of Shastri's trefoil.  The same evening, Asok computed that the Makar-Limanov invariant of the OpenAI example is the polynomial ring in its base parameter, and observed that replacing that parameter by a monomial gives counterexamples to cancellation and to the Dolgachev--Weisfeiler conjecture in every dimension at least four.  The Lie algebra cohomology computations also applied, and we computed part of this cohomology for the OpenAI example as well.  The next morning, Dubouloz described the example as two successive affine modifications, the first centered on the cylinder over the quadric $xy=z(z+1)$ and the second on an affine plane embedded in that cylinder, and asked what roles the exponents of the two modifications and the choice of the second center play.  Section~\ref{mbc:section} is, in part, an answer to that question.\footnote{See \cite{Ope26}.}
	
	What is striking in retrospect is how many of the ingredients for the second question were already in hand.  We had considered replacing the modification parameter by a monomial in several variables, encountered a Danielewski cylinder in the trefoil calculation, and used the techniques of Section~\ref{mbc:ML-section} on the Asanuma varieties.  What we lacked was not technique but a reason to look: having framed the problem around particular candidates, we read the Danielewski cylinder as the place where our counterexample broke down, rather than as a place to start building one.  We cannot say whether we would have found the second modification on our own, and it is easy to be wise after the fact; but the framing of a problem evidently shaped what we were able to see.  The original questions remain open, and are arguably sharper than before; we return to them in Section~\ref{subsec:open-questions}.
	
	The programs and data produced along the way, including the generator certificate and the records of the discarded Makar-Limanov arguments, are available from the authors on request; they document the history recounted here but are not needed to verify any result in this paper.
	
	\subsubsection*{Literature consulted}
	The bibliography records more than the logical dependencies of the present proofs.  We have tried to retain sources consulted while exploring approaches that were later discarded, including work on locally nilpotent derivations of Danielewski surfaces, separable forms of $\mathbb G_m$-actions, and modified Makar-Limanov and Derksen invariants.\footnote{See, for instance, \cite{BianchiVeloso2017Danielewski,KorasRussell2013SeparableForms,GaifullinShafarevich2024ModifiedML}.}  The citations in the statements and proofs identify their mathematical dependencies.  This historical bibliography does not assert that every result in every consulted source was used.
	
	\subsection{LLM use and the cost of computation}
	\label{subsec:costofcomputation}
	This project made extensive use of language models through Codex, both to explore possible arguments and to organize exact calculations. The figures below cover only Asok's recorded use of Codex, not the model use of the collaboration as a whole. That use is part of the history of the investigation, so an account of its cost should include the unsuccessful branches and the work of revising conclusions, not only the calculations retained in the proofs.
	
	\subsubsection*{Role of the language models}
	Over the course of the project, the models were used for almost every kind of task short of deciding what to believe.  In the first phase, centered on Shastri's trefoil, they proposed changes of coordinates, compared possible applications of the results of Ferrand--Szpiro, Mohan Kumar, Eisenbud--Evans, Quillen--Suslin, and Gupta, wrote and revised computer algebra programs, and monitored long exact computations; this is the phase that produced the two generators.  Most of the later use went elsewhere: building and conjugating a large library of locally nilpotent derivations during the attempted Makar-Limanov computations, rerunning those computations after changes of variables, pushing the Lie algebra cohomology computations, the unsuccessful search for an explicit isomorphism between the cylinder over the Russell cubic and affine space, searching for rectifications of knotted embeddings, reworking the OpenAI example and its generalizations, searching the literature, assembling the bibliography, and drafting portions of the exposition.  Claude was also used in editing the manuscript.  All of this required subsequent human review.
	
	The process was not linear.  The first substantial calculation began with an incorrect transcription of Shastri's trefoil, with first coordinate \(\tau^3-\tau\) instead of \(\tau^3-3\tau\), and continued until it became apparent that the resulting embedding seemed to be rectifiable.  Other early branches attempted direct Quillen--Suslin completion, which never terminated, coefficient searches, and patching constructions whose intermediate expressions quickly ballooned in size.  These branches, like the later searches that never converged, are not part of the finished product, but their model usage is included in the accounting below.
	
	\subsubsection*{Token accounting and an API-price comparison}
	
	What follows is a single accounting of Asok's recorded use through 17 November 2026 at 16:30 Pacific time. It excludes the other authors' use, in particular Wendt and Wittich's work with Claude and ChatGPT on rectification. Within Asok's records, it includes the conversations and computations linked to the original task of 29 July, whether or not they led to results in this paper. It omits missing or unlinked conversations and all work after the cutoff. The total thus understates the collaboration's model use; it is not a measure of what it cost to prove the theorems that survived.
	
	\begin{center}
		\begin{tabular}{@{}lr@{}}
			\toprule
			Recorded token category & Tokens\\
			\midrule
			Input not reported as cached & 714,857,528\\
			Cached input & 15,447,808,512\\
			Output & 70,338,589\\
			\midrule
			Total & 16,233,004,629\\
			\bottomrule
		\end{tabular}
	\end{center}
	Of the total, $95.2\%$ is cached input, chiefly the repeated use of a long mathematical context; the output includes 37,856,455 reasoning tokens. To avoid counting the same work twice, we excluded usage copied into a new conversation when it branched from an earlier one. Some older review sessions preserve only cumulative totals. The reconstruction and the breakdown by task are available on request.
	
	For comparison, applying the standard short-context API prices recorded on 24 September 2026 to the entire volume gives approximately \$10,445 at GPT-5.6 Sol rates or \$26,113 at GPT-6 Astra rates.\footnote{The respective prices per million tokens were $(4,0.4,20)$ and $(10,1,50)$ dollars for uncached input, cached input, and output; see \cite{OpenAI2026APIPricingSeptember,OpenAI2026PromptCachingSeptember}.} These are two valuations of the same usage, not amounts paid: Asok used a ChatGPT Pro subscription provided free of charge by OpenAI. Pricing only the usage identified by model, at each model's own rate, gives a subtotal of about \$16,084; this leaves 1,616,200,919 review tokens unpriced. None of these comparisons includes request-specific adjustments, tool charges, or local computing costs. Even on these terms, this was an expensive way to arrive at results whose proofs can now be checked by hand: the accounting includes the arguments that failed and the searches that never converged.
	
	\subsubsection*{Costs not measured by tokens}
	Token charges are only one part of the cost of this work. Human mathematical judgment was required to choose the questions, recognize the original transcription error, reject false arguments, and decide which calculations deserved further work. The same applies to rewriting, verification, and the work of recovering the literature.
	
	Macaulay2, Singular, FLINT, and Python/SymPy consumed processor time, memory, temporary storage, and disk bandwidth, none of which appears in the token counts. Individual logs record some timings and resource measurements, but not enough for a reliable total of CPU-hours, peak memory across simultaneous jobs, or energy use.\footnote{See \cite{Macaulay2,Singular,Hart2010FLINT,MeurerEtAl2017SymPy,Python3}.}
	
	Preserving the calculations also costs time and storage, and a defensible carbon estimate would require data on remote inference and local hardware that these records do not contain. Subscription expenditure, API-price comparisons, hardware usage, and social cost are different quantities, and none measures the others.
	
	\subsection{What counts as mechanical?}\label{subsec:mechanical}
	This investigation delegated far more to computation than is customary, even by the standards of computer-assisted mathematics: a search that ran for the better part of two weeks, dozens of delegated agents, and hundreds of automated review processes.  That delegation was not autonomy: left to its own devices, the computation would usually end up cycling, and getting it back on track was accomplished only by human intervention.  It is natural to ask how such delegation should affect the way the resulting work is valued.  In current mathematical practice, the answer seems clear: whatever is perceived as {\em mechanical} is devalued.  We signal as much in our prose, with phrases like ``a routine verification'', ``a straightforward computation'', ``it is formal to show'', or ``left to the reader''; each marks a step as one that does not merit the reader's attention, and, implicitly, does not merit credit.  The rub is that it remains unclear what counts as mechanical, and the classification is itself a value judgment.  Our own prose is no exception: in the introduction, we wrote that proving the existence of a pair of generators of the Shastri ideal is ``straightforward''.  It is, for a reader who knows to pass from a codimension two local complete intersection to a rank two vector bundle by the Hartshorne--Serre correspondence, and then to invoke the Quillen--Suslin theorem; the word records our familiarity with that route, not an intrinsic feature of the problem.
	
	Nor is that judgment stable in time.  In the terms of our gloss on Bessis's theorem economy at the beginning of Section~\ref{sec:cohomology-computation-history}, a theorem that is {\em absorbed} into routine mathematical infrastructure is precisely one that has come to be regarded as mechanical: what once required insight becomes, in retrospect, something one ``just does''.  The debates around the four-color theorem recalled in Section~\ref{subsec:computational-verification} can be read in the same light: Tymoczko's surveyability is, among other things, an attempt to say which deductions remain the province of human judgment and which may be handed to a machine without loss.  Such boundaries are negotiated.
	
	The present work suggests that the boundary is even less clear than these debates assumed.  Consider the following episodes, each recounted above.
	\begin{itemize}[noitemsep,topsep=1pt]
		\item The search for an explicit pair of generators of the Shastri ideal was expected to be mechanical: an appeal to an algorithmic implementation of the Quillen--Suslin theorem.  It took the better part of two weeks, and its output strained the very meaning of ``explicit''.
		\item The fourteen-case enumeration was as mechanical as anything in the project, and its programs ran to completion; yet its success message certified nothing about the assertion it was meant to support (Section~\ref{subsec:discarded-ML-history}).
		\item The step one would most readily call insight---Dubouloz's suggestion to change variables---was, in practice, an instruction to rerun the machine differently, and what it produced was a derivation that moves $s$.
		\item Once that derivation was in hand, the resulting proofs became elementary: Theorem~\ref{thm:general-embedding-ML} now has a proof that a reader might well describe as formal.
	\end{itemize}
	In each case, whether a step was ``mechanical'' could only be decided after the fact, and the decision depended on knowledge that the word itself conceals.  When we write ``it is formal to show'', we are frequently unaware of the tacit knowledge required to make that assertion: which reduction to make, which presentation to choose, which change of variables renders a calculation tractable.\footnote{The notion of tacit knowledge goes back to Michael Polanyi; the starting point of his {\em The tacit dimension} is ``the fact that we can know more than we can tell'' \cite[p.~4]{Polanyi1966}.  Several of his observations bear directly on the present discussion: a mathematical theory ``can be learned only by practicing its application'' \cite[p.~17]{Polanyi1966}; the ideal of a mathematical theory that would eliminate all tacit knowing is, he argues, self-contradictory \cite[p.~20]{Polanyi1966}; and his reading of Plato's {\em Meno} locates tacit knowledge in the very act of recognizing a good problem \cite[pp.~21--23]{Polanyi1966}.  The mathematics education literature has studied such questions empirically.  In {\em Why and how mathematicians read proofs}, Keith Weber and Juan Pablo Mejia-Ramos found that research mathematicians reading published proofs rely on the authority of other readers, on line-by-line checking, and on ``zooming out'' to the methods a proof applies, rather than on its individual inferences \cite{WeberMejiaRamos2011}.  As they note, even what counts as the object of research on proof is contested in that literature, as Nicolas Balacheff has argued \cite{Balacheff2002}.}  Historians of mathematics have observed that large-scale enterprises which appear at first to push tacit knowledge back, from Bourbaki's {\em \'El\'ements de math\'ematique} to automated theorem proving, on closer inspection ``carry in fact their own heavy collection of tacit mathematical practice''.  Our experience bears this out: delegation lowered the perceived cost of the explicit steps, but recognizing when the computation had stalled, and knowing how to get it back on track, was tacit knowledge of exactly this kind.  The judgment that something is mechanical is, in this sense, a statement about the speaker's training and community as much as about the mathematics.\footnote{On both points, see Tom Archibald, Jeanne Peiffer, and Norbert Schappacher, {\em Explicit versus tacit knowledge in mathematics} \cite[pp.~132--133]{ArchibaldPeifferSchappacher2012}.}
	
	Why does this matter now?  Language models lower certain perceived costs of work regarded as mechanical, while raising others, some of which are sublimated into the cloud and pushed out of sight, as we discuss in Section~\ref{subsec:access}.  If mathematical value has been assigned to whatever is {\em not} mechanical, then the boundary between the two becomes the place where disputes about value will be fought.  This dynamic is not new.  Writing in 1998, Collins and Kusch observed that the ability to calculate, once ``taken as the true stamp of cleverness,'' had been lowered in our estimation by the invention of computers, even though it remains an ability we expect of anything to which we attribute intelligence.  What machines can do tends to be moved out of what we count as the high-water marks of human ability; to call a step mechanical is thus also to say where we locate human ingenuity.\footnote{There is also a more sinister reading.  We have heard people who describe themselves as never having been good at mathematics express real satisfaction at the prospect of mathematics being solved.  That satisfaction is a consequence of the elitism we describe in Section~\ref{subsec:access}.  The same culture supplies the framing adopted by some in AI laboratories, for whom ``solving mathematics'' means simply beating mathematicians at whatever they perceive the mathematicians' game to be, a view that ends naturally in comparisons with chess and Go.  If we have presented mathematics as a contest that most people lose, we should not be surprised when some of them cheer for a machine that beats the winners.}  
	
	What is new with language models is the almost industrial scale at which the boundaries of what is perceived as human ingenuity are being renegotiated.  Some reactions to the use of language models within the mathematical community can be read in this light: declaring a contribution mechanical is also a way of guarding the boundary of what counts as mathematics, and, implicitly, of who counts as doing it.  A paper such as this one, which delegated so much, is a test case.  In our experience, what survived of the delegated work was the work done around it: the repeated work of getting the computation back on track (what Collins and Kusch call {\em repair}), the decision to triangulate, the selection of which calculations deserved further effort, and the contextualization of the results within a literature.  Yet that sorting was visible only in retrospect, and we do not think it would be honest to present it as a principle.  What we can say is that the practice of calling something mechanical, and thereby discounting it, must itself be interrogated.  Our prose should say, where it can, what knowledge a ``formal'' step presupposes, and our systems of credit should recognize that the labor of making something mechanical---of finding the presentation in which it becomes routine---is frequently where the mathematics lies.\footnote{See Harry Collins and Martin Kusch, {\em The shape of actions: what humans and machines can do} \cite[pp.~129--130]{CollinsKusch1998}; repair is discussed in \cite[pp.~121--123]{CollinsKusch1998}.  Mathematical folklore records the same progression: a trick used once is a trick, a trick used again is a method, and a trick that has been systematized becomes a theory.  The first half of this progression is usually attributed to P\'olya.}
	
	\subsection{The negotiation of priority and recognition: a critical reading}\label{subsec:access}
	Returning to the accounting of Section~\ref{subsec:costofcomputation}, equating cost with price is a category error: cost can be construed in many different ways, and one increasingly relevant cost is social.  Our culture, especially in the United States and to a lesser extent in Europe, has long rewarded those who get there first, perhaps because priority is easy to recognize.  
	
	Mathematicians have benefited from this culture.  We have profited from the perceived difficulty of our problems, born of others' inability to manipulate easily those things we call our intellectual home; the resources that fuel the growth of our subject are intimately tied to that perception.  We have lionized this difficulty among ourselves, implicitly (and sometimes explicitly) linking our professional reward systems to it.  If we accept those rewards, then we must also accept their consequences.
	
	One consequence is tied to the legitimacy of ``the'' mathematical community---we purposefully treat our heterogeneous community as a monolith here---which can be leveraged by forces beyond our control.  One need not name a particular company to recognize the advertising formula organized around the injunction to ``solve math, solve everything''.  This is not an intellectually or philosophically serious account of mathematics, but its pithiness lends it force precisely because it borrows mathematics' accumulated authority.  Mathematics is recast as a technical obstacle whose removal promises mastery of everything else; it is rendered operational, its value reduced to producing certifiable answers or greater control over the world.  
	
	Many mathematicians recognize this traffic in the legitimacy of their subject as troubling, but a difficulty arises: the instrumentalization of mathematics does not come wholly from outside. Our own professional legitimation of mathematical production for its own sake, shaped by a broader culture that has increasingly internalized business-inspired notions of efficiency, renders any tool that promises to accelerate that production tantalizing.  
	
	Worse still, this tool use seems to offer an almost Faustian bargain: use the tools and gain prosperity, but allow the ensuing flood of ``product'' to destroy the cultural history of knowledge that our generation has been entrusted to shepherd into the future.\footnote{This image of destruction is not wholly metaphorical: in assembling its central digital library, Anthropic purchased millions of print books, removed their bindings, cut and scanned their pages, discarded each physical copy, and retained a private digital replacement.  See \cite{Bartz2025Anthropic}.}  Herein lies the true challenge: human knowledge requires active maintenance.\footnote{Off-site storage and licensed digital access do not eliminate preservation costs: physical materials can be lost in transfer, while subscription resources may change or disappear with little warning \cite{Martyniak2010PreservationOffCampus,LibraryCongressElectronicResourcesGuidelines}.}
	
	The search-don't-sort ethos of contemporary technological society\footnote{The phrase ``search, don't sort'' was used by Google to describe Gmail's approach to information management: retain material and rely upon full-text search rather than arranging it in advance.  See the Official Gmail Blog, ``Gmail-ganization'', July 27, 2007, \url{https://gmail.googleblog.com/2007/07/gmail-ganization.html}.} obscures this point by hiding the costs of preservation, almost literally sublimating them into the maintenance of an appropriately named digital ``cloud.''  The mathematical community has to choose, perhaps passively, what it wants its legacy for this generation to be.  These concerns do not, however, yield simple rules either for or against the use of such tools.
	
	The intersection of mathematics with commercial interests has polarized the conversation around LLM use in mathematics.  A number of prominent mathematicians have said that they will ``not use AI'' in mathematics.  But what do such assertions entail?  One interpretation, which we hope captures the spirit of what they write, is that they eschew systems that autonomously produce mathematics.  Where, however, does one draw the line?\footnote{As the search for generators already illustrated, information itself is not neutral. Merely hearing that a conjecture has been proved with the aid of a model may be enough to make us put aside the counterexample we were looking for, even if we never consult the model or see the proof. As Fischhoff suggests in {\em Hindsight $\neq$ Foresight: The Effect of Outcome Knowledge on Judgment Under Uncertainty}, ``knowing what happened facilitates knowing where to look for and what to accept as reasons'' \cite[p.~310; p.~297 in the original]{Fischhoff2003Hindsight}.}  Google search now has embedded AI; does this mean that one should also avoid Google search?  In the other direction, some senior mathematicians have privately said they will not consider hiring anyone who is not able to ``fluently use AI''; once again, does Google use count?  Emphatically: we do not intend to dismiss positions against AI use, simply to ask that the level of the conversation be raised since simple prohibition misdirects the objection.\footnote{See, for example, {\em Constructing projective modules}~\cite{Asok2024ConstructingProjectiveModules} and {\em Algebraic vs. analytic: a survey}~\cite{AsokBachmannHopkins2026AlgebraicAnalytic} for other discussions around how to recover or emphasize the human aspects of mathematics.}  More broadly, how are we to distinguish the fears implicit in such pronouncements from older fears about mechanization in mathematics, or from purity practices in which our (mathematical) culture says: do not do this; do that instead?
	
	The Leiden declaration lays out explicitly a number of fears that LLM use engenders in mathematicians, but we focus on those related to access and recognition.  Those authors write ``technologies which affect the way in which mathematics is practiced may disturb the current system of incentives'' thus ``disrupting our mechanisms for hiring, funding, and recognition''; in particular, LLM use might ``undermine the traditional system of attribution''.  All of these factors might conspire to disadvantage ``researchers who do not have access to the technologies or decision-making related to them, or who are unwilling to use technologies controlled by organizations whose values they do not share''---concerns which are directly relevant to our discussion.\footnote{See {\em Leiden declaration on artificial intelligence and mathematics} \cite{LeidenDeclaration2026}.}  
	
	LLM-generated mathematics {\em can} obscure questions of mathematical credit, and preservation concerns not only whether mathematical texts remain retrievable, but also whether they remain connected to the culture and history that made them intelligible. Major reasoning models are trained on vast collections of human work without anything resembling even the variable and poorly enforced standards of attribution that mathematicians profess to demand of one another; the comparison should not flatter us: those standards have never been uniform, and our own scholarship increasingly fails to meet them.  Whatever legal language is invoked to justify that practice, it threatens to sever mathematical products from the people, communities, and histories that produced them.  
	
	But how does one establish adequate standards of attribution?  Proper attribution involves more than correctly attaching names to results; it requires attention to the histories through which those results became meaningful in the first place.  For example, topologist Ioan James, writing about the construction of the compendium {\em History of Topology}, states:\footnote{Ioan James, {\em Reflections on the ``History of topology''} \cite[p.~48]{James1997ReflectionsHistoryTopology}.}
	\begin{quote}
		I was struck by the remark of one of my contributors, who leads a major research group at one of the top American universities, that his research students seemed uninterested in even the greatest achievements in their subject of only thirty or forty years ago, except insofar as these might directly enter into their research. 
	\end{quote}
	If research mathematicians themselves are not interested in their own intellectual history outside an arbitrarily narrow circle of ideas, then should we not simply conclude that tool use will reflect practices already embedded in the community? 
	
	Access, too, is an old problem that LLMs reshape rather than create: they alter the geography of access recalled in Section~\ref{subsec:computational-verification}, giving a researcher programming help, a range of mathematical suggestions, and at least a simulation of expert mathematical judgment.  But a pressure point appears here: mere access to tools is never tantamount to the ability to wield them skillfully.  The question is not who possesses these tools, but how their use intertwines with an established system of status and professional reward.  
	
	Consider academic hiring: it has always depended on perceptions, within the community, of a candidate's mathematical ability, and we see no reason to expect that to change; what will change is how the existing proxies for those perceptions are read, and new proxies may well become available.  A change in what a hiring committee takes as evidence of mathematical ability is not the same thing as a change in whether a department can hire at all.  The claim that ``the old system is over'' is easy to make and dangerous, and it must be used with care.\footnote{Such pronouncements have become something of a genre.  As we write, a {\em Scientific American} newsletter announces ``the end of math as we know it,'' describes mathematics as now ``unrecognizable,'' and says that hiring committees will need ``a whole new paradigm'' \cite{SciAm2026EndOfMath}.  Such headlines confuse a change in the conditions under which mathematics is produced with the end of mathematics itself; they are easy to write, they are irresponsible, and they say more about the economics of attention than about mathematics.}  Such claims also arrive at a moment when the professional formation of mathematicians is under financial strain for reasons that have nothing to do with language models.  In the United States, university budgets have been disrupted by changes in the priorities of federal research funding and by recent federal tax and budget legislation, and similar shifts, though perhaps less pronounced, are visible elsewhere, for instance in France and Germany.\footnote{At the National Science Foundation, traditionally the principal federal source of support for mathematical research, the budget request for fiscal year 2026 designated artificial intelligence and quantum information science as prioritized activities while proposing to cut the Directorate for Mathematical and Physical Sciences by roughly two thirds \cite{NSF2026BudgetRequest,CRS2026NSF}.  The 2025 federal budget reconciliation act raised the excise tax on the investment income of the wealthiest private universities, extended the excise tax on compensation above \$1 million paid by tax-exempt organizations to all of their employees, introduced a floor on the charitable deductions of individuals who itemize \cite[\S\S70415, 70416, 70425]{PL119-21}, and shifted part of the cost of federal health and nutrition programs to the states, where higher education, as largely discretionary spending, is among the most exposed budget lines \cite{Partridge2026StateFunding}.  In France, a decree of February 2024 cancelled 904 million euros of that year's appropriations for research and higher education \cite{Decret2024-124}; in Germany, the federal High-Tech Agenda adopted in July 2025 organizes research and innovation policy around six key technologies, beginning with artificial intelligence and quantum technologies \cite{BMFTR2025HighTechAgenda}.}  The two kinds of pressure overlap, and they are easily conflated.
	
	If the events of the summer of 2026 have made anything clear, the disruption we have feared has already come to pass.  It thus seems strikingly hypocritical for senior or ``high-status'' mathematicians to adjudicate acceptable tool use without simultaneously arguing for a fundamental shift away from a professional culture in which the {\em outcomes} of mathematical research are treated as primary.  
	
	It is not hard to see the situation from the point of view of students and young researchers, whatever their own views about AI: in a system that evidently prizes priority and papers with a purportedly ``objective'' high intellectual status, who could fault someone for wanting to produce the ``best possible'' results using the ``best possible'' techniques?\footnote{Of course, pressure to publish is not new, and it is undoubtedly difficult to separate general anxieties about career prospects from those created specifically by language models.}  Matters are not helped by the fact that the advice they receive from their elders is itself contradictory: some senior mathematicians preach a coming era in which these tools will sustain the mathematical community itself, while others preach eschewing them altogether.  From this point of view, the pronouncements of established mathematicians can seem downright elitist.  How dare those who preach the first sermon ask the young to stake their careers on an ever-growing flood of ``product'', with judgment delegated to the machine, when we have seen above what that flood threatens to destroy?  And how dare those who preach the second deny to others the perceived basis of the intellectual prosperity they themselves enjoyed?
	
	We do not exempt ourselves from this criticism.  While we would be lying if we said that there were no questions to which ``we would just like to know the answer'' out of intellectual curiosity, it would be equally disingenuous to assert that pure curiosity, or a search for the mystical and frequently undefined ``understanding'' mathematicians claim to want, always supplies the motive.  Ambition, the search for mathematical charisma in Michael Harris's sense,\footnote{See Michael Harris's {\em Mathematics without Apologies}~\cite{Harris2015MathematicsWithoutApologies}.} and the desire for steady employment are motivating forces as well, and intimately intertwined with how our profession distributes its rewards.  Bearing all this in mind, we assert that our methods of transmission and recognition need to be reevaluated.  
	
	\subsection{Judgment in an oracular age}
	\label{subsec:reimagining-theorem-economy}
	The introduction to this paper was written to enact a claim that we can now state directly: a theorem's significance cannot be separated from the cultural context in which it is embedded (see Section~\ref{subsec:intro-cultural-context}).  If it holds, then mathematical communication cannot confine itself to an impoverished notion of proof, devoted simply to providing convincing explanations of supposedly neutral mathematical facts.  We take it as axiomatic that the goal of mathematical communication is to aid judgment, not simply to report outcomes.  Such communication must therefore engage both with the content of our mathematical products and with the contexts in which they are produced.  What would this mean for the writing of a paper?  We offer several suggestions, each of which we have tried to put into practice here.
	
	\begin{enumerate}[noitemsep,topsep=1pt]
		\item \emph{Accounts of discovery should describe the work and preserve what shaped it.}
		This text could have been written without mentioning its use of an LLM.  Following one currently common practice, we might instead have offered the accurate but almost completely uninformative disclosure: ``GPT-5.6 Sol with Codex was used to build autonomous agents that dynamically managed computations executed in Macaulay2 and Singular.''  Instead, we have tried to describe the actual division of labor, including abandoned or false arguments, instances of human intervention, and the changes of direction that shaped the eventual argument.  Whether such an account is worth giving depends on whether the route shaped the result; here it did, since the failed computations changed the question, and the files they left behind made the eventual construction possible.  The same tools that can obscure the mathematical record can, if so directed, preserve it: the sources consulted, and whatever features of the approach the authors judge idiosyncratic or noteworthy.  When the final argument is far removed from the route by which it was discovered, such a record distinguishes what the proof requires from what shaped the process more broadly; for this reason we have retained remarks and material that are not needed for the proofs of our main theorems but materially affected how they were found.  Code and data should be treated as part of the mathematical record when they are necessary for evaluating or reproducing a result.  Transcripts of model interactions are a different matter: because the models are stochastic, such transcripts cannot be reproduced, and so are potentially unreliable as evidence, whatever their value as a record of how the work was done.
		
		\item \emph{Verification should not require access to the system used for discovery.}
		The formal ingredients of our argument are, we believe, relatively elementary, and the final proofs can be checked by hand.  Nevertheless, a computation that initially seemed daunting in human terms was organized with the assistance of an LLM, which helped write, revise, and monitor many related calculations.  The record of those calculations is available on request, but none of our claims depends on access to it, or to the model; this is, in our view, how it should be.
		
		\item \emph{Mathematical writing should explain its language and acknowledge the stories it tells.}
		There is no universally accepted canon of ``standard'' or ``elementary'' mathematical knowledge.  Expectations of rigor are themselves negotiated and have never been uniform in time or space, even if some members of the community trumpet their views more loudly than others.  Calling a step ``standard'' may tell a reader that the author's interlocutors would not ask for more; it does not tell that reader where to find the missing argument.  Every paper has to start somewhere, and we are not suggesting that every paper should be elementary; but a paper should mark its starting points clearly and make a real attempt to widen access to what follows.  Where to start is, again, a question of judgment, and unnecessarily compressed terminology often conceals precisely the decisions that a reader most needs to assess.  Mathematical writing should also be more candid about what it means to situate a mathematical result historically.\footnote{Moreover, much of what mathematicians are taught to recognize as history is a rational reconstruction: earlier work is rearranged into a sequence that makes the present result appear to emerge naturally, perhaps even inevitably.  Such reconstructions can be pedagogically useful, but they form only one class of possible histories of mathematics: they frequently suppress the cultural and institutional conditions under which some ideas become more prominent while others disappear.}
		
		Accounts of mathematical developments are always stories: they select beginnings, decide which events matter, assign significance, and construct relationships.  The point is not to stop telling them, which would be impossible, but to make their choices visible.  We have told one story about the history of the problem and its resolution, offered not as a definitive history but as an explicit account of the judgments through which the present argument was constructed.
		
		\item \emph{Access should form part of the account.}
		Could the computation in this paper have been completed without access to an agentic system?  Who could realistically have carried it out, who would have wanted to do so, and why?  We cannot settle these questions, but they are questions of mathematical judgment as well as of resources, and we have tried to give the reader what is needed to weigh them.  The material conditions underlying computations should be reported as part of the process.  Institutions should work to make computational resources broadly available rather than allowing access to become a private competitive advantage.
		
		\item \emph{Publication should reward consolidation and preservation.}
		Work of consolidation and preservation has been valued before: Hilbert's {\em Zahlbericht}, Klein's {\em Encyklop\"adie der mathematischen Wissenschaften}, and the S\'eminaire Bourbaki were all recognized as central contributions in their time.  At present, however, the value of such work is largely subservient to ideas of novelty, and the point is to revalue it.  If journals are already strained by increasing submissions and overburdened referees, then producing still more isolated results cannot be the only measure of mathematical productivity.  Credit should recognize myriad factors, including the formulation of questions, rejection of false approaches, synthesis, and preservation, rather than being governed solely by questions of priority, which is itself assigned by a community, or by ideas of difficulty.  Journals and institutions should reward work of consolidation and integration.  In an attempt to model the community we hope to see, we have presented this group effort as a coherent mathematical account rather than as a sequence of competing announcements.  Reward of this kind is also one way to make production more intentional: it values the choice of what to consolidate and preserve, not only the volume of what is produced.\footnote{In 1993, Jaffe and Quinn proposed that speculative ``theoretical mathematics'' be explicitly labeled and distinguished from proved results \cite{JaffeQuinn1993TheoreticalMathematics}. Thurston's essay \cite{Thurston1994}, which we mentioned in Section~\ref{subsec:computational-verification} in connection with mathematical understanding, was one response; among the others, Borel objected to ``pundits who issue prescriptions or guidelines,'' arguing that the problems they raised were not new and that the self-correcting power of mathematics would continue to resolve them \cite{AtiyahEtAl1994Responses}. Read narrowly, his objection is to legislating what counts as mathematics, in particular to dividing it into a part with proofs and a part without; on that reading we agree with him (compare Section~\ref{subsec:mechanical}), and nothing above proposes such a division. We also agree that the problems are not new, even if their scale is. Jaffe and Quinn's proposal has a contemporary echo: some now suggest that LLM-generated mathematics should form a separate category. Item~1 above might seem to point in the same direction, but disclosure should not engender segregation: we ask that a paper record how its results were obtained, not that they be filed under a different heading, and item~2 holds them to the same standard of verification as any other mathematics. If we read Borel more broadly, say as a rejection of general statements about how mathematicians should work, his objection is harder to accept in the present situation. Self-correction is a property of a community: it requires people with the time, the inclination, and, importantly, the training to interrogate one another's work. When production becomes this much easier, those conditions cannot be taken for granted. The suggestions above are therefore offered not as rules, but as a summary of what we think must be preserved if the community is to continue to govern itself.}
	\end{enumerate}
	
	Bessis's essay also offers a more hopeful prediction: he suspects that AI will do for mathematics what samplers and sequencers did for music, lowering ``the technical barrier to grasp frontier concepts,'' so that young mathematicians ``survey entire new continents at a pace that will mystify their elders''.\footnote{See \cite{BessisTheoremEconomy}.}  This paper is, in part, an attempt at such a survey, undertaken by authors who are not especially young: rather than isolating a single counterexample, we have tried to map what the available tools say about a whole family of candidates.  The suggestions above can be read as conditions under which such a survey informs rather than mystifies: a map is useful only to those who can read it.
	
	Knowledge depends upon selection and conscious preservation.\footnote{Compare David Edgerton's emphasis on technology in use and maintenance, rather than on invention, in {\em The shock of the old} \cite{Edgerton2007ShockOld}.}
	
	\subsubsection*{The perfect oracle}
	Some of the most expansive claims made by AI laboratories depend on a revealing slippage: a model trained on products of human intelligence comes to be presented as a model of intelligence itself.  In mathematics, this rhetoric invites us to regard mathematical thought as nothing more than sufficiently successful mimicry.  Our own experience offers little support for that conclusion: even the reproduction and recombination of arguments available in the literature remain far from perfect.  We have also heard such imperfections attributed to ``deficiencies in the mathematical literature'', a lament sometimes echoed by mathematicians.  But that literature is arguably among the most thoughtfully and painstakingly curated bodies of scholarship available, slips of the tongue, infelicitous punctuation and referencing, and honest contradiction notwithstanding.  Formalization and autoformalization are then presented as solutions to the implied problems: while they can certainly remove ambiguity once a formal language, a collection of definitions, and a goal have been fixed, they cannot determine why those choices matter.\footnote{The point echoes Poincar\'e's criticism of Hilbert's {\em Grundlagen der Geometrie}, in Huntington's translation: ``Professor Hilbert seems rather to slur over these inter-relations; I do not know why.  The logical point of view alone appears to interest him.  Being given a sequence of propositions, he finds that all follow logically from the first.  With the foundation of this first proposition, with its psychological origin, he does not concern himself'' \cite[p.~22]{Poincare1903ReviewHilbert}.}  The broader rhetoric surrounding these projects nevertheless gestures toward a fantasy of perfect specification: what one might, perhaps tendentiously, call a post-Wittgensteinian world, in which everything worth asking could be stated without ambiguity and every meaningful act of mathematical judgment reduced to formal verification.
	
	We have no idea whether the trends described as ``exponential growth'' and ``scaling compute'' will produce a future in which machines are measurably better than human mathematicians.\footnote{From an idealistic point of view, one goal of science in general and mathematics in particular is to render complex problems humanly comprehensible while retaining the information that makes them useful; the very word ``useful'' already points back to human purposes.}  Yet the very idea suggests that mathematical achievement can be evaluated independently of human purposes, a suggestion that has, at least rhetorically, a strikingly naive Platonist cast.  To put the point somewhat snarkily, our experience with attempts to measure mathematical achievement makes it debatable whether even the more restricted goal of evaluating mathematics independently of mathematicians makes sense.  What, after all, does ``better'' mean here?  Is there an objective ranking of extant mathematical ideas?  The related claim that a system could resolve any sufficiently well-posed formal problem sounds awfully close to Hilbert's declaration that in mathematics there is no {\em ignorabimus}.\footnote{In the text of his famous {\em Mathematical problems} address at the 1900 ICM, David Hilbert writes: ``This conviction of the solvability of every mathematical problem is a powerful incentive to the worker. We hear within us the perpetual call: There is the problem. Seek its solution. You can find it by pure reason, for in mathematics there is no {\em ignorabimus}'' \cite[p.~445]{Hilbert1902MathematicalProblems}.}  We have always thought that half the battle lies in identifying which questions are meaningful within a given context. 
	
	More importantly, human beings have dreamed of access to a perfect oracle since time immemorial.  Sophocles dramatized an enduring difficulty: possession of an oracle's words does not abolish the need for interpretation, because knowing ``the'' answer does not eliminate ambiguity.  What knowledge and experience do we bring to making sense of that answer?\footnote{The same applies to the hope, sometimes expressed, that future models will be able to explain mathematics as well as any human can: some variants of this claim seem to presuppose an ideal explanation, independent of who is being addressed and why.  But an explanation is always an explanation to someone, and what counts as illuminating depends on the tacit knowledge discussed in Section~\ref{subsec:mechanical}.}  Even on a Platonist account, ideal objects await discovery, perhaps by machines; as limited beings, however, it seems inconceivable that we could all perceive those objects in the same way.  Bluntly, if a theorem or its proof is too complicated to be meaningfully understood even by a small group, or if no human can verify the argument except by trusting an inaccessible machine, then its mathematical value is not self-explanatory: we must still ask what has been established, who is able to assess it, and how the result can enter a shared mathematical practice.
	
	The history of this text bears little resemblance to stories about models ``one-shotting'' problems.\footnote{And, of course, success stories rarely come with a denominator: a systematic account of the attempted problems, failed runs, human interventions, and discarded arguments against which the successes should be measured.}  The calculations underlying this work repeatedly required mathematical judgment: the human authors had to decide which approaches were relevant, which computations were worth pursuing, and which arguments had to be rejected.  Even with the goal clearly stated, the model routinely marked it ``stalled'' or ``blocked''; at other times, it produced false arguments that had to be identified and discarded.  The model did (significantly!) enlarge the range of computations that could be attempted and, in some ways, decreased the cost of failure.  Indeed, in this part of affine algebraic geometry, there is plainly a class of finite but formerly impractical calculations for which suitably organized computational assistance can alter which questions are practically answerable.  The real question, then, is what we do with this fact.  That question guided the considerable effort expended to shape this paper: the model did not decide what counted as a meaningful explanation.
	
	There is good reason to expect continued near-term improvements in the speed and reliability of models, although we can at best speculate about the extent and duration of those improvements.  Paradoxically, ambiguity, contradiction, and failed arguments have always been potent forces in the creation of mathematics, provided they are confronted within a suitably engaged community.\footnote{This formulation is indebted to William Byers's account, in {\em How mathematicians think}, of ambiguity, contradiction, and paradox as forces in mathematical creation \cite{Byers2007HowMathematiciansThink}.}  Speed is not tantamount to judgment.  Popular culture has no shortage of dystopian visions of a future in which we delegate judgment to machines and imagine that interpretation has thereby become unnecessary.  Will mathematics continue toward an adversarial future in which the pursuit of supposedly perfect knowledge destroys its community and erases its cultural history?  Such a choice rests on an impoverished view of mathematics.  Mathematics is not, and never has been, merely a stockpile of correct answers: it is a human practice of choosing questions, creating meaning, correcting errors, and teaching others.\footnote{This assertion is of course not new, even among those sympathetic to formalism.  Alfred North Whitehead, coauthor of {\em Principia Mathematica}, wrote in {\em Process and Reality} that ``in the real world it is more important that a proposition be interesting than that it be true.  The importance of truth is, that it adds to interest'' \cite[Pt.~III, Ch.~IV, Sec.~II]{Whitehead1978ProcessReality}.}  Machines may enlarge that practice, but they cannot determine its ends.  We should organize these tools so that more people can participate in mathematical judgment, not so that judgment becomes the private asset of a select few.  The future will not be delivered to us by a model, irrespective of the seemingly inevitabilist fantasies of the model builders: it is ours to choose and to build.
	
	\begin{footnotesize}
		\bibliographystyle{alpha}
		\bibliography{knotstrivialML3}
	\end{footnotesize}
\Addresses
\end{document}